\documentclass[11pt,a4paper]{article}
\usepackage[utf8]{inputenc}
\usepackage{fix-cm}
\usepackage[T1]{fontenc}
\usepackage{amsmath,amsthm,mathtools}
\usepackage{erewhon}
\usepackage[erewhon]{newtxmath}
\usepackage{fullpage,microtype}
\usepackage[hidelinks,pdfauthor={Ashkan Nikeghbali},pdftitle={Independent random variables, individual eigenvalues and spacings in beta ensembles}]{hyperref}
\allowdisplaybreaks[2]
\newtheorem{theorem}{Theorem}[section]
\newtheorem{proposition}[theorem]{Proposition}
\newtheorem{lemma}[theorem]{Lemma}
\newtheorem{corollary}[theorem]{Corollary}
\theoremstyle{remark}
\newtheorem{remark}[theorem]{Remark}
\numberwithin{equation}{section}
\newcommand{\R}{\mathbb R}
\newcommand{\E}{\mathbb E}
\newcommand{\Prob}{\mathbb P}
\newcommand{\dd}{\mathrm d}
\newcommand{\Airy}{\mathsf{Airy}}
\newcommand{\Ai}{\operatorname{Ai}}
\newcommand{\Law}{\mathcal L}
\newcommand{\TV}{d_{\mathrm{TV}}}
\newcommand{\arx}[1]{\href{https://arxiv.org/abs/#1}{arXiv:#1}}

\renewcommand{\Im}{\operatorname{Im}}

\title{Independent random variables, individual eigenvalues\\ and spacings in beta ensembles}
\author{Ashkan Nikeghbali\thanks{Institut f\"ur Mathematik, Universit\"at Z\"urich, Winterthurerstrasse 190, CH-8057 Z\"urich, Switzerland.\newline\hspace*{1.8em}Email: \href{mailto:ashkan.nikeghbali@math.uzh.ch}{ashkan.nikeghbali@math.uzh.ch}.}}
\date{28 December 2026}
\newcommand{\one}{\mathbf 1}

\newcommand{\N}{\mathbb N}
\newcommand{\Z}{\mathbb Z}
\newcommand{\AiB}{\Airy_\beta}
\newcommand{\proofof}[1]{\begin{proof}[Proof of #1]}
\newcommand{\C}{\mathbb C}
\newcommand{\Sine}{\mathsf{Sine}}
\newcommand{\SinB}{\Sine_\beta}
\newcommand{\ii}{\mathrm i}

\newcommand{\Var}{\operatorname{Var}}

\newcommand{\av}{\overline a}
\begin{document}
\maketitle
\begin{abstract}
Let us arrange $N$ independent random variables $X_1,\ldots,X_N$ in decreasing order. Consider a $\beta$ ensemble on an interval with any continuous positive weight for which the joint density can be normalized. For every $\beta>0$ we can choose the laws of the $X_i$ so that, for each $k$, the $k$th largest variable has the law of the $k$th largest eigenvalue. With countably many independent variables we obtain the same result for the points of $\AiB$. The same family works for all ranks separately and is unique in law up to a permutation.

Suppose we observe an eigenvalue at an interior level $s$. To obtain the distribution of the number of eigenvalues above $s$ under the reduced Palm law at $s$, we remove $X_I$ and count the remaining variables greater than $s$. We choose the label $I$ independently of the variables, with $\Prob(I=i)$ proportional to the density of $X_i$ at $s$. At the Airy edge put $p_i(-R)=\Prob(X_i>-R)$. For the label $I_R$ chosen at $-R$, the Kolmogorov distance from the law of $p_{I_R}(-R)$ to the uniform law on $[0,1]$ is of order $1/\log R$.

For $\SinB$ we can choose independent positive variables such that, for each $k$, the $k$th smallest has the law of the distance from a typical point to its $k$th neighbour on the right. Let us now count the points of $\SinB$ in $(0,x)$ from a fixed origin. This number has the law of a sum of independent Bernoulli variables. By removing two distinct terms from this sum we obtain the law of the number of points between two prescribed points at distance $x$. We can choose the pair of labels independently of the trials so that the joint distribution function of their parameters is $st+O_\beta(1/\log x)$ uniformly on the unit square. The order of the error is best possible.

Consider the generating functions of the ordinary counts and of the counts after deletion, averaging in the latter case over the labels removed. At interior levels and for positive lengths their zeros are simple, negative and move with nonzero velocity. The zeros before and after each successive deletion strictly interlace. For the number of Airy points above $-R$ the mean is $2R^{3/2}/(3\pi)+1/(2\beta)-1/4+o(1)$ and the variance minus $3\log R/(2\beta\pi^2)$ has a finite limit.

Let $M$ count the Airy points above $-R$ or the sine points in $(0,x)$ under the ordinary law. Suppose $(n-\E M)/\Var M\to a\in\R$ as $\E M\to\infty$. The density of the $(n+1)$st largest Airy point at $-R$, divided by the intensity there times $\Prob(M=n)$, tends to $a/(e^a-1)$, with value one at zero. For the distance from a typical point of $\SinB$ to its $(n+1)$st neighbour on the right, the ratio at $x$ with ordinary intensity $1/(2\pi)$ tends to the square of this factor.
\end{abstract}


\section{Introduction}

In this paper we would like to understand how much of the dependence between the eigenvalues of a random matrix we can see when we consider them one at a time.

Let us take an $N$ by $N$ matrix whose entries are independent standard complex Gaussian random variables. Its eigenvalues $z_1,\ldots,z_N$ are very far from being independent. Indeed, the joint density obtained by Ginibre \cite{Gin} contains the factor
\[
                        \prod_{i<j}|z_i-z_j|^2.
\]
If we consider only the moduli of the eigenvalues, the situation is quite different. Kostlan \cite[Theorem~1.1]{Kos} observed that we have the following equality in law of unordered sets,
\begin{equation}\label{kost}
       \big\{|z_1|^2,\ldots,|z_N|^2\big\}
       \ \stackrel{\rm law}{=}\ \big\{\gamma_1,\ldots,\gamma_N\big\},
\end{equation}
where the $\gamma_j$ are independent gamma variables with respective shape parameters $j$ and rate one. We have taken $\E|z|^2=1$ for each entry $z$ of the matrix. One can see how the independence comes about by writing the Vandermonde determinant and its conjugate as two sums over permutations. On integrating over the arguments of the eigenvalues, we are left with the terms for which the two permutations coincide. Hough, Krishnapur, Peres and Virág \cite[Theorem~26]{HKPV} give a general form of this result for a class of rotation invariant determinantal processes.

Suppose now that we take a Hermitian matrix, for instance a matrix from the Gaussian unitary ensemble. The eigenvalues are real and we have lost the possibility of integrating over their arguments. There is, however, a consequence of \eqref{kost} which still has a meaning for real eigenvalues. For example, the second largest of the $|z_i|^2$ has the law of the second largest of the $\gamma_i$. We could thus try to find $N$ independent random variables such that the second largest has the law of the second largest eigenvalue of our Hermitian matrix. Can we take \emph{the same} $N$ independent random variables for all the ranks?

\subsection{The number of eigenvalues above a level}

Write $l_1>l_2>\cdots$ for the eigenvalues, and let $N_s$ be the number of eigenvalues in $(s,\infty)$. We have
\begin{equation}\label{counts}
                \{l_k>s\}=\{N_s\ge k\}.
\end{equation}
Consequently, if we know the distribution of $N_s$ for each $s$, we know the distribution of each $l_k$, and conversely. This elementary observation has often been used to study the distribution of individual eigenvalues. In particular, in their work on the Airy kernel, Tracy and Widom \cite[Sections~I and IV]{TW} studied the probabilities of finding exactly $k$ eigenvalues in an interval extending to the right of a given point.

The same observation allows one to pass from the Gaussian fluctuations of the number of eigenvalues above a level to those of one eigenvalue. See Gustavsson \cite[Theorems~1.1 and 1.2]{Gus} for the Gaussian unitary ensemble and Bourgade, Mody and Pain \cite[Theorem~1.8 and Corollary~1.9]{BMP} for bulk eigenvalues of general $\beta$ ensembles under their hypotheses on the potential.

There is a second reason for looking at $N_s$. The study of fluctuations of counts led Costin and Lebowitz \cite{CL} and Soshnikov \cite{Sos} to central limit theorems for determinantal processes. In this setting there is a simple probabilistic interpretation of the Fredholm determinant which gives the generating function of $N_s$. Let $p_i(s)$ be the eigenvalues in decreasing order of the positive correlation operator restricted to $(s,\infty)$, assumed to be of trace class. Then
\begin{equation}\label{prod}
         Q_s(z)=\E z^{N_s}=\prod_i\big(1-p_i(s)+p_i(s)z\big).
\end{equation}
In other words, $N_s$ has the same law as a sum of independent Bernoulli random variables with parameters $p_i(s)$. See Hough, Krishnapur, Peres and Virág \cite[Theorem~7]{HKPV}. Forrester and Lebowitz \cite[Theorem~1]{FL} used the location of the zeros of \eqref{prod} to pass from a central to a local limit theorem. In his discussion of integrability in probability, Deift \cite[Problem~7, (16)]{Deift} interprets the gap probability in the bulk limit of the Gaussian unitary ensemble as the probability of obtaining no success in a sequence of independent trials.

Let us now vary $s$. By the variational characterization of the eigenvalues of a positive compact operator, $p_i(s)$ is nonincreasing in $s$. In the Gaussian unitary ensemble, $p_i(s)$ decreases continuously from one to zero, since the unrestricted kernel is an orthogonal projection of rank $N$ and the entries of the matrix of integrals of the products of the first $N$ orthonormal Hermite functions over $(s,\infty)$ are continuous. We may thus take independent random variables $X_i$ with
\[
                            \Prob(X_i>s)=p_i(s).
\]
If $X_{(1)}\ge X_{(2)}\ge\cdots$ denote these variables arranged in decreasing order, it follows at once from \eqref{counts} and \eqref{prod} that
\begin{equation}\label{ind}
                  X_{(k)}\ \stackrel{\rm law}{=}\ l_k
                       \qquad\text{for each }k.
\end{equation}

For general $\beta>0$ the first problem is to factor $Q_s$ as in \eqref{prod} for each $s$. We then have to follow the factors as $s$ varies, in such a way that each $p_i$ is the tail of a probability distribution. We shall solve both problems for every continuous positive weight on an interval for which the ensemble is defined, and at the Airy edge.

Suppose now that we see an eigenvalue at $s$. Which of the $X_i$ have we seen? In view of \eqref{ind} this may seem a rather strange question. We have only identified the law of each rank separately. Nevertheless, to count the eigenvalues above the one we have seen, we can proceed exactly as if we had observed one of the independent variables. We choose its label with probability proportional to its density at $s$ and remove it. We shall prove this for every $\beta>0$ in Theorem~\ref{palm}.

At the Airy edge take $s=-R$. For each fixed label $i$, $p_i(-R)$ tends to one as $R$ tends to infinity. If, however, $I_R$ is the label chosen at $-R$, then $p_{I_R}(-R)$ is asymptotically uniform on $[0,1]$. The error in the distribution function is of order $1/\log R$ (Theorem~\ref{uniflabel}). For the bulk limit $\SinB$ of the circular $\beta$ ensemble let us observe a point at each end of an interval of length $x$. For the second deletion we use a new Bernoulli sum. At each step the parameter of the variable we remove is asymptotically uniform, with an error of order $1/\log x$ in its distribution function (Theorem~\ref{twodel}). In Theorem~\ref{joint} we choose both labels from the original family and obtain two independent uniforms in the limit, with the same order of error for the joint distribution function.

To find the distribution of $p_{I_R}(-R)$ we shall have to estimate the generating function of the count as well as a derivative of this function. At the Airy edge we obtain in particular
\begin{equation}\label{previewmean}
             \E N_{-R}=\frac{2R^{3/2}}{3\pi}+\frac1{2\beta}-\frac14+o(1).
\end{equation}
Gorin and Zhang \cite[(1.3) and (1.4)]{GZ} predicted \eqref{previewmean} and the equivalent of the variance. As they point out in \cite[Remark~5.5]{GZ}, their expansion of $\E\sum_j e^{h l_j}$ as $h\downarrow0$ would give the constant in \eqref{previewmean} if we knew that the difference between the mean and its leading term had a limit. We prove that it does, with a power bound for the remainder. We also prove that the variance minus $3\log R/(2\beta\pi^2)$ has a finite limit, as does every fixed cumulant of order at least three (Theorem~\ref{airmean}).

\subsection{The same variables for all the ranks}

A related question arose in the study of zeros of random polynomials. Let $G_0,G_1,\ldots$ be independent standard complex Gaussian variables. Peres and Virág \cite[Theorem~2]{PV} showed that the moduli of the zeros of $\sum_{n\ge0}G_n z^n$ in the unit disc have the law of the unordered family $(U_j^{1/(2j)})_{j\ge1}$, where the $U_j$ are independent uniform variables on $(0,1)$. In particular the probability of no zero in the disc of radius $r<1$ is $\prod_{j\ge1}(1-r^{2j})$. In connection with the largest modulus of a zero of a complex Kac polynomial, Barhoumi-Andréani \cite[Question~2.4]{Kac} asked whether one could obtain an analogous decomposition for the Tracy--Widom distribution.

At the Airy edge of the Gaussian unitary ensemble the eigenvalues of the restricted Airy kernel were studied by Tracy and Widom \cite[Section~IV, Lemmas~1 and 2]{TW}. Their calculation following (4.23) on p.~29 of \cite{TW}, with $s=-2t$, also gives $p_i'(s)<0$ for every $i$. Barhoumi-Andréani \cite[Theorem~2.3 and its proof]{BA} used them to construct independent random variables whose maximum has the Tracy--Widom distribution of the unitary ensemble. Applying \eqref{counts} and \eqref{prod} to these very variables gives \eqref{ind} for every $k$. As noted in \cite[Remark~2.4]{BA}, if we replace two of the variables by their maximum, we do not change the maximum of the whole family. In general, however, the law of the second largest variable changes. The value $Q_s(0)$ suffices for the first rank. For all the ranks we need the whole function $Q_s$.

In \cite[Theorems~2.12 and 3.1]{BA} Barhoumi-Andréani also gives representations of the maximum for the orthogonal Tracy--Widom law and for the Gaussian unitary ensemble at finite $N$. In the latter case he uses the squared norms of the monic polynomials orthogonal for the standard Gaussian measure restricted to $(-\infty,s)$, divided by the full squared norms $k!$ in degree $k$. The polynomials themselves depend on $s$. Nadal and Majumdar \cite[(28), (36) and the calculation before (38)]{NM} had already written the distribution function of the largest eigenvalue as the product of these ratios and differentiated the squared norms with respect to $s$. See also \cite[Remark~3.2]{BA}. The same construction applies to general weights in the unitary case \cite[Theorem~3.4]{BA}. We shall see that requiring \eqref{ind} for the other $N-1$ ranks as well determines the family uniquely up to a permutation.

There is a connection with a question we considered in a different context. In joint work with Bourgade, Hughes and Yor \cite[Proposition~2.2]{BHNY}, we showed that if $U$ is Haar distributed on the unitary group of order $N$, then, for any fixed $\theta$,
\[
 \det(I-e^{\mathrm i\theta}U)
       \ \stackrel{\rm law}{=}\ \prod_{j=1}^N
               \big(1+e^{\mathrm i\theta_j}\sqrt{B_j}\big),
\]
where the $\theta_j$ are uniform on $[0,2\pi]$, $B_1=1$, $B_j$ has the beta distribution with parameters $1,j-1$ for $j\ge2$, and all the variables on the right are independent. Barhoumi-Andréani recalls this construction for $\theta=0$ in \cite[Remark~3.8]{BA}. In both questions one would like to recognize, in a function of dependent eigenvalues, a product or a sum of independent random variables. In \eqref{prod} we also want to follow the same factor as $s$ varies.

In the unitary case we can read the answer from the zeros of \eqref{prod}. The zero of the $i$th factor, when $p_i(s)>0$, is $1-1/p_i(s)$. By the variational principle it can only move to the left when we increase $s$. If we denote this zero by $\zeta_i(s)$, we have $\zeta_i'(s)=p_i'(s)/p_i(s)^2$ whenever $p_i$ is differentiable. We shall see how to read the sign of this derivative from the law of the count itself. In the ensembles below it is strictly negative for every $\beta>0$ at every interior level.

Let $J$ be the tridiagonal matrix of Dumitriu and Edelman \cite[Theorem~2.12]{DE} multiplied by $\sqrt{2/\beta}$, so as to have the Gaussian normalization in \eqref{weights} below. Moving $s$ changes all the diagonal entries of $sI-J$. If $d_j,b_j$ are the diagonal and upper diagonal entries of $J$, the successive pivots of $sI-J$ are
\[
              v_1=s-d_1,\qquad v_{j+1}=s-d_{j+1}-b_j^2/v_j
                         \quad(1\le j<N).
\]
At a fixed $s$ these pivots are almost surely nonzero, since at each step we introduce a fresh Gaussian diagonal entry. Elimination by congruence shows that the number of negative pivots is $N_s$. Thus changing the first entry changes only the initial value of the recursion. We shall meet this distinction again at the Airy edge. At finite size we can dispense with the matrix altogether.

\subsection{Beta ensembles and the Airy process}

Fix $\beta>0$ and an open interval $I$, bounded or unbounded. For $N\ge1$ let $l_1>\cdots>l_N$ have density on $I$ proportional to
\begin{equation}\label{weights}
          \prod_{1\le i<j\le N}(l_i-l_j)^\beta\prod_{i=1}^N w(l_i),
\end{equation}
where $w$ is continuous and positive on $I$ and
\[
                      \int_I (1+|x|)^{\beta(N-1)} w(x)\,\dd x<\infty .
\]
This last condition is precisely what is needed to normalize \eqref{weights}. Sufficiency follows from $|x-y|\le(1+|x|)(1+|y|)$. For necessity keep $N-1$ points in disjoint compact subintervals of the interior, a positive distance apart, and let the remaining point approach either endpoint. Its distances from the others are then bounded below by a positive constant times $1+|x|$.

We shall refer in particular to the three classical examples
\[
\begin{array}{lll}
 \text{Gaussian} & I=\R,       &w(x)=e^{-\beta x^2/4},\\
 \text{Laguerre} & I=(0,\infty), &w(x)=x^\alpha e^{-x},\\
 \text{Jacobi}   & I=(0,1),      &w(x)=x^\alpha(1-x)^\gamma.
\end{array}
\]
The exponents $\alpha,\gamma$ are greater than $-1$.

We shall also consider infinitely many points. In this case $l_1>l_2>\cdots$ are the points of the $\AiB$ process and $I=\R$. More precisely $l_k=-\Lambda_{k-1}$, where $\Lambda_0<\Lambda_1<\cdots$ are the eigenvalues of the stochastic Airy operator
\[
       -\frac{\dd^2}{\dd x^2}+x+\frac2{\sqrt\beta}B'(x)
\]
on the positive half-line with Dirichlet condition at zero. Here $B$ is a standard Brownian motion. Edelman and Sutton \cite[Definition~3.2, Claim~3.6 and Conjecture~3.10]{ES} proposed this operator as the limit at the upper edge of the tridiagonal model of Dumitriu and Edelman \cite{DE}. Ramírez, Rider and Virág \cite[Theorem~1.1]{RRV} showed that the $k$ largest eigenvalues of the Gaussian ensemble, centred at $2\sqrt N$ and multiplied by $N^{1/6}$, tend jointly in law to the first $k$ points of $\AiB$, for every fixed $k$.

\begin{theorem}\label{main}
For every $\beta>0$, both for \eqref{weights} with any weight as above and for $\AiB$, there exist independent real random variables $X_i$, $N$ in the finite ensembles and countably many for $\AiB$, with the following property. Almost surely there are only finitely many above each level, and
\[
                   \Prob(X_{(k)}>s)=\Prob(l_k>s)
                    \qquad(k\ge1,\ s\in\R).
\]
Here and below $k\le N$ in the finite ensembles, and $X_{(k)}$ is the $k$th largest of the $X_i$. The family is unique in law up to a deterministic permutation. We can label its members in such a way that
\begin{equation}\label{order}
             1>p_1(s)>p_2(s)>\cdots>0,\qquad
             p_i(s)=\Prob(X_i>s),\qquad s\in I.
\end{equation}
Every $X_i$ takes its values in $I$ and has a positive continuous density there.
\end{theorem}

Thus the distribution of each rank separately is compatible with independence before ordering. We shall call $i$ the \emph{label} of $X_i$. Its rank depends on the values taken by all the variables.

One cannot expect the equality of the joint laws in Theorem~\ref{main}. Already for $N=2$, the probability that both independent variables lie in $(s,s+h)$ is equivalent to a positive constant times $h^2$, at any interior point $s$. For the eigenvalues this probability is of order $h^{2+\beta}$ by \eqref{weights}.

We have seen how to use the motion of the zeros of $Q_s$ in the unitary case. For general $\beta$ even the reality of the zeros is of interest. Forrester and Lebowitz \cite[pp.~7 and 8]{FL} discuss this question for intervals in the bulk of the orthogonal and symplectic ensembles. The operator which takes the place of the determinantal kernel need no longer be self-adjoint. We shall be concerned with the half-lines $(s,\infty)$. In their study of the marginal distributions of the Laguerre and Jacobi ensembles, Forrester and Kumar \cite[Section~3.5]{FK} computed the zeros of $Q_s$ in a number of examples and found them to be negative. They also considered ensembles with fixed trace, which we do not treat. Forrester, Kumar and Shen \cite[after (3.8)]{FKS} point out how knowing the location of these zeros would help in proving a local central limit theorem for the number of positive eigenvalues of the Gaussian orthogonal ensemble. For $\beta=1$ one can go further. The results of Purbhoo \cite[Theorem~1.1]{Pur} and Alishahi and Barzegar \cite[Sections~2 and 4]{AB} imply that for every weight in \eqref{weights} the parameters in \eqref{prod}, arranged in decreasing order, are nonincreasing in $s$. This already gives independent variables satisfying \eqref{ind} in these cases. We give the deduction and discuss $\beta=4$ in Remark~\ref{classical}. Even the knowledge that the zeros are real and simple for every $s\in I$ would leave a difficulty in proving Theorem~\ref{main}.

\subsection{An example with two points}

Let us take two points in $[0,1]$. As we lower the level $s$, the probabilities of having at least one point and of having both points above $s$ cannot decrease. We shall allow one of the two Bernoulli parameters to decrease a little. Put $x=1-s$ and define $u,v$ by linear interpolation of the following values,
\[
\begin{array}{c|cccc}
 x&0&1/3&2/3&1\\ \hline
 u(x)&0&0.70&0.80&1\\
 v(x)&0&0.30&0.28&1 .
\end{array}
\]
Suppose we want the generating function of the number of points above $s$ to be
\begin{equation}\label{ex}
                (1-u+uz)(1-v+vz).
\end{equation}
The probabilities that the larger and the smaller point exceed $s$ must then be $u+v-uv$ and $uv$ respectively. Both increase with $x$. Indeed, on the middle interval $v$ decreases by $0.02$ while $u$ increases by $0.10$, and the two derivatives with respect to $3x-1$ are
\[
       0.10(1-v)-0.02(1-u)>0,\qquad
       0.10v-0.02u>0.
\]
We can thus construct the two points by applying the two quantile functions to the same uniform random variable. The two points are distinct almost surely since $u+v-uv>uv$ in the interior.

The zeros of \eqref{ex} are negative and distinct for every $0<s<1$. If we could obtain the same two individual distributions by ordering two independent variables, the smaller of their two probabilities of exceeding $s$ would have to be $v(x)$, by the uniqueness of the factorization in \eqref{ex}. But the minimum of two nondecreasing functions of $x$ is nondecreasing, whereas $v$ decreases between $1/3$ and $2/3$. For a characterization in terms of the laws of the minimum and the maximum see Hlibiciuc and Leahu \cite[Theorems~4.2 and 4.3]{HL}.

\subsection{The zeros and the densities}

To follow the zeros of $Q_s$ as $s$ varies, we shall use the densities of the individual eigenvalues. Let
\begin{equation}\label{notation}
   q_n(s)=\Prob(N_s=n),\qquad P_k(s)=\Prob(l_k>s),\qquad
   f_k(s)=-P'_k(s).
\end{equation}
We use the continuous densities in $I$. Their existence follows by integration in \eqref{weights} and, for $\AiB$, from the log concavity result of Baslingker, Krishnapur and Madiman \cite[Corollary~5]{BKM} and the support argument in Section~\ref{flow}. In addition to $Q_s$ let us introduce the generating function of the densities, so that
\begin{equation}\label{QF}
           Q_s(z)=\sum_{n\ge0}q_n(s)z^n,\qquad
           F_s(z)=\sum_{n\ge0}f_{n+1}(s)z^n .
\end{equation}
A coefficient outside its range is taken to be zero. Since $q_n=P_n-P_{n+1}$, with $P_0=1$, we obtain, coefficient by coefficient for the moment,
\begin{equation}\label{der}
                      \partial_s Q_s(z)=(1-z)F_s(z).
\end{equation}
Thus, to differentiate a simple zero of $Q_s$, we have to evaluate $F_s$ at this zero.

\begin{theorem}\label{zeros}
In the setting of Theorem~\ref{main}, for every $s\in I$ the functions in \eqref{QF} are entire. Their zeros are simple, negative and strictly interlace, in the order
\[
       0>\zeta_1(s)>\xi_1(s)>\zeta_2(s)>\xi_2(s)>\cdots ,
\]
where the $\zeta_i$ are the zeros of $Q_s$ and the $\xi_i$ those of $F_s$. In the finite case the list ends at $\zeta_N(s)$, and for $\AiB$ both lists are infinite. For every $i$,
\begin{equation}\label{motion}
 \zeta_i'(s)=-(1-\zeta_i(s))\frac{F_s(\zeta_i(s))}{Q_s'(\zeta_i(s))}<0,
 \qquad p_i(s)=\frac{1}{1-\zeta_i(s)}.
\end{equation}
Here $Q_s'$ denotes differentiation with respect to $z$. Moreover $\xi_i'(s)<0$ at every interior level for each of the zeros of $F_s$.
\end{theorem}

The zeros of $Q_s$ give us the probabilities $p_i(s)$. The zeros of $F_s$ have a similar interpretation once we prescribe a point at $s$.

\subsection{The count above an observed eigenvalue}

Suppose we observe a point at $s$. If exactly $n$ points lie above it, we have observed the $(n+1)$st largest point. Its density $f_{n+1}(s)$ is precisely the coefficient of $z^n$ in $F_s$.

Write $d_i(s)=-p_i'(s)$ for the density of $X_i$ and put
\[
             \rho(s)=\sum_{k\ge1}f_k(s)=F_s(1).
\]
Then $\rho$ is the intensity density of the eigenvalues. The sum is locally uniformly convergent by \eqref{densitybound} in the infinite case. To specify the observation, for a nonnegative measurable function $g$ on $I$ we have
\begin{equation}\label{camp}
  \E\sum_k g(l_k)\one_{\{\#\{j:l_j>l_k\}=n\}}
                   =\int_I g(s) f_{n+1}(s)\,\dd s .
\end{equation}
Thus the continuous version of the probability of $n$ points strictly above the observed point under the reduced Palm law at $s$ is $f_{n+1}(s)/\rho(s)$. This count has generating function $F_s(z)/F_s(1)$.

For a determinantal process with a continuous Hermitian kernel $K$, conditioning on a point at $s$ and removing it replaces $K(x,y)$ by
\[
             K(x,y)-\frac{K(x,s)K(s,y)}{K(s,s)}
\]
when $K(s,s)>0$. For this formula of Shirai and Takahashi see Møller and O'Reilly \cite[(3)]{MO}. See also Nishigaki \cite[(7) to (13)]{Nis} and, for the density of the second largest eigenvalue, Edelman and Jeong \cite[(3.10) and (3.12)]{EJ}. If the restriction of the new kernel to $(s,\infty)$ is a positive trace class contraction, the count is again a sum of independent Bernoulli variables in law. Møller and O'Reilly \cite[Theorem~1]{MO} prove, under their assumptions, the existence of a coupling in which one removes at most one point of the process to obtain the reduced Palm process. We ask only about the count, but for every $\beta>0$.

Let us first take $N$ eigenvalues. When we differentiate the $i$th factor in \eqref{prod} with respect to $s$, we obtain $(1-z)d_i(s)$. The product which multiplies this derivative contains all the factors except the $i$th. Comparing with \eqref{der}, we see how to choose the label.

\begin{theorem}\label{palm}
In the setting of Theorem~\ref{main}, at every $s\in I$ we have
\begin{equation}\label{deletion}
         \rho(s)=\sum_i d_i(s),\qquad
         f_{n+1}(s)=\sum_i d_i(s)
                \Prob\left(\sum_{j\ne i}\one_{\{X_j>s\}}=n\right)
                    \quad(n\ge0).
\end{equation}
In particular the count in \eqref{camp} at $s$ can be obtained by choosing $i$ independently of the $X_j$ with probability $d_i(s)/\rho(s)$, discarding $X_i$ and counting the remaining variables greater than $s$.

There is a family of independent variables $U_i$ with positive continuous densities on $I$, of size $N-1$ in the finite case and countably infinite for $\AiB$, such that, for every $s\in I$ and $n\ge0$,
\begin{equation}\label{other}
 \Prob(U_i>s)=u_i(s)=\frac{1}{1-\xi_i(s)},\qquad
 \Prob\left(\sum_i\one_{\{U_i>s\}}=n\right)=\frac{f_{n+1}(s)}{\rho(s)} .
\end{equation}
In particular $p_i(s)>u_i(s)>p_{i+1}(s)$ whenever the three indices occur. The densities of the $U_i$ are smooth for $\AiB$ and in the finite case if $w$ is smooth.
\end{theorem}

For $\Airy_2$ the formula for $f_{n+1}$ in \eqref{deletion} appears in Shen and Serkh \cite[(119) to (122)]{SS}. In their notation $p_{i+1}(s)=\lambda_{i,s}^2$ for $i\ge0$.

For $N=1$ the second family is empty. For a fixed $s$ we can use \eqref{deletion}. But as we vary $s$ we also move the point at which we condition in \eqref{camp}. To take the same $U_i$ in \eqref{other} for every $s$ we use the last assertion of Theorem~\ref{zeros}. Since $\xi_i'(s)<0$, each $u_i$ is strictly decreasing. We still obtain the law of one count at a time.

In the finite ensembles we can see immediately what has changed in \eqref{weights}. We have to replace $N$ by $N-1$ and multiply $w(x)$ by $|x-s|^\beta$. This observation will determine which counting polynomials we should study.

\paragraph{The choice of a label at the Airy edge.}
Consider the variables $X_j$ of Theorem~\ref{main} for $\AiB$. If we fix the label $j$ and take $X_j$ for our level, $p_j(X_j)$ is uniform on $[0,1]$. What happens if we fix the level and choose the label instead?

\begin{theorem}\label{uniflabel}
Fix $\beta>0$ and let $I_R$ be independent of the variables $X_i$ of Theorem~\ref{main} for $\AiB$, with
$\Prob(I_R=i)=d_i(-R)/\rho(-R)$. As $R\to\infty$,
\begin{equation}\label{airuniform}
 \sup_{0\le y\le1}\left|\Prob\big(p_{I_R}(-R)\le y\big)-y\right|
                 \asymp_\beta\frac1{\log R}.
\end{equation}
\end{theorem}

The uniform law in Theorem~\ref{uniflabel} can be guessed from the following calculation. By \eqref{deletion}, for $0<z<1$,
\begin{equation}\label{transformair}
 \E\left[\frac1{1-(1-z)p_{I_R}(-R)}\right]
              =\frac{F_{-R}(z)}{\rho(-R)Q_{-R}(z)} .
\end{equation}
Put
\[
  \mu_R=\frac{2R^{3/2}}{3\pi},\qquad
  \lambda_R=\mu_R'=\frac{\sqrt R}{\pi},\qquad
  V_R=\frac{3\log R}{2\beta\pi^2}\quad(R>1).
\]
If we knew that $\log Q_{-R}(z)$ had leading term $\mu_R\log z$ and could differentiate this equivalent, \eqref{der} would give
\[
   \frac{F_{-R}(z)}{\lambda_R Q_{-R}(z)}
               \longrightarrow\frac{-\log z}{1-z}
               =\int_0^1\frac{\dd x}{1-(1-z)x}.
\]
At $z=1$ the quotient on the left is $\rho(-R)/\lambda_R$. If the convergence extends to this point, we can replace $\lambda_R$ by $\rho(-R)$ and obtain the limit of the transform in \eqref{transformair}. This is where the uniform law comes from. But even an error tending to zero in $\log Q_{-R}$ could have a large derivative.

Let us now write $z=e^u$, with $|\Im u|<\pi$. In Theorem~\ref{strip} we prove that
\[
 e^{-u\mu_R-u^2V_R/2} Q_{-R}(e^u)=C_\beta(u)+O(R^{-\eta}),
\]
where $C_\beta$ is holomorphic and never vanishes in this strip. On each compact subset we can take some $\eta>0$. We obtain a similar formula in the bulk. To differentiate with respect to $R$ we vary the initial angle of the diffusion which counts the points. At the initial angle corresponding to our count, the coefficient of the second angular derivative vanishes. The equation then gives the derivative with respect to $R$ in terms of the first angular derivative. We estimate the latter in Theorem~\ref{strip} and deduce the limit of our quotient in Proposition~\ref{quotient}.

\subsection{The distance to the next point}

One of the classical questions in random matrix theory is to determine the distribution of the distance between two consecutive eigenvalues. More generally one can prescribe the number of intervening eigenvalues. The usual calculation, going back to Mehta, expresses the density of this distance in terms of second derivatives of counting probabilities. See for instance Bornemann \cite[(2.6)]{Born} and Forrester and Shen \cite[(2.1), (2.2)]{FS}. In view of Theorem~\ref{main} we are led to look for independent variables such that, for instance, the second smallest has the law of the distance to the second neighbour.

Let $\beta>0$. We take $\Sine_\beta$ to be the stationary bulk limit of the circular $\beta$ ensemble, with angles multiplied by the number of particles, as in Valk\'o and Vir\'ag \cite[Corollary~2]{VV}. Its intensity is $\lambda=1/(2\pi)$. Under the reduced Palm distribution at zero, we see the process from a typical point which we then remove. Write $0<Y_1<Y_2<\cdots$ for the successive points on the right, and $g_n$ for the continuous density of $Y_{n+1}$. In particular $Y_1$ is the distance to the next point. Valkó and Virág \cite[Theorem~1]{Palm} describe the Palm process, with the point at zero retained, by changing a boundary condition in the random operator. Qu and Valkó \cite[Propositions~9 and 10]{QV} identify the reduced Palm process and relate its intensity to the pair correlation function. We shall use the ordinary count.

Let $M_x$ count the points of $(0,x)$ and put
\[
 P(x,z)=\E z^{M_x},\qquad H(x,z)=\E^{!0}z^{M_x},\qquad
 J(x,z)=\E^{!0,x}z^{M_x}.
\]
The superscripts indicate that we have prescribed and removed the points shown. Thus we first measure an interval of length $x$ from a fixed origin, then from a typical particle, and finally ask how many points separate two particles at distance $x$. To specify the last observation at every $x>0$, put $r(x)=\sum_{n\ge0}g_n(x)$. We shall see in Section~\ref{sine} that $\lambda r(x)$ is the density of ordered pairs at $0,x$ and that $[z^n]J(x,z)=g_n(x)/r(x)$ gives a continuous version of these probabilities.

\begin{theorem}\label{twodel}
Fix $\beta>0$. For every $x>0$ we have $0<r(x)<\infty$, and $P,H,J$ are generating functions of sums of independent Bernoulli variables. Their parameters, written respectively in decreasing order as $\rho_i(x),\sigma_i(x),\tau_i(x)$, $i\ge1$, are smooth functions of $x$ with strictly positive derivatives and satisfy
\begin{equation}\label{bulkinter}
 1>\rho_i>\sigma_i>\rho_{i+1}>0,\qquad
 \sigma_i>\tau_i>\sigma_{i+1}.
\end{equation}
There are independent positive variables $T_i$ with distribution functions $\sigma_i$ such that the $m$th smallest has the law of $Y_m$ for each $m\ge1$.

At a fixed length $x$ put
\begin{equation}\label{bulkweights}
                 a_i(x)=\rho_i'(x)/\lambda,\qquad b_i(x)=\sigma_i'(x)/r(x).
\end{equation}
Both are probability distributions on $\{1,2,\ldots\}$. In the Bernoulli sum for $P$ remove an index chosen independently with law $(a_i)$. The remaining sum has generating function $H$. In the Bernoulli sum for $H$ the same operation with law $(b_i)$ gives $J$.
If the indices $I$ and $K$ have these respective distributions and $\Delta(W)=\sup_{0\le y\le1}|\Prob(W\le y)-y|$, then as $x\to\infty$
\begin{equation}\label{bulkuniform}
     \Delta(\rho_I(x))\asymp_\beta\Delta(\sigma_K(x))\asymp_\beta1/\log x .
\end{equation}
\end{theorem}
For a finite ensemble with a general weight the same question about the neighbours of a prescribed point arises, except that there need not be $m$ points to its right. We give the corresponding construction in Section~\ref{neighbours}.

For the second deletion in Theorem~\ref{twodel} we have changed the list of probabilities. We would like to obtain $J$ by making both deletions from the original list. Since $\rho_{k+1}<\sigma_k<\rho_k$ by \eqref{bulkinter}, we can write $\sigma_k$ as the mean of a variable taking only the values $\rho_k$ and $\rho_{k+1}$. But one of these two labels may already have been removed. We have to avoid choosing it again and still give the first label its prescribed law.

\begin{theorem}\label{joint}
Fix $\beta>0$ and $x>0$. Let $B_i$, $i\ge1$, be independent Bernoulli variables with parameters $\rho_i(x)$ as in Theorem~\ref{twodel}. Choose $I,K$ independently of each other and of the trials, with respective laws $(a_i),(b_k)$ of \eqref{bulkweights}. On extending the probability space if necessary, we can choose $L$ such that
\[
                L\in\{K,K+1\},\qquad L\ne I,
\]
with $(I,K,L)$ independent of the trials, so that
\[
        \sum_i B_i,\qquad \sum_{i\ne I}B_i,\qquad
        \sum_{i\notin\{I,L\}}B_i
\]
have generating functions $P(x,\cdot),H(x,\cdot),J(x,\cdot)$ respectively. Given $K=k$ and $L$, the last sum has the law of a sum of independent Bernoulli variables with parameters $\sigma_j(x)$, $j\ne k$.

For this choice, as $x\to\infty$,
\begin{equation}\label{jointbound}
 \sup_{0\le s,y\le1}
 \left|\Prob(\rho_I(x)\le s,\rho_L(x)\le y)-sy\right|
       \asymp_\beta\frac{1}{\log x}.
\end{equation}
Moreover, uniformly in $i\ge1$,
\[
  \sup_{0\le y\le1}\left|\Prob(\rho_L(x)\le y\mid I=i)-y\right|
        \asymp_\beta\frac{1}{\log x}.
\]
\end{theorem}

We choose the labels for each length separately. The index $K$ belongs to the intermediate list and can equal $I$. Given $K=k$ the first deletion still gives $H$, by independence of $I$ and $K$. The last two sums differ by $B_L$. Comparing their conditional means we find
\[
                 \E(\rho_L(x)\mid K=k)=\sigma_k(x).
\]
This determines the law of $L$ given $K$. We shall see in Section~\ref{last} how, given $K$ and $L$, the conditional law of the last sum determines that of $I$.

By \eqref{bulkuniform}, taking $y=1$ in \eqref{jointbound} shows that the order is best possible for the given law of $I$.

The two observations give rise to two factors in the generating function of the densities. By Theorem~\ref{twodel} we have for $z>0$
\[
 \frac{\sum_{n\ge0}g_n(x)z^n}{\lambda P(x,z)}
 =\frac{r(x)}{\lambda}\frac{H(x,z)}{P(x,z)}
                       \frac{J(x,z)}{H(x,z)} .
\]
As $x$ tends to infinity, $r(x)/\lambda$ tends to one and each of the last two quotients tends to $\log z/(z-1)$, with value one at $z=1$ (Proposition~\ref{quotient}). On comparing coefficients we shall see both factors again. For $a\in\R$ we obtain
\[
\begin{aligned}
 \frac{f_{n+1}(-R)}{\lambda_R\Prob(N_{-R}=n)}
     &\longrightarrow\frac{a}{e^a-1}
     &&\text{if}\quad\frac{n-\mu_R}{V_R}\longrightarrow a
                              && (R\to\infty),\\
 \frac{g_n(x)}{\lambda\Prob(M_x=n)}
     &\longrightarrow\left(\frac{a}{e^a-1}\right)^2
     &&\text{if}\quad\frac{n-x/(2\pi)}{2\log x/(\beta\pi^2)}\longrightarrow a
                              && (x\to\infty).
\end{aligned}
\]
Thus the factor which gave us the uniform law occurs once for the eigenvalue and twice for the spacing. Both limits are one at $a=0$, in particular within a bounded number of standard deviations of the mean. Corollary~\ref{localdensity} gives uniform error estimates when the normalized differences stay in a fixed compact set. If instead we fix $R>0$ or $x>0$ and vary $n$, both ratios decrease strictly with $n$, as we shall see in Section~\ref{densityratios}.

Let us now condition on there being $n$ points left after one deletion at the edge or after both deletions of Theorem~\ref{joint} in the bulk. Suppose again that the corresponding normalized difference tends to $a$. Then the distribution function of each parameter we remove tends to $\log(1+(e^a-1)y)/a$ at $y\in[0,1]$, with value $y$ when $a=0$. In the bulk the limiting law of the two parameters is a product. With the normalized difference itself in place of $a$, Corollary~\ref{givenrank} gives the order of the error, even for the second parameter given the first label.

\subsection{The label and the rank}

In the finite ensembles of \eqref{weights} let us allow the interval and the weight to depend on $N$. Suppose we know that after centring and scaling the largest eigenvalue converges in law to the largest point of $\AiB$. By Theorem~\ref{main} the same is true of the maximum of the independent variables. But the variable with label $1$ need not be the largest. We shall use convergence in law at \emph{every} fixed rank to follow even one label.

Suppose then that, with the same centring and scaling, the $k$th largest eigenvalue converges in law to the $k$th Airy point for every fixed $k$. We shall see in Theorem~\ref{edge} that each labelled variable converges in law, and that at every fixed level the law of the label we remove converges in total variation. For joint convergence in total variation of every fixed finite collection of labelled variables and order statistics of the whole independent family, it is necessary and sufficient that the largest eigenvalue converge in total variation. This additional condition holds for the three classical weights and whenever $\log w$ is concave. Under this condition we can even take all the labels together if we keep only the values above a fixed level.

\paragraph{Organization.}
In Section~\ref{s:steps} we count the points in three consecutive intervals. The joint generating polynomial does not vanish when all three variables lie in the open upper half-plane (Proposition~\ref{three}). We use this fact to prove strict motion of the zeros at finite size, even when we prescribe a point at the moving level. The same question for infinitely many points presents two difficulties. Two simple zeros may coalesce in a limit. In Section~\ref{tools} we compare two initial angles of a diffusion to prove simplicity directly. We also show how to differentiate the infinite product without losing part of the intensity. We apply the results to $\AiB$ in Section~\ref{flow} and prove Theorems~\ref{main} to~\ref{palm} in Section~\ref{laws}. In Section~\ref{labels} we pass from convergence at each fixed rank to convergence of the labelled variables (Theorem~\ref{edge}). The reader interested in the limiting processes can start at Section~\ref{tools}.

In Section~\ref{sine} we pass from the count to the successive neighbours of a typical point. In Section~\ref{angular} we estimate how the generating functions of the counts at the edge and in the bulk depend on the initial angle of the respective diffusions. We also prove Theorem~\ref{airmean}. In Section~\ref{uniform} we prove Corollary~\ref{localdensity} on the two densities. Here we shall use the location of the zeros once more, to estimate the generating function on the part of the circle left out by Theorem~\ref{strip}. In Section~\ref{arcs} we use mixed moments of characteristic polynomials to treat an arc at finite size and to identify $C_\beta(u)$ in Theorem~\ref{strip} for $\SinB$ and real $u$. In Section~\ref{accuracy} we prove Theorem~\ref{uniflabel} and \eqref{bulkuniform}, as well as the corresponding estimates for an arc. In Section~\ref{last} we come back to the original independent variables and prove Theorem~\ref{joint}. We then ask what the rank tells us about the variable we have removed.

\section{The motion of the zeros at finite size}\label{s:steps}

Let us count the points to the right of $s$. To see what happens when we move $s$ a little, we should know how many points we meet on the way. We shall thus give a separate variable to the points of a small interval next to $s$. This leaves us with three intervals. It will be important that we can do this on \emph{either} side of $s$.

\subsection{Three consecutive intervals}

We shall read the real line in increasing order, starting again on the left when we reach infinity. Thus the two outside intervals of a partition may form a single interval in this order. For $n\ge1$ and a positive measure $\mu$ on $\R$ put
\begin{equation}\label{integral}
 Z_n(c;\mu)=\frac1{n!}\int_{\R^n}\prod_{i<j}|x_i-x_j|^\beta
                          \prod_{j=1}^n c(x_j)\,\mu(\dd x_j),
                 \qquad Z_0(c;\mu)=1.
\end{equation}
We assume that $\int(1+|x|)^{\beta(n-1)}\mu(\dd x)<\infty$ and that the support contains at least $n$ points. Thus $0<Z_n(1;\mu)<\infty$. Take $c$ equal to $1$ for $x\le s$ and to $z$ for $x>s$. With $\mu(\dd x)=w(x)\,\dd x$ on $I$ and $n=N$ we recover $Q_s(z)$ by dividing \eqref{integral} by $Z_n(1;\mu)$.

\begin{proposition}\label{three}
Let $\beta>0$. Divide the line in the above order into three consecutive intervals and take $c$ constant on each of them. Empty intervals are allowed and a common endpoint is assigned to one of the intervals. If the three values are nonzero and their arguments can be chosen in an interval of length $\theta<\pi$, then
\begin{equation}\label{sector}
              |Z_n(c;\mu)|\ \ge\ \cos^n(\theta/2)\,Z_n(|c|;\mu).
\end{equation}
In particular the generating polynomial of the number of points in any one interval has only real nonpositive zeros.
\end{proposition}

For two values of $c$ the bound follows at once from the assertion about the zeros. Indeed, absorb the moduli in $\mu$ and take the two values to be $1$ and $e^{\ii\theta}$. If the generating polynomial has only real zeros, it is a product of at most $n$ factors $1-p+pz$ with $0\le p\le1$. At $z=e^{\ii\theta}$ the modulus of each factor is at least $\cos(\theta/2)$. To locate the zeros it suffices to prove nonvanishing for two values in a common open half-plane bounded by a line through zero. We can then take the values $1,z$ for any $z\notin(-\infty,0]$.

\proofof{Proposition~\ref{three}}
Let us first put masses $m_x>0$ at $M$ distinct sites $x$. Then
\[
 Z_n(c;\mu)=\sum_{|S|=n}\prod_{\substack{x,y\in S\\x<y}}|x-y|^\beta
                                      \prod_{x\in S}m_x c(x),
\]
where $S$ runs through the subsets of the sites. We proceed by induction on $M$, for all $0\le n\le M$ at once. For $n=0$ or $n=M$ there is only one term. For $n=1$ we can project the sum on the bisector of the sector. Suppose then that $2\le n<M$. To deal with two intervals on $M$ sites we shall use three intervals on $M-1$ sites. We shall then let the third value vary in a sector.

\paragraph{Two intervals.}
Take the values $1,e^{\ii\theta}$ as above, both present, with $0<\theta<\pi$. Choose three successive sites $q<p<a$ such that
\[
                         c(p)=1,\qquad c(a)=e^{\ii\theta}.
\]
Indeed some two neighbours on the line have different values. We may reverse the line to put an interior site first, and rotate and conjugate the values if necessary. Remove $p$ and denote the remaining measure by $\nu$. According as $p$ is absent or present, we obtain
\[
    Z_n(c;\mu)=C+m_p H(p),\qquad
    C=Z_n(c;\nu),\qquad H(y)=Z_{n-1}(c;|\,\cdot-y|^\beta\nu).
\]
At either neighbouring site $y=q,a$, $H(y)$ is the coefficient of $m_y c(y)$ in $C$. We shall first compare the arguments of $H(y)$ and $C$ at these two sites and then let $y$ run from $q$ to $a$.

Both $C$ and $H(y)$ are nonzero for $q\le y\le a$ by induction. Even at either end there remain at least $M-2\ge n-1$ sites for $H$. Take continuous arguments, starting at zero when the angle is zero, on the rectangle of positions $[q,a]$ and angles $[0,\theta]$. For $y=q,a$ we have
\[
                         C+tH(y)\ne0\qquad(t\ge0).
\]
We have simply replaced $m_y c(y)$ by $m_y c(y)+t$. If both values remain, $y$ is at the end of one of the two intervals in the cyclic order. In either case, giving $y$ a value of its own requires at most three intervals, and we can use the induction hypothesis at every intermediate angle. Consequently
\begin{equation}\label{endsarg}
                   |\arg H(y)-\arg C|<\pi\qquad(y=q,a).
\end{equation}

Let us now move $y$ from $q$ to $a$. Starting just after $y$ we meet first the sites with value $e^{\ii\theta}$ and then those with value $1$. For $q<y<a$ the logarithmic derivatives $\beta/(y-x)$ of the masses in $H(y)$ increase in this order. They are negative up to infinity and positive when we start again on the left.

Now every increasing sequence is the sum of a constant and a nonnegative linear combination of indicators of final segments. Multiplying all the masses by the same positive number leaves the argument of $H(y)$ unchanged. Let us therefore multiply the masses of a final segment by $t>0$. If all the sites of this segment have value $1$, the resulting polynomial in $t$ has no zero in the upper half-plane. Indeed for $\Im t>0$ the values $1,e^{\ii\theta},t$ belong to a common open half-plane and we have at most three intervals. For real $t>0$ the derivative of the argument is therefore nonpositive. It is the imaginary part of the sum of $1/(t-r)$ over the zeros $r$ of the polynomial. If the segment extends into the first interval, multiply all masses by $t$ and those of the complementary initial segment by $1/t$. The common factor has no effect on the argument. For the initial segment the derivative with respect to its multiplier is nonnegative, as we see by multiplying all values by $e^{-\ii\theta}$ and taking conjugates.

Applying the chain rule at $t=1$ we see that $\arg H(y)$ is nonincreasing for $q<y<a$, hence on $[q,a]$ by continuity. Consequently \eqref{endsarg} holds also at $p$. In particular $C+m_p H(p)\ne0$, which proves nonvanishing for two intervals. The factorization preceding the proof now gives \eqref{sector} in this case.

\paragraph{Three intervals.}
After absorbing moduli and rotating, let $P(1,v,e^{\ii\theta})$ denote the sum with the value of intermediate argument left free. The arguments need not occur in increasing order along the line. On either ray $\arg v=0,\theta$ we are back to two intervals, since any two of the three intervals are adjacent in the cyclic order. Let
\[
 m(\theta)=\min_{\substack{0\le u\le1\\0\le r\le\infty}}
       \frac{|P(1,r e^{\ii u\theta},e^{\ii\theta})|}{P(1,r,1)} .
\]
The quotient extends continuously at both ends in $r$. Simply divide above and below by the lowest or highest power of $r$ occurring in the denominator, whose corresponding coefficient is positive. Thus $m$ is continuous and $m(0)=1$.

Fix $0\le\phi\le\theta$. On the ray $\arg v=\phi$ we have $|v|=e^{-\ii\phi}v$. We can thus write $P(1,|v|,1)$ on this ray as a polynomial in $v$. As long as $m(\theta)>0$, consider
\[
      \frac{P(1,e^{-\ii\phi}v,1)}{P(1,v,e^{\ii\theta})},
                    \qquad 0\le\arg v\le\theta .
\]
The quotient is holomorphic in the open sector and continuous up to the boundary, including zero and infinity. On either ray the numerator is bounded in modulus by $P(1,|v|,1)$, and the denominator is bounded below in modulus by $\cos^n(\theta/2)$ times this same quantity. Apply the maximum modulus principle and take $v=r e^{\ii\phi}$. We obtain $m(\theta)\ge\cos^n(\theta/2)$ whenever $m(\theta)>0$. By continuity $m$ cannot vanish before $\pi$. This proves \eqref{sector} and completes the induction.

On a compact interval approximate $\mu$ by putting the mass of each cell of a partition at a site in that cell, respecting the three intervals. As the mesh tends to zero, the integrals converge by continuity of the product of distances, which vanishes on repeated sites. Finally exhaust the line by compact intervals and use $|x-y|\le(1+|x|)(1+|y|)$ in \eqref{integral}.
\end{proof}

\begin{remark}\label{four}
We cannot replace three intervals by four for every $\beta$. Take $n=2$, sites $0,2,3,6$ with respective masses $1,2^{-\beta},2^\beta,6^{-\beta}$, and values $1,z,1,z$. Each pair of neighbours in the cyclic order has weight one, so that
\[
                 Z_2(c;\mu)=6^\beta+4z+3^{-\beta}z^2 .
\]
The discriminant $16-4\cdot2^\beta$ is negative for $\beta>2$. This is the four variable example of Choe, Oxley, Sokal and Wagner \cite[Example~13.1]{COSW} after multiplying the variables at $2$ and $6$ by $3^{\beta/2}$ and those at $0$ and $3$ by $3^{-\beta/2}$. The exceptional coefficient is then $2^\beta$. The obstruction persists for smooth positive weights by concentrating the four masses in small intervals about the sites and adding a small positive density on a bounded interval containing them.
\end{remark}

\subsection{Simplicity and interlacing of the zeros}

When we prescribe a point at $s$ we multiply the weight of each remaining point $x$ by $|x-s|^\beta$. Let us therefore allow a power $b\ge0$ at $s$. For $n\ge1$ write
\[
 \nu(\dd x)=|x-s|^b w(x)\,\dd x,\qquad
 c(x)=\one_{\{x\le s\}}+z\one_{\{x>s\}},\qquad
 P_{n,b}(s,z)=Z_n(c;\nu).
\]
Here $w\ge0$ is continuous and positive in a neighbourhood of $s$ and
$\int_{\R}(1+|x|)^{\beta(n-1)+b}w(x)\,\dd x<\infty$. We extend a weight on $I$ by zero. Put $P_{0,b}=1$. The generating function of the count is $P_{n,b}(s,z)/P_{n,b}(s,1)$. For $b>0$, moving $s$ changes the law of the points as well as the interval in which we count them.

\begin{proposition}\label{finitezeros}
For every $\beta>0$ and $b\ge0$ the polynomial $P_{n,b}(s,\cdot)$ has $n$ simple negative zeros. They are continuously differentiable in $s$, with strictly negative derivatives, and strictly interlace the zeros of $P_{n-1,b+\beta}(s,\cdot)$. They are smooth wherever $w$ is smooth and positive.
\end{proposition}

The zeros are real by Proposition~\ref{three} and negative since every coefficient is positive. For the other assertions, let us keep the level $s$ fixed and prescribe a point at $y$, which we shall move towards $s$ from either side. Write
\begin{equation}\label{insert}
 P(z)=P_{n,b}(s,z),\qquad
 D(y,z)=Z_{n-1}(c;|\,\cdot-y|^\beta\nu),\qquad
 D(s,z)=P_{n-1,b+\beta}(s,z).
\end{equation}
Only the distances from $y$ enter $D$, so \eqref{insert} makes sense even at $y=s$ when $b>0$. Thus
\begin{equation}\label{allsigns}
        P'(z)=\int_s^\infty D(y,z)\,\nu(\dd y).
\end{equation}
We shall see that at a zero of $P$ we can shorten the interval in \eqref{allsigns} as much as we like without reversing the sign. We can even go to the other side of $s$.

\begin{lemma}\label{signs}
Let $r$ be a zero of $P$. For any ordinary interval $A$ with one endpoint at $s$ put
\[
                     L_A(z)=\int_A D(y,z)\,\nu(\dd y).
\]
If $P'(r)=0$ then $L_A(r)=0$. Otherwise $L_A(r)/P'(r)\ge0$.
\end{lemma}

\proofof{Lemma~\ref{signs}}
Add $u$ to the value of $c$ on $A$. By Proposition~\ref{three},
\[
 G(u,z)=Z_n(c+u\one_A;\nu)\ne0\qquad(\Im u>0,\ \Im z>0).
\]
Indeed the three values are $1,z,1+u$ or $1,z,z+u$, and their arguments lie in an interval of length less than $\pi$. Since $G(0,z)=P(z)$ and $\partial_uG(0,z)=L_A(z)$, factoring in $u$ gives
\[
                 \Im\frac{L_A(z)}{P(z)}\le0\qquad(\Im z>0).
\]
As before we have a sum of reciprocals, this time evaluated at $u=0$. A pole at $r$ of this real rational function must be simple with positive residue, as we see by approaching $r$ along the rays $r+t e^{\ii\phi}$, $0<\phi<\pi$. This proves both assertions.
\end{proof}

For $b>0$ put
\begin{equation}\label{signed}
          B_{n,b}(s,z)=\int_{\R}\frac{c(y)}{s-y}D(y,z)\,\nu(\dd y).
\end{equation}
Let $r$ be a zero of $P$. Since $r<0$, at $z=r$ the coefficient $c(y)/(s-y)$ is positive on \emph{both} sides of $s$. On the left it is $1/|y-s|$ and on the right it is $-r/|y-s|$. Writing
\[
                  \frac1{|y-s|}=\int_0^\infty
                                  \one_{\{|y-s|<t\}}\frac{\dd t}{t^2}
\]
and using Lemma~\ref{signs} on each side gives
\begin{equation}\label{exactsign}
               \operatorname{sgn} B_{n,b}(s,r)=\operatorname{sgn} P'(r),
                     \qquad \operatorname{sgn}0=0.
\end{equation}
Indeed when $P'(r)\ne0$ the integral over $(s,s+t)$ tends to $P'(r)$ as $t\to\infty$ by \eqref{allsigns}. The integrals are absolutely convergent, since near $s$ we have only the power $|y-s|^{b-1}$ and $D$ is continuous in $y$ by dominated convergence.

\proofof{Proposition~\ref{finitezeros}}
The two derivatives we need are
\begin{align}
 \partial_s P_{n,b}(s,z)&=
 \begin{cases}
    (1-z)w(s)D(s,z),&b=0,\\
    b B_{n,b}(s,z),&b>0,
 \end{cases}\label{derP}\\
 \left.\partial_y D(y,z)\right|_{y=s}
       &=\beta B_{n-1,b+\beta}(s,z) \qquad(n\ge2).\label{derD}
\end{align}
In \eqref{derP} we move the level. When $b=0$ each coordinate crossing $s$ contributes the difference $1-z$. For $b>0$ the weight vanishes there. In \eqref{derD} we keep the level fixed and differentiate only the factor $|x-y|^\beta$ of each remaining point. At $y=s$ this gives the factor $\beta/(s-x)$ times $|x-s|^{b+\beta}$ when we include the original power.

To justify the differentiations even for powers less than one, observe that on a compact neighbourhood of $s$ the translates of $x_+^\alpha$ for $\alpha>0$ are continuously differentiable in $L^1$, by local absolute continuity and continuity of translation of the locally integrable derivative. The same holds for $(-x)_+^\alpha$. Here $w$ is bounded. Away from this neighbourhood the moment assumption dominates both the factors and their first derivatives after using the bound on the product of distances. Thus we may differentiate one coordinate at a time in the product integral. For the jump at $b=0$ the same conclusion follows by integrating over the interval swept out by the level and using continuity at $s$.

Suppose that $P(r)=D(s,r)=0$. This is impossible for $n=1$. For $n\ge2$ we must have
\[
                         \left.\partial_yD(y,r)\right|_{y=s}=0 .
\]
Indeed, if this derivative were nonzero, the integrals of $D(y,r)$ over two sufficiently short intervals on opposite sides of $s$ would have opposite signs, contrary to Lemma~\ref{signs}. Now \eqref{derD} and \eqref{exactsign} in degree $n-1$ show that $r$ is a multiple zero of $D(s,\cdot)$.

But any multiple zero of $P$ is a zero of $D(s,\cdot)$. Simply divide the vanishing integral in Lemma~\ref{signs} by $\nu(A)$ and let $A$ shrink to $s$. We could thus continue down to a multiple zero in degree one. This excludes both common and multiple zeros.

Taking the same limit in the inequality of Lemma~\ref{signs} we now have
\[
                              \frac{D(s,r)}{P'(r)}>0 .
\]
Thus $D(s,\cdot)$ changes sign between any two successive zeros of $P$. This gives strict interlacing, and \eqref{derP} and \eqref{exactsign} give $r'(s)=-\partial_s P_{n,b}(s,r)/P'(r)<0$ for each zero $r=r(s)$.

Finally, if $w$ is smooth near $s$, choose a smooth function $\psi$ supported in this neighbourhood and equal to one near $s$. For the level $s+h$ make the change of variables $x\mapsto x+h\psi(x)$ in every coordinate. For small $h$ it is increasing and sends $s$ to $s+h$. All differences, including those from the level, are multiplied by positive factors $1+h(\psi(x)-\psi(y))/(x-y)$ bounded away from zero. Their powers can be differentiated to every order under the integral, since the divided differences are bounded and the changes in $w$ are on a compact set. This proves smoothness of the coefficients and hence of the simple zeros.
\end{proof}

In the notation of \eqref{QF} we have proved the finite assertions about the two lists of zeros, since
\begin{equation}\label{switch}
         Q_s(z)=\frac{P_{N,0}(s,z)}{P_{N,0}(s,1)},\qquad
         F_s(z)=w(s)\frac{P_{N-1,\beta}(s,z)}{P_{N,0}(s,1)}
\end{equation}
by \eqref{der} and \eqref{derP}. The denominator is independent of $s$. On dividing $F_s$ by $F_s(1)$ the factor $w(s)$ disappears. Thus the zeros of $F_s$ are continuously differentiable even when $w$ is only continuous.

\begin{remark}\label{classical}
For $\beta=1$ we can also see why the parameters in \eqref{prod} are nonincreasing by first putting the eigenvalues on a grid. Approximate $w(x)\,\dd x$ by a measure on finitely many strictly increasing nodes $x_i$ with positive masses $m_i$. The minors of order $N$ of the matrix with columns $m_i(1,x_i,\ldots,x_i^{N-1})^\top$ are precisely the weights of the configurations of $N$ points. Let $S$ be the random set of occupied indices. By Purbhoo \cite[Theorem~1.1]{Pur}, $\E\prod_{i\in S}z_i$ is real stable, that is, it does not vanish when all the $z_i$ are in the open upper half-plane.

As we increase the level past a node we remove one index from the set of nodes above it. Let $A$ be the set of indices above the level and write $Q_A(z)=\E z^{|S\cap A|}$. Consider the kernel polynomial of Alishahi and Barzegar \cite[Section~4]{AB},
\[
       g_A(\mathbf z)=\E\prod_{i\in A}(z_i-\one_{\{i\in S\}}),
       \qquad g_A(x,\ldots,x)=x^{|A|}Q_A(1-1/x).
\]
Its diagonal zeros are the Bernoulli parameters of the count, including possible zeros. Deleting $j$ from $A$ replaces $g_A$ by $\partial_j g_A$. By \cite[Propositions~2.11, 4.4, 4.6 and 4.8]{AB} the polynomial is real stable and the new diagonal zeros interlace the old ones. Thus none of the parameters, arranged in decreasing order and completed by zeros, can increase.

For any two levels use the same grid in the approximation at the end of the proof of Proposition~\ref{three}. At either level the monic polynomial $x^N Q_A(1-1/x)$ has the same nonzero roots as the diagonal polynomial above. Passing to the limit gives the asserted monotonicity by continuity of the ordered roots.

For $\beta=4$ the decimation identities of Forrester and Rains \cite[Theorems~5.1 and 5.3]{FR}, generalized by Forrester \cite[Theorem~2, (1.16)]{For} with $r=1$, apply to the Gaussian ensemble and to Laguerre and Jacobi ensembles with positive endpoint exponents. Keeping the even ranks among $2N+1$ points at $\beta=1$ gives $N_s$ in law as $\lfloor X_s/2\rfloor$, where $X_s$ counts the points above $\sqrt2\,s$, $s/2$ and $s$ respectively in the normalization of \eqref{weights}. Each positive endpoint exponent $\nu$ in the target weight corresponds to $\nu/2-1$ in the original weight. If $P$ is the generating function of $X_s$, then
\[
           yQ_s(-y^2)=\Im\big((1+\ii y)P(\ii y)\big).
\]
Indeed the powers $2j$ and $2j+1$ both contribute $y(-y^2)^j$. As $y$ increases from zero to infinity, the continuous argument of $(1+\ii y)P(\ii y)$ increases from zero to $(N+1)\pi$, by the Bernoulli factorization at $\beta=1$. Its crossings of $\pi,\ldots,N\pi$ give the $N$ simple negative zeros. This argument uses the particular weights in the decimation identities.
\end{remark}

\subsection{The neighbours of a prescribed point}\label{neighbours}

In \eqref{weights} let us prescribe and remove a point at $a\in I$, with $N\ge2$. We want to count the remaining $n=N-1$ points in $(a,t)$, $a<t<\sup I$. The change of variables
\[
                u=\frac1{x-a},\qquad s=\frac1{t-a}
\]
sends this interval to $(s,\infty)$. Since $|x-y|=|u-v||x-a||y-a|$ for $v=1/(y-a)$, the new measure is the image of
\[
                     |x-a|^{\beta(N-1)}w(x)\,\dd x.
\]
The image measure satisfies the moment condition for $n$ points, and its density is continuous and positive near each such $s$. Indeed the moment introduces at most the power $|x-a|^{-\beta(N-2)}$ near $a$. There may be a gap elsewhere, which is why we required positivity only near $s$ in Proposition~\ref{finitezeros}.

Consequently the parameters of the count in $(a,t)$ have positive derivatives in $t$. They tend to zero as $t\downarrow a$, since their sum does. Taking them as distribution functions of independent variables and subtracting $a$, we obtain independent distances whose $m$th smallest has the law of the distance to the $m$th point on the right, for every $1\le m<N$. We put any missing mass at $+\infty$, as we must when there are fewer than $m$ points on the right.

\section{The motion of the zeros in the limiting processes}\label{tools}

In the two limiting processes we shall count the turns of an angle. If we add a period $p$ to the initial angle, we count one more point. The generating function is thus multiplied by $z$. We shall compare two initial angles less than a period apart. The difficulty is that the diffusion coefficient vanishes precisely at the angle at which we need a strict inequality.

\subsection{Two initial angles}

Let $p>0$ be a period, and consider a smooth function $h=h(t,y,z)$ of time $t$ and angle $y$, holomorphic in $z\ne0$, real for real $z\ne0$, with
\begin{equation}\label{back}
 h(t,y+p,z)=zh(t,y,z),\qquad h_t+a h_{yy}+b h_y+c h=0 .
\end{equation}
Time and angle range over $\R$. The coefficients are real, smooth, periodic in $y$ with period $p$, and independent of $z$. We suppose that $a>0$ off $p\Z$, $a(t,0)=0$ and $b(t,0)>0$. We use diffusions with a smooth square root of $2a$, allowing this root to change sign.

At a negative zero of $h$ we want to show that $h_z$ does not vanish. Now $h_z(y+p)=h(y)+zh_z(y)$. Thus if we multiply by $h(y)$ and subtract $h_z(y)h(y+p)$, we are left with $h(y)^2$. Let us make the same comparison at two arbitrary angles. For $y<v<y+p$ put, suppressing $t,z$,
\begin{equation}\label{dh}
 D_h(y,v)=
 \begin{cases}
  \Im\big(\overline{h(y)}h(v)\big)/\Im z,&z\notin\R,\\
  h(y)h_z(v)-h_z(y)h(v),&z<0.
 \end{cases}
\end{equation}
The second expression is the limit of the first as $z$ tends to a negative real number. In either case $D_h(y,y)=0$ and $D_h(y,y+p)=|h(y)|^2$.

\begin{lemma}\label{speed}
Fix a nonreal or negative $z$. Suppose $D_h\ge0$ on the whole strip $y<v<y+p$ for every $t$, and $h(T,0,z)\ne0$ for arbitrarily large $T$. Then $D_h(0,v)>0$ for $0<v<p$ at every time. In particular $h(t,0,z)$ cannot vanish at a nonreal $z$, and at a negative zero we have
\begin{equation}\label{strictspeed}
             h_z(t,0,z)\ne0,\qquad h_y(t,0,z)/h_z(t,0,z)<0 .
\end{equation}
Thus a negative zero of $h(t,0,\cdot)$ has strictly negative derivative in $t$.
\end{lemma}

\proofof{Lemma~\ref{speed}}
We shall first use the two angles to prove simplicity. To prove strict motion we shall bring the two angles together, which requires a second argument at zero.

For two independent diffusions with generator $a\partial_{yy}+b\partial_y$, $D_h$ satisfies the backward equation with the sum of the two generators and potential $c(t,y)+c(t,v)$. In the triangle $0<y<v<p$ it is strictly positive. Indeed, if it vanished at an interior point at time $t$, the strong parabolic minimum principle, with time reversed, would give zero throughout the triangle at every time $T>t$. We can apply the principle along compact subdomains joining any two interior points, multiplying by an exponential of time there to give the bounded potential the required sign. By continuity we would have $D_h(T,0,p)=|h(T,0,z)|^2=0$ at all such times.

At $(0,v)$ stop the two diffusions on leaving a small rectangle about this point or after a short time, whichever comes first. Choose the closed rectangle inside the strip, with second coordinate in $(0,p)$, and choose the time and rectangle so that the first drift is at least some $\delta>0$. If $\tau$ is the elapsed stopping time, the expected first angle at stopping is at least $\delta\E\tau>0$. With positive probability the two angles therefore lie in the triangle. By Itô's formula the value at the start is the expectation at stopping with the positive weight given by the exponential of the integrated potential. The value is thus positive. This proves the first assertion and excludes nonreal and multiple negative zeros by \eqref{dh}.

Let $z$ now be a negative zero at time $t_0$. Write $l=h_z$ and work near $(t_0,0)$ where $l$ does not vanish. To show that $h_y$ does not vanish at the zero we consider the derivative of $h/l$. Since $l(y)l(v)>0$ in this neighbourhood, we can divide the real determinant in \eqref{dh} by $(v-y)l(y)l(v)$ and let $v$ decrease to $y$. We obtain
\[
 V=-\partial_y(h/l)\ge0 .
\]
Since $h$ and $l$ satisfy the same equation, their quotient satisfies the differential equation in \eqref{back} with drift $B=b+2a l_y/l$ and potential zero. On differentiation,
\[
              V_t+aV_{yy}+(a_y+B)V_y+B_y V=0 .
\]
For small positive angles $V$ is strictly positive by the same minimum principle. Otherwise $h/l$ would be constant on an interval at a later time, contrary to strict positivity of $D_h$ in the triangle. At zero $a_y+B=b>0$. Stopping the diffusion with this new drift in a small interval about zero, as above, gives $V(t_0,0)>0$. At the zero itself $h_y/l=-V$. Finally, \eqref{back} gives $-h_t/h_z=b(t_0,0)h_y/h_z$ there.
\end{proof}

\subsection{The sign of the determinant in the strip}

Suppose first that we stop at a finite time $T$ with smooth terminal data. Run two independent diffusions from $y,v$ up to the first meeting of their angles modulo $p$ or time $T$. Since the two boundary values in \eqref{dh} are nonnegative, the same stopped expectation as in the proof of Lemma~\ref{speed} gives $D_h\ge0$ if the terminal determinant is nonnegative. One can first stop at large absolute angles. On a bounded time interval all drifts, noise coefficients and potentials are bounded. The maximum absolute displacement has exponential moments of every order by the exponential martingale inequality. The multiplier in \eqref{back} gives at most exponential growth in the angles for the functions and their $z$ derivatives, so we may remove the additional stopping.

We need the sign condition for both the terminal function and its derivative. Integration over a full turn allows us to pass from one to the other. If $g(y+p)=zg(y)$ put
\[
         \mathcal T g(y)=\int_y^{y+p}g(u)\,\dd u .
\]
Then $(\mathcal T g)'=(z-1)g$. Moreover, if $D_g\ge0$ then $D_{\mathcal T g}\ge0$. Indeed for $y<v<y+p$ put $A=\int_y^v g$ and $B=\int_v^{y+p}g$. The two values of $\mathcal T g$ are $A+B$ and $B+zA$, whence
\[
 D_{\mathcal T g}(y,v)=|A|^2+
 \int_y^v\int_v^{y+p}\big\{D_g(u,w)+D_g(w,u+p)\big\}\,\dd w\,\dd u .
\]
Both pairs of arguments are in the required order. For $z<0$ the formula follows by continuity, or by differentiating $B+zA$ in $z$.

Choose a smooth nondecreasing $L_\epsilon$ on $[0,p]$ going from zero to one with derivative supported in $(p-\epsilon,p)$, $0<\epsilon<p$. For $j\in\Z$, $0\le r<p$, take
\begin{equation}\label{templates}
 g_\epsilon(jp+r)=z^j L_\epsilon'(r),\qquad
 \mathcal T g_\epsilon(jp+r)=z^j\{1+(z-1)L_\epsilon(r)\}.
\end{equation}
For $g_\epsilon$ the determinant is zero in one period and the product of the two derivatives of $L_\epsilon$ times $|z|^{2j}$ across a boundary. We may thus use any of $g_\epsilon,\mathcal T g_\epsilon,\mathcal T^2g_\epsilon/p$.

For a finite time interval the expectation of the terminal data for the diffusion with coefficients $a,b$ and $c=0$ solves \eqref{back}. Indeed we can first differentiate in the starting angle. The first variation solves a linear stochastic equation with bounded coefficients. Successive variations have additional terms which are products of lower variations with bounded coefficients. The moment inequalities for stochastic integrals and Gronwall's inequality give moments of every order by induction, and the same bounds applied to difference quotients justify the differentiations. Conditioning over an initial interval of length $\delta$ and applying Itô's formula to the spatial function at time $t+\delta$ gives the backward equation on letting $\delta$ tend to zero. Further time derivatives follow from the equation.

\begin{lemma}\label{smoothlimit}
Suppose the operator in \eqref{back} is hypoelliptic. If solutions converge in $L^2_{\rm loc}$ on an open time and angle domain, they converge there with all derivatives, uniformly on compact sets, to a smooth solution. For holomorphic dependence on $z\ne0$, locally uniform bounds in $L^2_{\rm loc}$ and convergence there for each $z$ give the same conclusion locally uniformly in $z$, including $z$ derivatives.
\end{lemma}

\proofof{Lemma~\ref{smoothlimit}}
The distributional solutions form a closed subspace of $L^2_{\rm loc}$. The map to their smooth representatives has closed graph, since convergence in either space implies distributional convergence. The closed graph theorem for Fréchet spaces gives continuity. For the last assertion we can thus apply Cauchy's formula on small circles, using the uniform bounds for every spatial and time derivative and dominated convergence.
\end{proof}

\subsection{Removing a term from a sum of independent Bernoulli variables}

At one value of $x$ suppose that the generating function of a count has only simple negative zeros, positive constant term and order zero. Hadamard's factorization theorem gives
\begin{equation}\label{factor}
 F(x,q)=\prod_i(1+(q-1)\rho_i(x)),\qquad \rho_i(x)=1/(1-s_i(x)),
\end{equation}
where the $s_i$ are the zeros in decreasing order. Indeed their reciprocals are absolutely summable and normalization at $q=1$ fixes the constant. Thus the count has a representation as a sum of independent Bernoulli variables. We now take $x$ increasing in the direction in which the count increases, so that $x=-s$ at the Airy edge.

\begin{lemma}\label{removal}
Suppose \eqref{factor} holds on an open interval, with finitely or countably many factors, at least one, $1>\rho_1>\rho_2>\cdots>0$ and $\rho_i'>0$. Suppose $F$ is of order zero in $q$, continuously differentiable in $x$ locally uniformly in $q$, and $\mu(x)=\sum_i\rho_i(x)=\partial_q F(x,1)$. In the infinite case assume that at each $x$ there is a finite $C_x$ such that
\begin{equation}\label{growthhyp}
          p_n'(x)\le C_x n^2 p_n(x),\qquad p_n(x)=[q^n]F(x,q),\quad n\ge1 .
\end{equation}
Then $\sum_i\rho_i'=\mu'(x)>0$ at every $x$ and
\begin{equation}\label{del}
 \frac{\partial_x F(x,q)}{q-1}
  =\sum_{i}\rho_i'(x)\prod_{\ell\ne i}(1+(q-1)\rho_\ell(x)),\qquad q\in\C .
\end{equation}
The quotient continued at $1$ has precisely one zero in each gap between consecutive zeros of $F$, all simple, and no others.
\end{lemma}

It is the equality $\sum_i\rho_i'(x)=\mu'(x)$ which will allow us to choose a label with total probability one.

\begin{proof}[Proof of Lemma~\ref{removal}]
Fix $x$ in the interval and put $p_n=[q^n]F$. In the finite case the product rule gives \eqref{del} directly. Write $D$ for its left side. In the infinite case we first keep the possible difference of the two derivatives. By monotonicity and Fatou's lemma
\[
 c=\mu'(x)-\sum_j\rho_j'(x)\ge0.
\]
We cannot yet discard $c$. For $h>0$ put $\Delta_j=\rho_j(x+h)-\rho_j(x)$. These differences are positive and sum to $\mu(x+h)-\mu(x)$. By the mean value theorem, for $0<q<1$,
\[
 \frac{\log F(x+h,q)-\log F(x,q)}{(q-1)h}
 =\frac{\mu(x+h)-\mu(x)}h+\sum_j\frac{\Delta_j}h
 \left(\frac1{1+(q-1)\xi_j}-1\right)
\]
for some $\rho_j(x)\le\xi_j\le\rho_j(x+h)$. For $0<h<h_0$ with $[x,x+h_0]$ in the interval the tail after $m$ in the sum has modulus at most $\sup_{x\le y\le x+h_0}|\mu'(y)| (1-q)\rho_{m+1}(x+h_0)/q$. Thus with $F_{-j}$ denoting the product in \eqref{factor} omitting $j$,
\begin{equation}\label{mass}
 D(x,q):=\frac{\partial_x F(x,q)}{q-1}
 =cF(x,q)+\sum_j \rho_j'(x)F_{-j}(x,q).
\end{equation}
The right-hand side is entire since on each compact set all products are bounded by $\exp(|q-1|\mu(x))$. Thus \eqref{mass} holds for all $q$.

\emph{Why no mass is lost.}
In the infinite case write $D_n=[q^n]D$. Since $(1-\rho_j)[q^n]F_{-j}\le p_n$, we have
\[
 cp_n\le D_n\le \frac{\mu'}{1-\rho_1}p_n,\qquad
 p_n'=D_{n-1}-D_n,\qquad D_{-1}=0 .
\]
If $n\ge1$, \eqref{growthhyp} thus gives, after increasing the constant,
\[
 c p_{n-1}\le p_n'+D_n\le C_x n^2 p_n .
\]
If $c>0$ this gives $p_n\ge p_0(c/C_x)^n/(n!)^2$ for all $n$. In particular taking $n$ proportional to $\sqrt r$ with a sufficiently small constant would give $\log F(x,r)\gg_x\sqrt r$ as $r\to\infty$, since $p_0>0$ and $n!\le n^n$. This contradicts the assumption of order zero. Thus $c=0$.

\emph{Interlacing.}
In both cases, away from the zeros of $F$, equation \eqref{del} gives
\[
 \frac{D(x,q)}{F(x,q)}=\sum_j\frac{\rho_j'(x)}{1+(q-1)\rho_j(x)}.
\]
The series converges locally uniformly there, has strictly negative imaginary part in the upper half-plane and has strictly negative derivative
\[
 -\sum_j\frac{\rho_j'(x)\rho_j(x)}{(1+(q-1)\rho_j(x))^2}
\]
on the real line away from the poles. The residues are positive. Hence the quotient goes from $+\infty$ to $-\infty$ between successive poles, with a unique simple zero. On $(s_1,\infty)$, where $s_1$ is the largest zero of $F$, all terms are positive. To the left of the last pole in a finite product they are all negative. At each pole $D$ is nonzero by \eqref{del}. This proves strict interlacing.
\end{proof}

\section{Counting the Airy points}\label{flow}

To count the points of $\AiB$ above $s$ we use the description of the Airy process in terms of a diffusion.

Put $\sigma=2/\sqrt\beta$. By Ramírez, Rider and Virág \cite[Theorem~1.2]{RRV}, the number of explosions of the diffusion
\begin{equation}\label{ric}
          \dd p=(t-p^2)\,\dd t+\sigma\,\dd B_t,\qquad
                                  p(s)=+\infty ,
\end{equation}
restarted at $+\infty$ each time it reaches $-\infty$, has the law of $N_s$. Indeed, in their notation, take $\lambda=-s$ and $\Lambda_{k-1}=-l_k$. The event $\{\Lambda_{k-1}<-s\}$ has the same probability as the event that the diffusion explodes at least $k$ times. We use Brownian increments on the whole real line, so that the starting time $s$ can be negative. We shall use this description for one level at a time. In particular we need no identification of the explosion times of one diffusion with the points of the Airy process.

\subsection{The initial angle}

Consider on a compact time interval the linear system
\begin{equation}\label{linear}
            \dd u=v\,\dd t,\qquad
            \dd v=tu\,\dd t+\sigma u\,\dd B_t .
\end{equation}
Until a zero of $u$ we have \eqref{ric} for $p=v/u$. For two solutions driven by the same Brownian motion, since $u_1,u_2$ have finite variation,
\begin{equation}\label{ordinary}
                   \dd(u_1v_2-u_2v_1)=0.
\end{equation}
Thus the matrix $U_{s,T}$ taking initial values at $s$ to values at $T$ has determinant one. Start from $e(x)=(\sin x,\cos x)^{\mathrm T}$ and follow the angle continuously from $x$, writing $\Phi_{s,T}(x)$ for its value at $T$. In particular $p=\cot\Phi_{s,T}(x)$ off the zeros of $u$. Whenever $u$ vanishes we have $v\ne0$ and $u'=v$. The angle therefore crosses a multiple of $\pi$ in the increasing direction with derivative one. Starting at $x=0$ we can count all the explosions in this way.

The initial angle now plays the part of the first pivot at finite size. Taking the determinant of $U_{s,T}e(x)$ and its derivative in $x$ gives
\[
                     \partial_x\Phi_{s,T}(x)=\frac1{\|U_{s,T}e(x)\|^2}>0 .
\]
By linearity and continuity of the lift from $T=s$,
\begin{equation}\label{period}
                    \Phi_{s,T}(x+\pi)=\Phi_{s,T}(x)+\pi.
\end{equation}
For $0\le x<\pi$ let $N_{s,T}(x)=\lfloor\Phi_{s,T}(x)/\pi\rfloor$. By the direction of the crossings it is nondecreasing in $T$, and
\begin{equation}\label{floor}
      N_{s,T}(0)\le N_{s,T}(x)\le N_{s,T}(0)+1.
\end{equation}
Since the limiting count at zero has the law of $N_s$, these counts stabilize almost surely. We denote the limits by $N_s(x)$, using parentheses to distinguish the count along a path from the count $N_s$ of Airy points. The limits exist simultaneously for all $x\in[0,\pi)$ by \eqref{floor}.

We shall need a condition which ensures that an explosion occurs in a given interval whatever the initial angle. We use the test functions of Ramírez, Rider and Virág \cite[Section~4]{RRV} and translate them as in the matrix arguments of Dauvergne and Virág \cite[p.~12, after (10)]{DV} and Baslingker \cite[Section~2.1, (2.1)]{Bas}. For a nonzero smooth real function $\phi$ of compact support in an open interval in $(s,\infty)$ put
\begin{equation}\label{control}
 Y_\phi=\int(\phi'^2+t\phi^2)\,\dd t+\sigma\int\phi^2\,\dd B_t .
\end{equation}
In the absence of an explosion in this interval, $p-\sigma B$ is absolutely continuous on the support. By \eqref{ric} and integration by parts,
\[
 Y_\phi=\int(\phi'^2+p^2\phi^2)\,\dd t+\int\phi^2\,\dd p
                         =\int(\phi'-p\phi)^2\,\dd t\ge0 .
\]
Thus $Y_\phi<0$ forces an explosion. Tests on $k$ disjoint intervals give $k$ independent nondegenerate Gaussian variables. With positive probability they are all negative.

\begin{lemma}\label{concave}
For $\AiB$ and each $k\ge1$, the law of $l_k$ has a positive continuous log concave density $f_k$ on $\R$. Both $P_k$ and $1-P_k$ are log concave.
\end{lemma}

\proofof{Lemma~\ref{concave}}
We have $\Prob(l_k>s)>0$ for each $s$ and $k$, by the tests in \eqref{control}. Also $\Prob(l_1<s)>0$ for every $s$, by the left tail in \cite[Theorem~1.3]{RRV} and monotonicity. By \cite[Corollary~5(2)]{BKM} and marginalization, the law of $l_k$ is log concave. Its support is therefore an interval and what we have just proved shows that the interval is $\R$. We use its positive continuous density $f_k$. Integrating a log concave density over a half-line gives log concave functions of the endpoint, so both $P_k$ and $1-P_k$ are log concave.
\end{proof}

\subsection{Estimates for the number of crossings}

The generating function $Q_s$ will be evaluated at negative real numbers of arbitrarily large modulus. We first give a bound which permits this. We shall also need to know how unlikely it is that there are very few points above a large negative level. We shall use the estimates of Ramírez, Rider and Virág \cite[Theorem~1.3]{RRV},
\begin{equation}\label{rrvtail}
    \log P_1(a)\sim-\frac{2\beta}3a^{3/2},\qquad
    \log q_0(-a)\sim-\frac{\beta}{24}a^3
                                    \quad(a\to\infty).
\end{equation}

\begin{lemma}\label{tail}
For $\beta>0$ and $s$ in any fixed compact interval, there are constants $c,C>0$ such that
\begin{equation}\label{tails}
         e^{-C n^2}\le P_n(s)\le C e^{-c n^2},\qquad n\ge1 .
\end{equation}
The upper bound holds uniformly for $s\ge-n^{2/3}/4$ and also on each fixed half-line $[s_0,\infty)$. For all $s\ge0$ and $n\ge1$ we have
\begin{equation}\label{broad}
                   P_n(s)\ge \exp\{-C_\beta n(s^{3/2}+n)\}.
\end{equation} As $R\to\infty$,
\begin{equation}\label{left}
      \E N_{-R}=O_\beta(R^{3/2}),\qquad
      \Prob(N_{-R}<i)\le e^{-c_{\beta,i}R^3}
             \quad\text{for each fixed }i\ge1
\end{equation}
for $R\ge R_{\beta,i}$, where $c_{\beta,i}>0$.
\end{lemma}

For the upper bound in \eqref{tails} on a fixed half-line one can also use Zhong \cite[Proposition~3.1, (3.1)]{Zhong}. Taking $\eta=15$ and $\lambda=(n/15)^{2/3}$ there gives the bound for $s\ge-(n/15)^{2/3}$ for large $n$. For integer $\beta$ see also \cite[Proposition~2.4]{ZhongLDP}. For the second estimate in \eqref{left}, Baslingker \cite[Theorem~1.5(3)]{Bas} gives a sharper bound.

\proofof{Lemma~\ref{tail}}
For the upper bound we shall look at the time of the middle explosion. For the lower bound we shall force the explosions on disjoint intervals. To count many explosions in a short time it is convenient to change the scale of the angle. For $r>0$ use $p=r\cot\vartheta$. The levels of the crossings are unchanged. Itô's formula gives
\begin{equation}\label{angle}
 \dd\vartheta=\left(r\cos^2\vartheta-\frac{t}{r}\sin^2\vartheta+
       \frac{\sigma^2}{r^2}\sin^3\vartheta\cos\vartheta\right)\dd t
       -\frac{\sigma}{r}\sin^2\vartheta\,\dd B_t .
\end{equation}
The coefficients extend smoothly through the crossing angles, as one also sees by applying Itô's formula to the direction of $(ru,v)$ in \eqref{linear}.

Let $\tau_m$ be the time of the $m$th explosion, with $\tau_m=\infty$ if there is none. At a finite $\tau_m$ we start again at $+\infty$. By the strong Markov property and monotonicity in the starting time,
\begin{equation}\label{restart}
 P_{m+l}(s)=\E\big[\one_{\{\tau_m<\infty\}}P_l(\tau_m)\big]
               \le P_m(s)P_l(s),\qquad P_n(s)\le P_1(s)^n .
\end{equation}
For a related use of the strong Markov property see \cite[(2.202) and (2.203)]{ZhongLDP}. If the first half of the explosions take too long, even one further explosion is unlikely. We shall therefore estimate separately the probability of seeing the first half in a short time.

On an interval of length $\delta r^2$ the quadratic variation in \eqref{angle} is at most $\sigma^2\delta$, while the term $r\cos^2\vartheta$ contributes at most $\delta r^3$ to the drift. To have $n$ explosions the angle must increase by $n\pi$. Let us take $r^3=n$, so that this part of the drift accounts for at most $\delta n$ of the increase.

Put $m=\lceil n/2\rceil$ and $a=s+\delta n^{2/3}$, where $0<\delta\le1/2$. Suppose $s\ge-n^{2/3}/4$. Up to time $a$ the accumulated drift in \eqref{angle} is at most
\[
         (a-s)\left(r+\frac r4+\frac{\sigma^2}{r^2}\right)
                 =\frac54\delta n+\sigma^2\delta
\]
and the quadratic variation of the martingale is at most $\sigma^2\delta$. If $\tau_m\le a$, the angle reaches $m\pi$. Since $5/8<\pi/4$, the martingale must reach $\pi n/4$ for all sufficiently large $n$, uniformly in $\delta$. Applying the exponential martingale inequality and restarting at $\tau_m$ on $\{a<\tau_m<\infty\}$, we obtain
\begin{equation}\label{early}
 P_n(s)\le\exp\left(-\frac{\pi^2 n^2}{32\sigma^2\delta}\right)
                   + P_1(s)^m P_1(a)^{n-m}.
\end{equation}

With $\delta=1/2$ we have $a\ge n^{2/3}/4$. Since $n-m=\lfloor n/2\rfloor$, the first estimate in \eqref{rrvtail} gives $P_1(a)^{n-m}\le e^{-cn^2}$ for all sufficiently large $n$. Thus \eqref{early} gives the upper bound in \eqref{tails}. On a fixed half-line we need only increase $C$ for finitely many $n$.

For the lower bound we use \eqref{control} on $n$ disjoint intervals.

On rescaling a fixed test function of unit $L^2$ norm to an interval of length $D/h$, its derivative energy is of order $h^2$. The potential on the last interval reaches $s+nD/h$. To keep it of order at most $h^2$ as well, it suffices to have $s\le h^2$ and $n\le h^3$. For $s\ge0$ put $h=(s+n^{2/3})^{1/2}$. Then $s+nD/h\le(1+D)h^2$. Take a fixed $f\in C_c^\infty(0,D)$ with $\|f\|_2=1$ and put
\[
          \phi_i(t)=h^{1/2}f\big(h(t-s)-iD\big),\qquad 0\le i<n .
\]
The Gaussian variable $Y_{\phi_i}$ has mean and variance
\begin{equation}\label{test}
     h^2\|f'\|_2^2+s+\frac{iD+\int x f(x)^2\,\dd x}{h},
            \qquad \sigma^2 h\|f\|_4^4 ,
\end{equation}
respectively. The mean is at most $C_f h^2$. As $h\ge1$, the normal tail bound gives $\Prob(Y_{\phi_i}<0)\ge\exp(-C_{\beta,f}h^3)$. Fixing one such $f$ and multiplying gives \eqref{broad}, since $h^3\le\sqrt2(s^{3/2}+n)$. Monotonicity at the larger of zero and the right endpoint of the compact interval gives the lower bound in \eqref{tails}.

Finally take $r=\sqrt R$ in \eqref{angle}. On $[-R,-R/2]$ the drift is at least $r/2-\sigma^2/r^2$ and the quadratic variation is bounded. Fewer than $i$ crossings require a downward martingale deviation of order $R^{3/2}$. This proves the probability bound in \eqref{left}. For the mean, sum $P_n(-R)$ over $n\ge1$. There are at most $8R^{3/2}$ terms before \eqref{tails} applies and the remaining sum is bounded.
\end{proof}

\subsection{The count and its angular derivative}

For $z\ne0$ put
\[
 h(s,y,z)=\E z^{N_s(y)},\qquad h(s,y+\pi,z)=zh(s,y,z),
 \qquad k(s,y,z)=\frac{h_y(s,y,z)}{z-1}.
\]
Initially use the first formula on $[0,\pi)$. Thus $h(s,0,z)=Q_s(z)$. For the probabilities $\Prob(N_s(y)\le j)$, $j\ge0$, Bloemendal and Virág \cite[Theorems~1.7 and 4.3]{BV} give the backward equation and the boundary conditions in the variable $w=\cot y$. See also Trogdon and Zhang \cite[(2.3)]{TZ} for the change of variable $\theta=\pi-y$. Here we have to justify differentiation through $y=0$, since the count involves an integer part. We shall find that $k(s,0,z)=F_s(z)$.

\begin{lemma}\label{airangular}
The functions $h$ and $k$ are smooth in level and angle, with all these derivatives holomorphic in $z\ne0$, using the removable value at one. Both satisfy \eqref{back} with $t=s$, $p=\pi$ and
\[
 a=\tfrac12\sigma^2\sin^4 y,\qquad
 b=\cos^2y-s\sin^2y+\sigma^2\sin^3y\cos y,\qquad c=0
\]
for $h$, and with $b,c$ replaced by $b+a_y,b_y$ for $k$. Both determinants in \eqref{dh}, for $h$ and for $k$, are nonnegative in the strip.
\end{lemma}

\proofof{Lemma~\ref{airangular}}
Stop at $T$ and replace $z^{\lfloor y/\pi\rfloor}$ by $\mathcal T g_\epsilon$ of \eqref{templates} with $p=\pi$. Its derivative divided by $z-1$ is $g_\epsilon$. By \eqref{angle} at scale one the expectation of $\mathcal T g_\epsilon$ solves the stated equation. Differentiating gives the equation for the normalized derivative. The finite time argument of Section~\ref{tools} applies to both, including the potential $b_y$.

The operator for $h$ is $X+\frac12\sigma^2Y^2$, where
\[
 X=\partial_s+(\cos^2 y-s\sin^2 y)\partial_y,\qquad Y=\sin^2y\,\partial_y .
\]
Off $\pi\Z$ these fields span the two directions. At multiples of $\pi$, $[X,[X,Y]]=2\partial_y$. Thus Hörmander's theorem \cite[Theorem~1.1]{Horm} applies. As $\epsilon\downarrow0$ we recover the right continuous integer part even at a jump. We next send $T$ to infinity. On compact sets of starting angles and compact annuli of $z$, all terminal powers in the averages are bounded in modulus by $C M^{N_s(0)}$ for some $M>1$, by \eqref{floor} and \eqref{period}. By \eqref{tails} the expectations are locally bounded uniformly in $s$. Stabilization gives pointwise convergence of the expectations and hence local $L^2$ convergence. Lemma~\ref{smoothlimit} now gives the limits with all derivatives, including the one defining $k$. Since $h(s,y,1)=1$ the singularity is removable. The two determinant inequalities pass to the limit.
\end{proof}

\begin{proposition}\label{airroots}
At the Airy edge the two functions in \eqref{QF} have order zero. The conclusions of Theorem~\ref{zeros} hold there, and
\begin{equation}\label{airremove}
            F_s(z)=\sum_i (-p_i'(s))\prod_{j\ne i}(1+(z-1)p_j(s)).
\end{equation}
\end{proposition}

\proofof{Proposition~\ref{airroots}}
We start with $Q_s$. The bound \eqref{tails} gives $\log Q_s(r)=O_s(1+\log^2r)$ for $r\ge2$ by completing the square in the sum of $r^n e^{-cn^2}$. The function is entire of order zero and is not a polynomial. Also $Q_T(z)\to1$ as $T\to\infty$ at every fixed $z$ by the same uniform bound and the convergence of $N_T$ to zero. Since $Q_s(0)>0$, Lemmas~\ref{airangular} and \ref{speed} give the simplicity, negativity and strict motion of all the zeros. By \eqref{factor} there are infinitely many, and $Q_s$ has the product \eqref{prod} with $p_i(s)=1/(1-\zeta_i(s))$. Cauchy integration on a circle about zero extends the level derivatives holomorphically across zero, by Lemma~\ref{airangular} applied on the circle.

For the next step we need \eqref{growthhyp}. By Lemma~\ref{concave}, the tangent to $\log P_m$ at $s$ lies above its value at $s+1$. Thus on compact intervals \eqref{tails} gives
\begin{equation}\label{densitybound}
  0\le \frac{f_m(s)}{P_m(s)}
    \le\log P_m(s)-\log P_m(s+1)\le C m^2,\qquad
  f_m(s)\le C' m^2 e^{-c m^2}.
\end{equation}
In particular $F_s$ has order zero, \eqref{der} holds as an identity of entire functions and, by the equation at angle zero, $k(s,0,z)=F_s(z)$. To pass from a tail to a single coefficient use \eqref{restart}. Given the $m$th explosion, the chance of no further explosion is $q_0(\tau_m)\ge q_0(s)$. Hence $q_m(s)\ge q_0(s)P_m(s)$, and
\[
          -q_m'(s)=f_m(s)-f_{m+1}(s)\le C m^2 q_m(s)/q_0(s).
\]
Lemma~\ref{removal} with $x=-s$ gives \eqref{airremove} and strict interlacing. Formula \eqref{motion} follows from \eqref{der} by implicit differentiation.

We can now apply Lemma~\ref{speed} to $k$. Indeed $p_1(T)\le\Prob(N_T\ge1)\to0$, so $\zeta_1(T)\to-\infty$. By interlacing $F_T(z)\ne0$ at any fixed negative $z$ for all large $T$. Since $a_y(s,0)=0$ the drift for $k$ at zero is still one. This proves $\xi_i'(s)<0$.
\end{proof}

\begin{remark}
For $\beta=2$ one can also see why a zero of $F_s$ cannot have zero velocity from the differential equation of Tracy and Widom. Put $D=Q_s(z)$, $W=\partial_s D/D$. With their parameter equal to $1-z$, the published version of \cite[p.~154, (1.14) to (1.16)]{TW} gives
\[
             (W'')^2+4W'\big((W')^2-sW'+W\big)=0 ,
\]
where the primes denote derivatives in $s$. After clearing denominators the identity extends to all $z$ by the Fredholm series. For fixed $z$ the determinant is analytic in $s$. Indeed after translation to the positive half-line its kernel is the integral of $\Ai(s+x+t)\Ai(s+y+t)$ over $t>0$, multiplied by $1-z$ in the determinant. The Airy decay gives locally uniform convergence of the two Hilbert--Schmidt factors for complex $s$.

At a zero of $F_s$ we have $D\ne0$ by interlacing and $W=0$ by \eqref{der}. For this fixed negative $z$, $D$ is nonconstant in $s$, since it tends to one at the right endpoint and is strictly between zero and one there for large finite $s$, by the product for $Q_s$. If $W$ had a zero of order $m\ge2$ in $s$, the square in the equation would have order $2m-4$ and the other term order at least $2m-2$. Thus $W'\ne0$. Simplicity in $z$ now gives nonzero velocity. By continuity the velocity has constant sign, necessarily negative since $\xi_i(s)<\zeta_1(s)\to-\infty$ as $s\to\infty$.
\end{remark}

\section{The independent variables}\label{laws}

\proofof{Theorem~\ref{zeros}}
Proposition~\ref{airroots} gives the assertions for $\AiB$. In the finite case Proposition~\ref{finitezeros} and \eqref{switch} give simple negative zeros of strictly negative velocity for each polynomial. Factor $Q_s$ as in \eqref{prod}, with $p_i=1/(1-\zeta_i)$. Apply Lemma~\ref{removal} with $x=-s$ and use \eqref{der}. We obtain \eqref{airremove} with $N$ terms and the interlacing. Again \eqref{der} gives \eqref{motion}.
\end{proof}

\subsection{The endpoints and uniqueness}

So far we know that $p_i=1/(1-\zeta_i)$ is strictly decreasing in $s$, with continuous strictly negative derivative. To use it as a probability of exceeding $s$ we need its two limits. At a fixed level we can already use independent Bernoulli variables of parameters $p_i(s)$, since their sum is finite almost surely by summability and has generating function $Q_s$. In particular
\begin{equation}\label{mean}
                  \sum_i p_i(s)=\E N_s,\qquad p_i(s)\le P_1(s).
\end{equation}

\begin{lemma}\label{end}
For each fixed $i$, $p_i(s)$ tends to one at the left endpoint of $I$ and to zero at the right endpoint. Moreover, for $\AiB$ and fixed $i$ there is $c_i>0$ such that
\begin{equation}\label{endbound}
                  -\log(1-p_i(-R))\ge c_i R^{3/2}
\end{equation}
for all sufficiently large $R$.
\end{lemma}

\proofof{Lemma~\ref{end}}
The right endpoint follows from \eqref{mean}. In the finite case the sum in \eqref{mean} tends to $N$ at the left endpoint. In the infinite case the sum tends to infinity, which by itself tells us very little about $p_i$.

If all the Bernoulli variables with indices $j\ge i$ vanish, there are fewer than $i$ successes. Write $L_j(R)=-\log(1-p_j(-R))$. Taking logarithms and using \eqref{left}, we obtain
\begin{equation}\label{fail}
           c_{\beta,i} R^3
              \le-\log\Prob(N_{-R}<i)
              \le\sum_{j\ge i}L_j(R)
              \le \frac{L_i(R)}{p_i(-R)}\E N_{-R}.
\end{equation}
For the last inequality use the fact that $-\log(1-u)/u$ is increasing on $(0,1)$ and that $p_j\le p_i$ for $j\ge i$. Since $L/(1-e^{-L})\le1+L$ for $L>0$, \eqref{left} and \eqref{fail} give \eqref{endbound}.
\end{proof}

\proofof{Theorem~\ref{main}}
Extend $p_i$ by one and zero outside the interval, on the left and right respectively. Take independent uniform variables $V_i$ on $(0,1)$ and put $X_i=p_i^{-1}(V_i)$, inverting on $I$. By Lemma~\ref{end} and \eqref{motion}, these variables are well defined and have densities $d_i=-p_i'$ on $I$. The number of $X_i$ above $s$ has generating function \eqref{prod}. Almost surely this number is finite simultaneously at all rational levels, hence at all real levels. We can therefore arrange the $X_i$ in decreasing order, and \eqref{counts} proves \eqref{ind}.

Conversely, suppose that an independent family has these individual order statistics. Every member has a finite rank almost surely, by finiteness of the count above any smaller rational level. Thus each lies in $I$ almost surely and has no atom, since an atom would appear in at least one of the rank distributions. At each $s$ its family of survival probabilities is summable by \eqref{mean} and equality of the count laws. The product of its Bernoulli generating functions converges locally uniformly in $z$ and equals $Q_s$. Its zeros determine the multiset of strictly positive probabilities. This last uniqueness at one level is classical, see also Broderick, Pitman and Jordan \cite[Lemma~20]{BPJ}.

What prevents a permutation depending on $s$? Take one member of this family and denote its continuous survival function by $p$. At some interior point $s_0$ it lies strictly between zero and one and hence equals some $p_i(s_0)$. Wherever $p=p_i$ in $I$, the strict gaps to the neighbouring probabilities in \eqref{order} and continuity force $p=p_i$ in a neighbourhood. For the first or last index use the bound one or zero when there is no neighbour. The set of equality is also relatively closed in $I$, so it is all of $I$. This applies to every member, and the zeros are simple. Thus the same permutation works at every level. Independence determines the law of the whole labelled family. For a finite family, Lamy \cite[Section~3, (3) to (5) in the author’s version]{Lamy} already observed how to recover the individual laws from those of the order statistics when the roots stay distinct.
\end{proof}

\proofof{Theorem~\ref{palm}}
In \eqref{airremove}, now valid also in the finite case, take $z=1$ and then compare coefficients of $z^n$. This gives \eqref{deletion}. Since $F_s/F_s(1)$ has order zero, its simple zeros yield the product \eqref{factor} with parameters $u_i(s)$. Interlacing puts $u_i$ between $p_i$ and $p_{i+1}$, so Lemma~\ref{end} gives the two endpoints. Theorem~\ref{zeros} gives $u_i'<0$. Continuous differentiability in the finite case, and smoothness for smooth $w$, follow from Proposition~\ref{finitezeros}. For $\AiB$ use simplicity and Lemma~\ref{airangular}. The quantile construction in the proof of Theorem~\ref{main} now gives \eqref{other}.
\end{proof}

We shall use the following bound in passing from the finite models to the Airy process. Every product in \eqref{airremove} has coefficient of $z^n$ at most $q_n(s)/(1-p_i(s))$ since multiplying by the missing factor restores $Q_s$. Taking also $z=0$ in \eqref{airremove}, we obtain
\begin{equation}\label{major}
     f_{n+1}(s)\le q_n(s)\sum_i\frac{d_i(s)}{1-p_i(s)}
                  =q_n(s)\frac{f_1(s)}{q_0(s)} .
\end{equation}

\subsection{From the individual eigenvalues to the independent variables}\label{labels}

The law of the maximum alone tells us little about an individual label. Even for the Airy family we can replace $X_1,X_2$ by their maximum, keeping the other variables. We still have countably many independent variables and the same maximum, but the survival probability of the first label has become
\[
                     p_1(s)+(1-p_1(s))p_2(s)>p_1(s).
\]
If we know the limiting law at every fixed rank, taking differences gives us the limits of the count probabilities. At a fixed level this already gives convergence of the ordered Bernoulli parameters, by Broderick, Pitman and Jordan \cite[Lemmas~20 and 21]{BPJ}. See also Gnedin \cite[Section~4, p.~12]{Gnedin}. For the choice of label in \eqref{deletion} we need the densities $d_i(s)=-p_i'(s)$, but only up to a common factor. By \eqref{motion} we may therefore divide $F_s$ by its constant term $f_1(s)$. In the finite case \eqref{other} gives
\[
       \frac{F_s(z)}{f_1(s)}
          =\prod_{i=1}^{N-1}\left(1+z\frac{u_i(s)}{1-u_i(s)}\right).
\]
Thus we already know how the ratios $f_k(s)/f_1(s)$ vary with $s$. Each is an elementary symmetric function of decreasing odds.

To compare the two sequences, let us agree to replace every value at or below $s$ by a symbol $\partial$. Write $C_s(x)=x$ for $x>s$ and $C_s(x)=\partial$ otherwise, with $C_s(\partial)=\partial$.

\begin{theorem}\label{edge}
Fix $\beta>0$. Let $l_{N,1}>\cdots>l_{N,N}$ have the law \eqref{weights} on $I_N$ with any weight $w_N$ as in Theorem~\ref{main}. Let $l_1>l_2>\cdots$ be the points of $\AiB$. Suppose that for some $T_N(x)=a_N x+b_N$, $a_N>0$, we have
\[
                 T_N(l_{N,k})\ \xrightarrow{\rm law}\ l_k
                      \qquad\text{for each fixed }k.
\]
Let $(X_{N,i})_{1\le i\le N}$ and $(X_i)_{i\ge1}$ be the respective families of independent variables of Theorem~\ref{main}, labelled as in \eqref{order}. Put
\[
    Y_{N,i}=T_N(X_{N,i})\quad(1\le i\le N),\qquad
    Y_{N,i}=\partial\quad(i>N).
\]
For each fixed $i$, $Y_{N,i}$ converges in law to $X_i$. At every fixed $s\in\R$, which belongs to $T_N(I_N)$ for all sufficiently large $N$, the law of the label chosen by \eqref{deletion} in the rescaled finite family converges in total variation to the law of the label chosen at $s$ in the Airy family.

Suppose in addition that the law of $T_N(l_{N,1})$ converges in total variation to that of $l_1$. Equivalently, we may assume that for one fixed $k$ the law of $T_N(l_{N,k})$ converges in total variation to that of $l_k$, or that for one fixed $i$ the law of $Y_{N,i}$ converges in total variation to that of $X_i$. Then for every fixed $s_0\in\R$, uniformly in $s\ge s_0$,
\begin{equation}\label{eqtv}
 \TV\left(\Law\big((C_s(Y_{N,i}))_{i\ge1}\big),
          \Law\big((C_s(X_i))_{i\ge1}\big)\right)\longrightarrow0
\end{equation}
on $(\{\partial\}\cup(s,\infty))^{\N}$ with its product sigma-field. Without the cut at $s$, any fixed finite collection of labelled variables and order statistics of $(Y_{N,i})_{1\le i\le N}$ converges jointly in total variation to the corresponding collection for $(X_i)_{i\ge1}$.

Under the assumed convergence in law at every fixed rank, the additional hypothesis holds automatically for the Gaussian, Laguerre and Jacobi weights, even when the exponents $\alpha,\gamma>-1$ vary with $N$, and whenever $\log w_N$ is concave on $I_N$. In these cases the densities of $T_N(l_{N,k})$ and $Y_{N,i}$ also tend at every fixed real argument to the respective densities of $l_k$ and $X_i$ for each fixed $k,i$.
\end{theorem}

We use $\TV(\mu,\nu)=\sup_A|\mu(A)-\nu(A)|$. Since $C_s=C_s\circ C_{s_0}$ for $s\ge s_0$, the supremum of the distances in \eqref{eqtv} is the distance at $s_0$. Without the cut, the two full sequences have distance one for every $N$, as is seen by looking at coordinate $N+1$.

Barhoumi-Andréani \cite[Question~3.19]{BA} asks whether one can prove convergence of the largest Gaussian unitary eigenvalue by following independent variables. Here we go in the other direction. We assume convergence at every fixed rank and deduce that of the independent variables. The joint assertion concerns the independent families and their order statistics. Taking just the maximum shows why the additional hypothesis is necessary.

For the Gaussian ensemble take $T_N(x)=N^{1/6}(x-2\sqrt N)$. For the Laguerre ensemble we use the notation of Ramírez, Rider and Virág. Put $\kappa=N-1+2(\alpha+1)/\beta>N-1$ and take
\[
 T_N(x)=\frac{(N\kappa)^{1/6}}{(\sqrt N+\sqrt\kappa)^{4/3}}
             \left(\frac{2x}{\beta}-(\sqrt N+\sqrt\kappa)^2\right).
\]
Indeed $\beta(\kappa-N+1)/2-1=\alpha$, so $2l_{N,k}/\beta$ has the normalization in \cite[(1.9)]{RRV}. Theorems~1.1 and 1.4 of \cite{RRV} give the required limits in these two cases, with the change of sign $l_k=-\Lambda_{k-1}$.

Take also $w_N(x)=e^{-\beta N V(x)}$ on $\R$, where $V$ is a polynomial with $V''\ge c>0$. By Krishnapur, Rider and Virág \cite[(1) and Theorem~1]{KRV}, we may take $T_N(x)=\gamma N^{2/3}(x-E)$ for some $E\in\R$, $\gamma>0$ depending only on $V$. Here $\log w_N$ is concave.

\proofof{Theorem~\ref{edge}}
Write $P_{N,k}(s)=\Prob(T_N(l_{N,k})>s)$ and let $f_{N,k}$ be the density of $T_N(l_{N,k})$. We use $q_{N,n},Q_{N,s},F_{N,s}$ for the probabilities and generating functions in \eqref{notation} and \eqref{QF} after the same change of scale. For $i\le N$ write $p_{N,i}(s)=\Prob(Y_{N,i}>s)$ and denote the density of $Y_{N,i}$ by $d_{N,i}$. Thus $f_{N,i}$ is the density of the rescaled eigenvalue of rank $i$ and $d_{N,i}$ that of the variable with label $i$. Extend the densities by zero outside $T_N(I_N)$ and put $p_{N,i}=d_{N,i}=0$ for $i>N$. Quantities without $N$ refer to $\AiB$.

Since $l_1$ has support $\R$ by Lemma~\ref{concave}, convergence of the first rank implies that the endpoints of $(L_N,R_N)=T_N(I_N)$ tend to $-\infty$ and $+\infty$ respectively. Otherwise along a subsequence some fixed open interval of positive limiting probability would have probability zero.

By hypothesis and continuity $P_{N,k}(s)\to P_k(s)$ for each fixed $k$. Taking differences, with $P_{N,0}=P_0=1$, gives convergence of the count probabilities. We claim that
\begin{equation}\label{rankconv}
       q_{N,n}(s)\longrightarrow q_n(s),\qquad
       \frac{f_{N,k}(s)}{f_{N,1}(s)}
          \longrightarrow\frac{f_k(s)}{f_1(s)}
\end{equation}
for every fixed $s,n,k$. Recall that $f_1(s)>0$ by \eqref{airremove} at zero.

Indeed $f_{N,k}/f_{N,1}$ is nonincreasing on $(L_N,R_N)$, since each of the odds in \eqref{other} for the rescaled ensemble decreases with the level. Now we know the limit of the average of this ratio on any fixed interval $(a,b)$ with respect to the density of the largest eigenvalue. This average is
\[
                  \frac{P_{N,k}(a)-P_{N,k}(b)}
                       {P_{N,1}(a)-P_{N,1}(b)}
\]
and tends to the corresponding Airy average. Taking $(a,b)=(s,s+h)$ and $(s-h,s)$ we bound the ratio at $s$ from below and above. Letting $h$ decrease to zero proves \eqref{rankconv}.

Fix $s$. We now have, locally uniformly for $z\in\C$,
\begin{equation}\label{seriesconv}
       Q_{N,s}(z)\longrightarrow Q_s(z),\qquad
       \frac{F_{N,s}(z)}{f_{N,1}(s)}
                       \longrightarrow\frac{F_s(z)}{f_1(s)} .
\end{equation}
Indeed, for $N$ large enough that $L_N<s<R_N$, put $r_i=p_{N,i}(s)/(1-p_{N,i}(s))$ for $1\le i\le N$. By \eqref{major} and \eqref{prod}, suppressing $s$, we have for $0\le n\le N$
\[
 \frac{f_{N,n+1}}{f_{N,1}}\le \frac{q_{N,n}}{q_{N,0}}
 =\sum_{1\le i_1<\cdots<i_n\le N}r_{i_1}\cdots r_{i_n}
 \le\frac1{n!}\left(\sum_{i=1}^N r_i\right)^n
 =\frac1{n!}\left(\frac{q_{N,1}}{q_{N,0}}\right)^n .
\]
Each product of $n$ distinct odds occurs $n!$ times in the expansion of the power. Here $f_{N,N+1}=0$ as in \eqref{QF}. By \eqref{rankconv}, $q_{N,1}/q_{N,0}$ tends to $q_1(s)/q_0(s)<\infty$, so we can sum both limits in \eqref{rankconv}.

By simplicity and \eqref{seriesconv} the $i$th zero $\zeta_{N,i}(s)$ of $Q_{N,s}$ tends to $\zeta_i(s)$ for each fixed $i$. Indeed take disjoint small discs about the first $i$ zeros and apply Rouché's theorem. Uniform convergence on the intervening compact real intervals up to zero excludes any extra zero there. By \eqref{motion} and differentiation of \eqref{seriesconv} with respect to $z$ only, we obtain, writing $\zeta=\zeta_{N,i}(s)$,
\begin{equation}\label{labelconv}
  p_{N,i}(s)\longrightarrow p_i(s),\qquad
  \frac{d_{N,i}(s)}{f_{N,1}(s)}
     =\frac{F_{N,s}(\zeta)/f_{N,1}(s)}
                {(1-\zeta)Q'_{N,s}(\zeta)}
                          \longrightarrow \frac{d_i(s)}{f_1(s)} .
\end{equation}
The first limit gives convergence in law of $Y_{N,i}$ to $X_i$ for each fixed $i$. Divide the second ratio by $F_{N,s}(1)/f_{N,1}(s)$. By \eqref{seriesconv} we obtain convergence of the probabilities in \eqref{deletion} for every label, hence convergence in total variation by Scheffé's lemma.

Suppose now that we have convergence in total variation for one of the rescaled eigenvalues $T_N(l_{N,k})$ or for one of the variables $Y_{N,i}$, with the index fixed. From every subsequence we can extract a further subsequence on which its density converges almost everywhere. Since the limiting density ratios in \eqref{rankconv} and \eqref{labelconv} are positive by Lemma~\ref{concave} and Theorem~\ref{main}, division gives $f_{N,1}\to f_1$ almost everywhere along this subsequence. By \eqref{labelconv} we then have $d_{N,i}\to d_i$ almost everywhere for every $i$ along the same subsequence.

So far we have looked at one label at a time. To deal with all the labels together, consider the nonnegative functions $(i,t)\mapsto d_{N,i}(t)$ and $(i,t)\mapsto d_i(t)$ on $\N\times(s,\infty)$ with counting measure times Lebesgue measure. Their integrals satisfy
\[
     \sum_i\int_s^\infty d_{N,i}(t)\,\dd t
       =Q'_{N,s}(1)\longrightarrow Q_s'(1)
       =\sum_i\int_s^\infty d_i(t)\,\dd t
\]
by \eqref{mean} and \eqref{seriesconv}. Hence by Scheffé's lemma,
\begin{equation}\label{alllabels}
             \sum_i\int_s^\infty |d_{N,i}(t)-d_i(t)|\,\dd t\longrightarrow0.
\end{equation}
This holds along the original sequence since the subsequence was arbitrary. For label $i$ the distance is half the sum of the integral of $|d_{N,i}-d_i|$ over $(s,\infty)$ and the absolute difference of the two masses at $\partial$. The latter is at most the integral. Couple the variables maximally for each $i$, independently for different $i$. The probability of any disagreement is bounded by the sum in \eqref{alllabels}. This proves \eqref{eqtv} at $s$ and hence uniformly at all higher levels by composition with the corresponding cuts.

Finally take a finite set $D$ of labels and ranks up to $k$. We can read off the specified variables from the sequence cut at $s$ unless one of the chosen labels is missing or there are fewer than $k$ values above $s$. For the Airy family the probability of this exception is at most
\[
                    \sum_{i\in D}(1-p_i(s))+\Prob(N_s<k).
\]
For the rescaled finite family the corresponding bound tends to this one for fixed $s$, by \eqref{rankconv} and \eqref{labelconv}. First let $N$ tend to infinity in the coupling and then let $s$ tend to $-\infty$. The bound tends to zero by Lemma~\ref{end} and \eqref{left}. This proves the joint convergence in total variation of the specified variables.

It remains to verify the additional hypothesis in the cases stated. For the Gaussian ensemble we could use the result of Baslingker, Krishnapur and Madiman \cite[Corollary~6]{BKM} on joint densities. We give a common argument using only convergence in law at each rank separately.

When $\log w_N$ is concave, in particular in the Gaussian case, the logarithm of the density in \eqref{weights} is concave in the ordered chamber. For Laguerre or Jacobi this need no longer be true when an exponent is negative. Let us write, for instance,
\[
  x^\alpha(1-x)^\gamma\,\dd x
    = x^{\alpha+1}(1-x)^{\gamma+1}\frac{\dd x}{x(1-x)} .
\]
Both exponents on the right are positive. We can thus absorb the two singular factors by taking $\dd u=\dd x/(x(1-x))$. For Laguerre the same calculation gives $\dd u=\dd x/x$. Thus we take $u=g(x)$ where, in the log concave, Laguerre and Jacobi cases respectively,
\[
           g(x)=x,\qquad g(x)=\log x,\qquad
           g(x)=\log\frac{x}{1-x}.
\]
In the last two cases the logarithm of the joint density of the $u_i=g(l_{N,i})$ is, up to a constant,
\[
  \beta\sum_{i<j}\log(e^{u_i}-e^{u_j})
          +\sum_{i=1}^N\big((\alpha+1)u_i-V(u_i)\big),
\]
where $V(u)=e^u$ for Laguerre and
$V(u)=(\alpha+\gamma+2+\beta(N-1))\log(1+e^u)$ for Jacobi. Indeed, for $x_i=l_{N,i}$ in the Jacobi case we have
\[
   x_i-x_j=\frac{e^{u_i}-e^{u_j}}{(1+e^{u_i})(1+e^{u_j})},
       \qquad \frac{\dd x_i}{\dd u_i}=\frac{e^{u_i}}{(1+e^{u_i})^2}.
\]
Now $\log(e^{u_i}-e^{u_j})=u_i+\log(1-e^{u_j-u_i})$ is concave for $u_i>u_j$, and $V$ is convex for all our exponents. Since the condition $u_k>v$ is convex in $(u_1,\ldots,u_N,v)$, Prékopa's theorem \cite[Theorem~6]{Pre} shows that $\log\Prob(u_k>v)$ is concave in $v$.

Put $H_N(s)=g(T_N^{-1}(s))$ on $(L_N,R_N)$. In the three cases $H_N'(s)$ is respectively
\[
      \frac1{a_N},\qquad \frac1{s-L_N},\qquad
                         \frac1{s-L_N}+\frac1{R_N-s}.
\]
Consequently $H_N'(s+t)/H_N'(s)\to1$ uniformly for bounded $t$, for each fixed $s$. In the last case the ratio is between the corresponding ratios of the two summands.

Put $D_N(s)=\log P_{N,k}(s)$. This is a concave function of $H_N(s)$. For $h>0$ and $N$ large enough that $[s-h,s+h]\subset(L_N,R_N)$, the two secants give
\[
 \frac{D_N(s+h)-D_N(s)}{(H_N(s+h)-H_N(s))/H_N'(s)}
 \ \le\ -\frac{f_{N,k}(s)}{P_{N,k}(s)}
 \ \le\ \frac{D_N(s)-D_N(s-h)}{(H_N(s)-H_N(s-h))/H_N'(s)} .
\]
Both denominators tend to $h$. Letting $N$ tend to infinity and then $h$ decrease to zero, we obtain the same limit $-f_k(s)/P_k(s)$ on both sides. Since $P_k(s)>0$, we obtain $f_{N,k}(s)\to f_k(s)$. Now apply Scheffé's lemma with $k=1$ and use \eqref{labelconv} for the individual labels.
\end{proof}

Even for smooth weights we cannot dispense with the additional hypothesis in Theorem~\ref{edge}. Multiply the Gaussian weight by $1+c\cos(M T_N(x))$, with $0<c<1$ and the Gaussian scaling $T_N$ above.
For $N$ fixed, as $M\to\infty$ the expectation of any fixed bounded measurable function of the ordered eigenvalues tends to its original value. Indeed expand the product and apply the Riemann--Lebesgue lemma to each nonconstant term, also in the normalizing integral. But the expectation of $\cos(M T_N(l_{N,1}))$ under the new law tends to $c/2$, from the square of the cosine. Enumerate the rationals and choose $M=M_N\ge N$ so large that this expectation differs from $c/2$ by less than $1/N$ and the distribution functions of all rescaled ranks at the first $N$ rationals change by less than $1/N$. We retain convergence in law at every fixed rank. Since $\E\cos(M_N l_1)\to0$, the total variation distance for the largest eigenvalue has lower limit at least $c/4$.

\section{Counts and spacings in the sine process}\label{sine}

In Theorem~\ref{twodel} we introduced three generating functions $P,H,J$. Knowing $P(x,\cdot)$ for every $x>0$ already gives the law of each distance $Y_m$ from a typical particle of $\SinB$ to its $m$th neighbour on the right. To understand why independent variables occur again, we shall need the dependence of the count on a second variable.

\subsection{The initial angle of the stochastic sine equation}

By Valkó and Virág \cite[(3) and Proposition~4]{Carousel}, $M_x$ has the law of $Y(\infty)/(2\pi)$ for the diffusion
\begin{equation}\label{sinSDE}
 \dd Y=x e^{-v}\,\dd v+\frac4{\sqrt\beta}\sin(Y/2)\,\dd B_v,\qquad
                   Y(0)=0 .
\end{equation}
We have taken their time equal to $4v/\beta$ and their interval length equal to $x$. We write $Y(v)$ for the angle, reserving $Y_m$ for the position of a neighbour.

Start instead at $\theta\in\R$ and write $J_v=\lfloor Y(v)/(2\pi)\rfloor$. Comparison with the constant solution after dropping the positive drift shows that the angle cannot cross a multiple of $2\pi$ downwards. Thus $Y(v)+xe^{-v}$ is a local martingale bounded below by $2\pi J_0$ and has a finite limit almost surely. Its quadratic variation is finite at infinity by the Brownian time change, so the limit belongs to $2\pi\Z$. For $z\ne0$ put
\[
 f(x,\theta,z)=\E_\theta z^{Y(\infty)/(2\pi)},\qquad f(x,0,z)=P(x,z).
\]
In particular $f(x,\theta+2\pi,z)=zf(x,\theta,z)$ since changing the sign of the driving Brownian motion preserves its law.

\begin{lemma}\label{sinregular}
The derivatives of $f$ of all orders in $x>0$ and $\theta\in\R$ exist, are continuous and are holomorphic in $z\ne0$. We have
\begin{equation}\label{pde}
       xf_x=a f_{\theta\theta}+x f_\theta,\qquad
       a(\theta)=\frac4\beta(1-\cos\theta).
\end{equation}
At each $x>0$, $P(x,\cdot)$ is entire of order zero with all coefficients strictly positive.
\end{lemma}

\proofof{Lemma~\ref{sinregular}}
First we bound the number of turns, both to justify the limiting expectation and to control the order of the entire function. Fix $r\ge2$ and let $v_0=\max(0,\log(2rx/\pi))$. Starting from a level $2\pi n$ at a stopping time $\tau\ge v_0$, stop at its next midpoint $2\pi n+\pi$ or after a bounded time. The displacement is nonnegative. Taking conditional expectations and letting the time increase shows that the conditional probability of ever reaching the midpoint is at most $xe^{-\tau}/\pi\le1/(2r)$. At $v_0$ we might already be past the midpoint. After the first new level, each subsequent level is reached with conditional probability at most $1/(2r)$. Hence for $v\ge v_0$,
\begin{equation}\label{levels}
 \E[r^{J_v-J_{v_0}}\mid\mathcal F_{v_0}]
      \le1+\sum_{m\ge1}r^m(2r)^{1-m}\le3r .
\end{equation}
The final integer $Y(\infty)/(2\pi)$ may exceed $\lim J_v$ by one. The additional factor $r$ in the moment bound is harmless. Up to $v_0$ the drift integral is bounded by $x$ and the bracket by $16v_0/\beta$. Apply the exponential martingale inequality with parameter $\log r/(2\pi)$. At $\theta=0$ we obtain
\begin{equation}\label{sinorder}
 \log P(x,r)=O_{\beta,x}\big(1+(\log r)^3\big).
\end{equation}
These estimates apply uniformly for $x$ bounded and $\theta$ in a compact interval, with the extra factor for the initial position. In particular all the indicated moments exist.

For the ordinary count at fixed $x>0$, Holcomb and Valkó \cite[Theorem~1, (2)]{HV} give the more precise estimate
\[
 \log\Prob(M_x\ge n)=-\frac{\beta}{2}n^2\log n+O_{\beta,x}(n^2)
                  \qquad(n\to\infty).
\]
We shall need \eqref{levels} also at finite times and for varying initial angles.

At a finite time we must take some care with the last turn. At an angle just below $2\pi$ the integer part gives zero and the limiting angle may well be $2\pi$. Recall that $\lambda=1/(2\pi)$. Use instead the continuous function
\[
        h_0(2\pi j+\theta,z)=z^j(1+\lambda\theta(z-1)),
                \qquad 0\le\theta\le2\pi,\quad j\in\Z .
\]
For $t=-\log x$ stop at elapsed time $T-t$ with terminal data $h_0$. As $T\to\infty$ the expectations converge to $f$, by continuity and \eqref{levels}, using a larger $r$ for uniform integrability on compact annuli.

This time we have to differentiate twice. Let us therefore take $\mathcal T^2g_\epsilon/p$ in \eqref{templates}, with $p=2\pi$. Dividing the first derivative by $\lambda(z-1)$ and the second by $\lambda(z-1)^2$ gives $\mathcal T g_\epsilon$ and $g_\epsilon$ respectively. For $0\le\theta\le p$,
\[
 \frac{\mathcal T^2g_\epsilon(\theta)}p-h_0(\theta,z)
 =\frac{z-1}p\left(\int_\theta^p L_\epsilon(r)\,\dd r
                         +z\int_0^\theta L_\epsilon(r)\,\dd r\right).
\]
Thus the terminal values differ by $O(\epsilon)$ on compact sets of angles and compact annuli of $z$. We let $\epsilon$ decrease to zero at fixed $T$, then let $T$ tend to infinity.

In time $t$ the operator in \eqref{pde} is
\[
 \partial_t+\left(e^{-t}-\frac2\beta\sin\theta\right)\partial_\theta
                +\frac8\beta\big(\sin(\theta/2)\partial_\theta\big)^2 .
\]
At a multiple of $2\pi$ the bracket of the first order field with $\sin(\theta/2)\partial_\theta$ has angular component $\pm e^{-t}/2$. Apply Hörmander's theorem \cite[Theorem~1.1]{Horm} and Lemma~\ref{smoothlimit} as in the proof of Lemma~\ref{airangular}. The bounds just obtained give local $L^2$ convergence for both limits. This proves \eqref{pde} and the assertion about derivatives. For $\theta=0$ the random exponent is nonnegative, so $P$ is entire, of order zero by \eqref{sinorder}. As before, Cauchy integration about zero gives the same extension across zero for the length derivatives.

To see that every coefficient occurs, let $c_n(x,\theta)=\Prob_\theta(Y(\infty)=2\pi n)$. These nonnegative functions satisfy \eqref{pde} by Laurent coefficient extraction. At $\theta=0$, $c_0(x,0)>0$ for small $x$ since $\E M_x=\lambda x$. Positivity for arbitrarily small lengths at angle zero implies positivity in the open cell $0<\theta<2\pi$ at every length by the strong minimum principle and continuity at zero. The stopped diffusion argument of Lemma~\ref{speed}, in time $-\log x$, gives positivity at zero at every length as well. Since $c_n(x,2\pi)=c_{n-1}(x,0)$, we may repeat the argument using the other endpoint and proceed by induction.
\end{proof}

\subsection{The successive neighbours}

The Campbell formula for the reduced Palm distribution which we use is
\[
 \E\sum_{y\in\mathcal X}A(y,(\mathcal X-y)\setminus\{0\})
 =\lambda\int_\R \E^{!0}A(y,\mathcal X)\dd y
\]
for nonnegative measurable $A$, where $\mathcal X$ has the law of $\Sine_\beta$ on the left. Almost surely there is no last point, since its location on the event of its existence would give a nonzero finite translation invariant measure. Hence every point has infinitely many successors, also from a typical point by the Campbell formula.

For $0<q<1$, telescope $q^{M_x}-1$ by inserting the points from right to left. At $y$ the increment is $(q-1)q^{\#(\mathcal X\cap(y,x))}$. We obtain
\[
 P(x,q)-1=\lambda(q-1)\int_0^x H(t,q)\dd t .
\]
Since $H(\cdot,q)$ is left continuous by local finiteness, taking the left derivative gives at every $x>0$
\begin{equation}\label{firstpalm}
 P_x(x,q)=\lambda(q-1)H(x,q).
\end{equation}
For $0<q<1$, \eqref{firstpalm} gives $H(x,q)=P_x(x,q)/(\lambda(q-1))$. Since $P(x,1)=1$, Lemma~\ref{sinregular} shows that the quotient extends to an entire function of $q$, smooth in $x$ with derivatives locally bounded in $(x,q)$. Its Taylor coefficients are the probabilities in the definition of $H$, by uniqueness. Thus $H$ has these same regularity properties and \eqref{firstpalm} holds for all $q$.

Write $p_n(x)=[q^n]P(x,q)$ and $h_n(x)=[q^n]H(x,q)$ in this section.
From \eqref{firstpalm} and $P(x,1)=1$ we get the first of the following formulas. The second follows by counting the points up to the $(n+1)$st neighbour.
\begin{equation}\label{cascade}
 \lambda h_n(x)=\partial_x\sum_{k>n}p_k(x),\qquad
 g_n(x)=\partial_x\Prob^{!0}(Y_{n+1}<x)
       =\partial_x\sum_{k>n}h_k(x).
\end{equation}
Continuity of the distribution functions on $(0,\infty)$ follows already from the finite complementary sums. There is no atom at zero by simplicity and local finiteness. All derivatives can be summed locally uniformly by Cauchy's formula on a circle of radius greater than one.

In our normalization the classical spacing identity reads
\begin{equation}\label{spacings}
 \lambda g_n(x)=\partial_x^2\sum_{k=0}^n(n+1-k)p_k(x),\qquad
 \frac{P_{xx}(x,q)}{(q-1)^2}=\lambda\sum_{n\ge0}g_n(x)q^n .
\end{equation}
Both identities follow by summing \eqref{cascade}, or by using the finite complementary sums. At $q=1$ the second quotient has a removable singularity since $P(x,1)=1$ and $\partial_qP(x,1)=\lambda x$. Thus $r(x)=\sum_{n\ge0}g_n(x)$ is smooth and finite, and
\begin{equation}\label{secondpalm}
 H_x(x,q)=(q-1)\sum_{n\ge0}g_n(x)q^n,\qquad
                  \partial_x\partial_qH(x,1)=r(x).
\end{equation}
We shall obtain $r(x)>0$ by differentiating the product for $H$ (see \eqref{seconddel} below).

\subsection{An inequality for the probability of a large count}

To use Lemma~\ref{removal} twice we need \eqref{growthhyp} for $p_n$ and $h_n$. The factor $n^2$ comes from counting the differences between the $n$ points inside the arc.

\begin{lemma}\label{pr}
Let $A_n=p_n$ or $A_n=h_n$. Then
\begin{equation}\label{scaling}
 \frac{A_n(x)}{x^{\alpha_n}}\quad\hbox{is nonincreasing},\qquad
 \alpha_n=n+(A+B)n+\beta n(n-1)/2 ,
\end{equation}
where $(A,B)=(0,0)$ in the first case and $(\beta,0)$ in the second.
\end{lemma}

\begin{proof}[Proof of Lemma~\ref{pr}]
Consider first $M\ge n$ circular particles. Take the arc centred at zero with endpoints $\pm t/2$, where $0<t<2\pi$. For each angle $\varphi$ we multiply the density of the circular $\beta$ ensemble by
\[
     |e^{\ii\varphi}-e^{-\ii t/2}|^A\,|e^{\ii\varphi}-e^{\ii t/2}|^B
\]
and normalize. In both cases $B=0$. Rotating the left endpoint to zero in the normalizing integral shows that it is independent of $t$. Set the $n$ interior angles equal to $t v_i$, $-1/2<v_i<1/2$. Order the exterior angles $y_1,\ldots,y_{M-n}$ between $t/2$ and $2\pi-t/2$. The measure of the interior variables contributes $t^n$. The interior differences and the distances to the endpoints have factors of the form $2\sin(tu/2)$, $0\le u\le1$. After division by $t$ each is nonincreasing. Including their powers gives precisely $\alpha_n$ in \eqref{scaling}.

For fixed $v$ consider the remaining integral in $y$. Its integrand consists of the exterior differences, the cross differences $y_j-tv_i$ and the endpoint differences $y_j\pm t/2$, each with the corresponding nonnegative sine power. Allow signed $t$, replacing the exterior limits by $|t|/2$ and $2\pi-|t|/2$. The domain in $(t,y)$ is convex and every difference entering a sine lies in $[0,2\pi]$. Since $\log\sin(u/2)$ is concave on $(0,2\pi)$, Pr\'ekopa's theorem, see \cite[Theorem~3.3]{SW}, gives log concavity of the integral in $t$. Under $t\mapsto-t$, $y_j\mapsto 2\pi-y_{M-n+1-j}$ the cross and endpoint differences go to their complements at the reflected indices. Thus the integral is even, also when the two exponents differ. It is therefore nonincreasing for positive $t$. This also holds if the exterior list is empty. Integration in $v$ proves the finite inequality since the normalizing denominator is independent of $t$.

With no powers we can pass directly to the limit by \cite[Corollary~2]{VV}, since a fixed endpoint carries no point almost surely. When we prescribe one point, we can still use this convergence by expressing the inequality as a convexity property of the ordinary counting probabilities.

Take $N$ particles and multiply the angles by $N$. Let $A_{N,n}(x)$ be the probability of at most $n$ particles in $(0,x)$ and $H_N(x,q)$ the generating function of the count after prescribing and removing the point at zero. Put $\alpha=\alpha_n$ for $(A,B)=(\beta,0)$. We can introduce the factor $x^{-\alpha}$ of \eqref{scaling} simply by differentiating $A_{N,n}$ with respect to $v=x^{1+\alpha}/(1+\alpha)$. Indeed $\dd v=x^\alpha\,\dd x$ and the same telescoping as in \eqref{firstpalm} gives
\[
  \frac{\dd A_{N,n}}{\dd v}=-\lambda x^{-\alpha}[q^n]H_N(x,q),\qquad 0<x<2\pi N .
\]
This derivative is nondecreasing by the finite inequality with $M=N-1$ and $t=x/N$, since the removed particle gives precisely the power $\beta$ at the left endpoint. Thus on each compact interval of positive $v$ the functions $A_{N,n}$ are eventually convex. Their pointwise limit is convex as well. Its derivative in $v$ is $-\lambda x^{-\alpha}h_n(x)$ by \eqref{cascade}, proving \eqref{scaling}.
\end{proof}

\subsection{Two differentiations at the same angle}

\proofof{Theorem~\ref{twodel} apart from \eqref{bulkuniform}}
The two derivatives we need are already visible in \eqref{firstpalm} and \eqref{secondpalm}. To use Lemma~\ref{speed} we must turn them into derivatives in the initial angle. For $z\ne0,1$ put
\[
            v=\frac{f_\theta}{\lambda(z-1)},\qquad
            k=\frac{v_\theta}{z-1}.
\]
Both quotients extend holomorphically to $z=1$. Indeed $f(x,\theta,1)=1$ and
\[
            \partial_z f(x,\theta,1)=\lambda(\theta+x).
\]
To see this take expectations in \eqref{sinSDE} started at $\theta$ and pass to the limit. The bound \eqref{levels} and $2\pi J_s\le Y(s)<2\pi(J_s+1)$ give uniform integrability as $s\to\infty$. Thus $v(x,\theta,1)=1$, so $v_\theta$ also vanishes at one.

Differentiate \eqref{pde}. We find
\begin{equation}\label{sinVK}
 xv_x=a v_{\theta\theta}+(x+a')v_\theta,\qquad
 xk_x=a k_{\theta\theta}+(x+2a')k_\theta+a''k .
\end{equation}
As $a(0)=a'(0)=0$, at angle zero $f_x=f_\theta$ and $v_x=v_\theta$. Consequently
\begin{equation}\label{atangle}
 f(x,0,z)=P(x,z),\qquad v(x,0,z)=H(x,z),\qquad
 k(x,0,z)=\sum_{n\ge0}g_n(x)z^n .
\end{equation}
The term $a''(0)k$ in \eqref{sinVK} need not vanish, but it does vanish at a zero of $k$.

Use time $t=-\log x$. At a finite horizon the three terminal functions in the proof of Lemma~\ref{sinregular} have nonnegative determinants by \eqref{templates} and the integration argument preceding it. Apply the stopping argument of Section~\ref{tools} to \eqref{pde} and \eqref{sinVK}. Applying Lemma~\ref{smoothlimit} to the original expectations gives convergence of the angular derivatives as well, first as $\epsilon$ tends to zero and then as $T$ tends to infinity, without requiring a uniform bound on $g_\epsilon$. Cauchy's formula gives convergence of the derivatives in $z$. Thus $D_f,D_v,D_k$ are nonnegative. For the last two we shall only need $z<0$.

For $f$, $P(x,z)\to1$ as $x\downarrow0$ at every fixed $z$ by \eqref{levels} and $\E M_x=\lambda x$. Apply Lemmas~\ref{speed} and \ref{sinregular}. Since $\dd t/\dd x=-1/x$, each zero of $P$ has positive derivative in $x$. We have the product \eqref{factor} with infinitely many factors by strict positivity of the coefficients. By Lemma~\ref{pr}, $p_n'\le\alpha_n p_n/x$ and the same inequality holds for $h_n$ with the corresponding exponent. Thus \eqref{growthhyp} holds for both counts.

\emph{The first deletion.}
Apply Lemma~\ref{removal} to $P$ with $\mu(x)=\lambda x$. By \eqref{firstpalm} and \eqref{del},
\begin{equation}\label{firstdel}
 \sum_i\rho_i'=\lambda,\qquad
 H(x,q)=\sum_i\frac{\rho_i'}{\lambda}
                 \prod_{l\ne i}(1+(q-1)\rho_l).
\end{equation}

The coefficient of $q^n$ in each product on the right of \eqref{firstdel} is at most $p_n/(1-\rho_i)$, since multiplication by the missing factor restores $P$. Thus $(1-\rho_1)h_n\le p_n$, and \eqref{sinorder} gives order zero for $H$. Lemma~\ref{removal} gives strict interlacing. By \eqref{factor} we therefore have the product for $H$ with $\rho_{i+1}<\sigma_i<\rho_i$.

\emph{The second deletion.}
We can now use the same argument for $v$. Indeed $\sum_i\sigma_i\le\sum_i\rho_i=\lambda x$, so the product for $H$ tends to one as $x\downarrow0$. At zero the drift in \eqref{sinVK} equals $x>0$. Lemma~\ref{speed} gives strictly positive derivatives of the zeros of $H$ in $x$. Apply Lemma~\ref{removal} to $H$. This gives
\begin{equation}\label{seconddel}
 r(x)=\sum_i\sigma_i'(x)>0,\qquad
 \sum_{n\ge0}g_n(x)z^n=\sum_i\sigma_i'(x)\prod_{j\ne i}(1+(z-1)\sigma_j(x)).
\end{equation}
For $x>0$ the ordered factorial pair density at $0,x$ equals
\begin{equation}\label{pair}
 R(x)=\lambda r(x),\qquad r(x)=\sum_{n\ge0}g_n(x)>0,\qquad
 j_n(x)=g_n(x)/r(x).
\end{equation}
Indeed, for each first point $y$, pairs $(y,z)$ with exactly $n$ intervening points correspond to the $(n+1)$st successor of $y$. By the Campbell formula the mean measure of these pairs in coordinates $(y,z-y)$ is $\lambda\dd y\,g_n(x)\dd x$. Summing gives \eqref{pair}. Disintegration simultaneously for the countably many $n$ gives $j_n$ as the continuous version of the count probabilities under the reduced Palm law at the two points. For continuity and strict positivity of all the correlation functions off the diagonals see Assiotis and Najnudel \cite[Theorem~1.8]{AN}.

The left side of the second identity in \eqref{seconddel} is therefore $r(x)J(x,z)$. As in the first deletion, $(1-\sigma_1)j_n\le h_n$. Thus $J$ has order zero, with the interlacing in \eqref{bulkinter}. It tends to one as $x\downarrow0$ since $\sum_i\tau_i\le\lambda x$. Now $k(x,0,z)=r(x)J(x,z)$ is nonzero for all sufficiently small $x$ at any fixed negative $z$, even if $r(x)$ itself tends to zero. A last application of Lemma~\ref{speed} gives the strict motion for $J$. Comparing products in \eqref{firstdel} and \eqref{seconddel} gives precisely the two deletion rules of Theorem~\ref{twodel}.

We check the limits of the parameters at the two ends of the positive axis. We have $\rho_i(x)\le\lambda x$. At the other end we use
\[
 \Var M_x=O_\beta(1+\log x),\qquad x\ge1.
\]
See Najnudel and Virág \cite[Theorem~1]{NVvar} for this bound and its circular analogue. In fact Feng, Tian and Wei \cite[Corollary~1.3, (6)]{FTW} give $\Var M_x=2\log(2+x)/(\beta\pi^2)+O_\beta(1)$.

To check the upper bound directly, take $r=2$, $\theta=0$ in \eqref{levels}. Up to $v_0$ the drift integral in \eqref{sinSDE} is $x(1-e^{-v_0})$ and the martingale has second moment at most $16v_0/\beta$. Thus $\E[(J_{v_0}-\lambda x)^2]=O_\beta(1+\log x)$. The number of additional turns has bounded second moment by \eqref{levels}, including the possible last turn at infinity. By the Bernoulli representation,
\[
 (1-\rho_i(x))(\lambda x-i+1)
 \le \sum_{j\ge i}\rho_j(x)(1-\rho_j(x))\le\Var M_x .
\]
Hence $\rho_i(x)\to1$ as $x\to\infty$ for each fixed $i$. Since $\rho_{i+1}<\sigma_i<\rho_i$ by \eqref{bulkinter}, each $\sigma_i$ increases continuously from zero to one.

Choose the $T_i$ independently with these distribution functions. There are almost surely no ties and only finitely many values below any fixed $x$, since $\sum_i\sigma_i(x)=\partial_q H(x,1)<\infty$. Now
\[
 \Prob(T_{(m)}<x)=\Prob\left(\sum_i\mathbf1_{\{T_i<x\}}\ge m\right)
 =\sum_{k\ge m}h_k(x)=\Prob^{!0}(Y_m<x).
\]
\end{proof}

\section{Dependence of the count on the initial angle}\label{angular}

To find the limiting law of $p_{I_R}(-R)$ from \eqref{transformair} we need the first derivative of the generating function with respect to the level. For the second deletion in the bulk we need two derivatives. In both cases we have seen that we can differentiate with respect to the initial angle instead. We are thus led to study the dependence of the count on this angle when the expected number of points is large.

Put $z=e^u$, $|\Im u|<\pi$. We write $X=R$ at the edge and $X=x$ in the bulk, and put $t=\log X$. The time $t$ now increases with the length, reversing the convention in Section~\ref{sine}. In the sine case let $h(t,\theta)=f(x,\theta,z)$ as in \eqref{pde}. At the edge we use $h(-R,y,z)$ of Lemma~\ref{airangular} with a change of angle. At time $-R$ the first two terms of the drift in \eqref{angle} give $r\cos^2\theta+(R/r)\sin^2\theta$. With $r=\sqrt R$ their sum is independent of the angle. Start the Riccati diffusion at time $-R$ with initial value $\sqrt R\cot\theta$, that is, take the increasing lift $y(t,0)=0$ of $\cot y=\sqrt R\cot\theta$. Denote the resulting function of $t,\theta$ again by $h(t,\theta)$, suppressing $u$. In these variables
\begin{equation}\label{large}
 h_t=a h_{\theta\theta}+(e^{\alpha t}+b)h_\theta,\qquad
 h(t,\theta+p)=e^u h(t,\theta).
\end{equation}
The following table gives the coefficients, with $\av$ the period average of $a$.
\[
\begin{array}{c|ccc|c|c|c}
 & X & p&\alpha&a&b&\av\\ \hline
 \AiB&R&\pi&3/2&\tfrac2\beta\sin^4\theta&
 \tfrac4\beta\sin^3\theta\cos\theta-\tfrac12\sin\theta\cos\theta&3/(4\beta)\\[2pt]
 \SinB&x&2\pi&1&\tfrac4\beta(1-\cos\theta)&0&4/\beta
\end{array}
\]

Indeed the backward generator at time $-R$ is multiplied by $R$ in the equation for $h_t$. Using \eqref{angle} with the scale fixed at $\sqrt R$ gives the drift $R^{3/2}+(4/\beta)\sin^3\theta\cos\theta$. The additional drift is $y_t/y_\theta=-\sin\theta\cos\theta/2$ by differentiation of $\cot y=\sqrt R\cot\theta$. We shall also use $y_\theta(t,0)=R^{-1/2}$. Notice that in both cases $b$ has mean zero. For the use of polar coordinates and averaging at the Airy edge see also Painchaud and Paquette \cite[Proposition~3.1 and Corollary~5.4]{PP}.

Since $A(t)=e^{\alpha t}/\alpha$ has derivative $e^{\alpha t}$, we can get rid of the large drift by considering $h(t,\phi-A(t))$. After the translation the other coefficients go round the circle faster and faster. If we replace them by their averages we obtain the heat equation with coefficient $\av$. For $w=u/p$ the function $e^{w\phi}$ acquires precisely the required multiplier $e^u$ after one turn. Starting with this function at time zero, the heat equation gives $e^{w\phi+\av w^2 t}$. Let us divide by this solution. Put
\begin{equation}\label{translation}
 w=u/p,\qquad D=\partial_\phi+w,\qquad
 U(t,\phi)=e^{-w\phi-\av w^2t}h(t,\phi-A(t)).
\end{equation}
Then $U$ is periodic and
\begin{equation}\label{moving}
 U_t=(aD^2+bD-\av w^2)U,
\end{equation}
where $a,b$ are evaluated at $\phi-A(t)$. With the averages in place of $a,b$ the constant functions are stationary. The eigenvalues of this averaged operator on the modes $e^{\pm 2\pi i\phi/p}$ have real parts $-\av(2\pi/p)^2(1\pm\Im u/\pi)$. This explains both the strip and the number $\delta_K$ below. We use the same notation $C_\beta$ for the two limiting functions, one at the edge and the other in the bulk.

\begin{theorem}\label{strip}
Fix $\beta>0$. For each of the two processes there is a nonvanishing holomorphic function $C_\beta$ on $|\Im u|<\pi$, with $C_\beta(0)=1$, such that for every compact subset $K$ of this strip, every integer $j\ge0$ and every
\begin{equation}\label{rate}
 0<\eta<\min(\alpha,\delta_K),\qquad
 \delta_K=\av(2\pi/p)^2\left(1-\max_{u\in K}|\Im u|/\pi\right),
\end{equation}
we have as $X\to\infty$
\[
 \sup_{u\in K,\,\phi\in\R}
 |\partial_\phi^j(U(t,\phi)-C_\beta(u))|=O_{\beta,K,j,\eta}(X^{-\eta}).
\]
\begin{samepage}
In particular, let $G(z)=Q_{-R}(z)$ for the ordinary count above $-R$ at the edge and $G(z)=P(x,z)$ for the ordinary count in $(0,x)$ in the bulk. Then uniformly on $K$
\begin{equation}\label{ordinaryasym}
 G(e^u)=\exp\{u\mu+u^2 V/2\}\left(C_\beta(u)+O_{\beta,K,\eta}(X^{-\eta})\right),
\end{equation}
where
\[
 \begin{array}{c|cc}
     &\mu&V\\ \hline
 \AiB&2R^{3/2}/(3\pi)&3\log R/(2\beta\pi^2)\\
 \SinB&x/(2\pi)&2\log x/(\beta\pi^2).
 \end{array}
\]
\end{samepage}
\end{theorem}

For real $u$ and the ordinary sine count, \eqref{ordinaryasym} also follows from our joint work with Chhaibi, Méliot and Najnudel \cite[Theorem~11.11]{CMNN}, as we shall see in Section~\ref{arcs}. On compact real intervals this gives $0<\eta<\min(2/\beta,1/2)$, whereas \eqref{rate} gives $0<\eta<\min(4/\beta,1)$.

For $\beta=2$ and real $u$, compare \eqref{ordinaryasym} with the formulas for several intervals of Charlier and Claeys \cite[Theorem~1.1, (1.11) and (1.12)]{CC} at the edge and Charlier \cite[Theorem~1.1, (1.6)]{Cha} in the bulk. Take a single interval, with parameter $\ii u/(2\pi)$ in \cite{CC} and length $x/2$ in \cite{Cha}, where the intensity is $1/\pi$. For the results of Basor and Widom and, independently, Budylin and Buslaev for a single interval in the sine process, see \cite[(1.4) and the discussion following it]{Cha}.

In the sine case $b=0$, whereas at the Airy edge $b^2/a$ is unbounded. In proving the derivative estimate \eqref{gain} we shall see how to estimate the contribution of the drift without dividing its square by $a$.

\proofof{Theorem~\ref{strip}}
Since $A'(t)=e^{\alpha t}$, an integration by parts in time will give us a factor $e^{-\alpha t}$ in the remainder when we replace $a$ and $b$ in \eqref{moving} by their averages. The correction involves two derivatives of $U$ in $\phi$. Applying the differential operator to it will require two more.

\emph{Gaining one derivative.}
Write $H^j$ for the Sobolev space of periodic functions with square integrable derivatives up to order $j$. For $S\ge0$ and $j\ge0$ we claim that
\begin{equation}\label{gain}
  \|U(S+1)\|_{H^{j+1}}\le C_j\|U(S)\|_{H^j}.
\end{equation}
In this proof the constants may depend on $K$ and $\beta$. We already know from Lemmas~\ref{airangular} and \ref{sinregular} that all the derivatives are bounded on compact time intervals, uniformly in $u\in K$.

For $Z=\partial_\phi^k U$ the two leading terms are $aZ''+(ka'+2wa+b)Z'$. All other spatial coefficients are uniformly bounded. We integrate the real drift by parts. In the derivative of $\int |Z|^2$ it contributes $-\int b'|Z|^2$. The terms with $a'$ and $wa$ are absorbed by the diffusion term up to a constant times $\int |Z|^2$ since $|a'|^2\le C a$. Thus summing over $0\le k\le j$ gives
\[
 (\|U\|_{H^j}^2)'\le C_j\|U\|_{H^j}^2-c\int a|\partial_\phi^{j+1}U|^2
\]
with $c>0$. Integrating this inequality and using Gronwall's lemma, we obtain
\[
 \sup_{S\le t\le S+1}\|U(t)\|_{H^j}^2+
 \int_S^{S+1}\!\int_0^p a(\phi-A(t))|\partial_\phi^{j+1}U(t,\phi)|^2\,\dd\phi\,\dd t
 \le C_j\|U(S)\|_{H^j}^2.
\]

At a zero of $a$ this estimate gives us no information on the derivative of order $j+1$. But as time varies the zeros move past each fixed angle. Thus the integral of $a(\phi-A(t))$ over a unit interval is strictly positive at every $\phi$. Let us use this integral as a weight. For $S\le t\le S+1$ put $W(t,\phi)=\int_S^t a(\phi-A(v))\,\dd v$ and $Z=\partial_\phi^{j+1}U$. Then $|W_\phi|^2\le C W$. For the Airy drift use $|a'|\le C a^{3/4}$, $|b|\le C a^{1/4}$ and Hölder's inequality to obtain
\[
 |W_\phi|\le C(t-S)^{1/4}W^{3/4},\qquad |bW_\phi|\le C a^{1/4}W^{3/4}\le C(a+W).
\]
This controls $-\int (bW)_\phi |Z|^2$. The extra mixed term is bounded by
\[
 2\int a|W_\phi Z Z'|\le \tfrac12\int Wa|Z'|^2+C\int a|Z|^2 .
\]
Indeed $|W_\phi|^2/W$ is bounded where $W>0$. All integrals in $\phi$ are over a period. As $W_t=a$, the same calculation with this weight gives for $E=\int W|Z|^2$ the bound $E'\le C_j(E+\|U\|_{H^j}^2+\int a|Z|^2)$. Since $E(S)=0$, the bounds on $\|U(t)\|_{H^j}^2$ and $\int_S^{S+1}\int a|Z|^2$ together with Gronwall's inequality give $E(S+1)\le C_j\|U(S)\|_{H^j}^2$. To remove the weight, let $B$ be a periodic primitive of $a-\av$. Integration by parts gives
\[
 W(S+1,\phi)-\av=-\int_S^{S+1}e^{-\alpha v}
                 \frac{\dd}{\dd v}B(\phi-A(v))\,\dd v=O(e^{-\alpha S}).
\]
Thus $W(S+1,\phi)$ is bounded away from zero for all sufficiently large $S$. On bounded $S$ intervals its minimum is positive by continuity, since the argument varies and $a$ has isolated zeros. This proves \eqref{gain}. Iteration gives $\|U(t)\|_{H^m}\le C_m\|U(t-m)\|_2$ for $t\ge m$.

\emph{Replacing the coefficients by their averages.}
Along with $B$ take a periodic primitive $B_1$ of $b$. Translating them as above, put
\[
  L=\av(D^2-w^2),\qquad C(t)=-e^{-\alpha t}(BD^2+B_1D).
\]
Differentiating the coefficients gives $C_t+\alpha C=(a-\av)D^2+bD$. Hence $V_0=U-CU$ satisfies the exact equation
\[
 \partial_t V_0=LV_0+\mathcal R,\qquad \mathcal R=(L+\alpha)CU-CU_t .
\]
To pass from an estimate on $V_0$ to one on $U$ we shall estimate the difference $CU$ directly, using \eqref{gain}. For a similar way of removing the leading interaction between Fourier modes in the pair correlation problem for $\SinB$, see Assiotis \cite[Sections~1.2 and 3.2]{Ass}.

At most four spatial derivatives occur, so for $t\ge j+4$,
\[
 \|\mathcal R(t)\|_{H^j}+\|CU(t)\|_{H^j}
              \le C_j e^{-\alpha t}\|U(t-j-4)\|_2 .
\]

On the Fourier mode of frequency $k=2\pi n/p$ the real part of the eigenvalue of $L$ is $-\av(k^2+2k\Im w)$. Thus the semigroup is contractive in every $H^j$ and on functions of mean zero it decays at least at the rate $\delta_K$ of \eqref{rate}.

Let $M(T)$ be the supremum of $\|U(t)\|_2$ for $0\le t\le T$ and $u\in K$. Duhamel's formula from $t_0\ge4$, followed by $U=V_0+CU$, gives
\[
 M(T)\le M(t_0)+\sup_K\|V_0(t_0)\|_2+C_0(1+\alpha^{-1})e^{-\alpha t_0}M(T).
\]
Choose $t_0$ large enough to absorb the last term. This is the required uniform bound.

The constant Fourier mode of $V_0$ now converges with error $O(e^{-\alpha t})$. Starting at $t_0\ge j+4$, the other modes in $H^j$ are bounded by a constant times
\[
 e^{-\delta_K(t-t_0)}+\int_{t_0}^t e^{-\delta_K(t-v)-\alpha v}\,\dd v .
\]

For $\eta$ as in \eqref{rate} this is $O(e^{-\eta t})$. Adding $CU$ back, we get the asserted estimate in every $H^j$, hence also for the uniform norm of any fixed derivative by Sobolev embedding. Evaluation at $\phi=A(t)$ gives \eqref{ordinaryasym} since $\mu=A(t)/p$ and $V=2\av t/p^2$. The limit is holomorphic by local uniform convergence. At $u=0$ it equals one. Since all the zeros of $G$ are negative, Hurwitz's theorem applied to the normalized functions in \eqref{ordinaryasym} proves nonvanishing in the strip.
\end{proof}

\subsection{The expected number of Airy points}

The leading term in \eqref{ordinaryasym} is quite explicit, whereas we have yet to determine even the first derivative of $C_\beta$ at zero in the Airy case. Once we know that the difference in \eqref{previewmean} between the mean and its leading term has a limit, there is a simple way to compute this limit.

\begin{theorem}\label{airmean}
For $\beta>0$ and $0<\eta<\min(3/2,3/\beta)$ there is a constant $d_\beta$ such that as $R\to\infty$,
\begin{align}
 \E N_{-R}&=\frac{2R^{3/2}}{3\pi}+\frac1{2\beta}-\frac14+O_{\beta,\eta}(R^{-\eta}),\label{expectation}\\
 \Var N_{-R}&=\frac{3\log R}{2\beta\pi^2}+d_\beta+O_{\beta,\eta}(R^{-\eta}).\label{variance}
\end{align}
For each fixed $j\ge3$, the $j$th cumulant of $N_{-R}$ has a finite limit, with error $O_{\beta,\eta,j}(R^{-\eta})$.
\end{theorem}

Gorin and Zhang \cite[Corollary~5.4]{GZ} obtained the equivalent of the mean. For the number of eigenvalues in a symmetric interval reaching both edges, Marino, Majumdar, Schehr and Vivo \cite[(3) and (13)]{MMSV} predicted a logarithmic term in the variance with coefficient $3/(\beta\pi^2)$. For one edge the coefficient is half as large, as predicted by Forrester \cite[Conjecture~6]{For14} and Gorin and Zhang \cite[(1.4)]{GZ}. Smith, Le Doussal, Majumdar and Schehr \cite[(20), (65) and Appendix~E]{SLMS} predict also the constant and the limits of the higher cumulants. For $\beta=1$ Bykhovskaya, Gorin and Sodin \cite[Lemma~8.8, (8.14)]{BGS} give the equivalent of the variance. It also follows from the argument of Landon and Sosoe \cite[Theorem~6.2, Lemma~6.6 and proof of Proposition~6.7]{LS}. Indeed the integer part of the average of two independent counts for $\beta=1$ has the law of the count for $\beta=2$. Taking the integer part changes the standard deviation by at most one. For $\beta=2$ Charlier and Claeys \cite[p.~4, after (1.12)]{CC} give the constant term as well. We do not evaluate $d_\beta$ in general.

For $\beta=1,2,4$ and fixed $u<0$, Bothner and Buckingham \cite[Theorems~1.2 and 1.3]{BB} give explicit formulas for the constant terms in the logarithms of the generating functions. We put $v=-u$ in all three cases and take $s=-R$ for $\beta=1,2$. For $\beta=4$ the argument in their Painlevé formula (1.5) and in Theorem~1.3 of \cite{BB} is $s=-2^{2/3}R$.

\proofof{Theorem~\ref{airmean}}
Choose a closed disc about zero small enough for \eqref{rate} to hold with the given $\eta$. We can take holomorphic logarithms in \eqref{ordinaryasym}, real at zero, and apply Cauchy's formula. This proves the assertions with an unknown constant $c_\beta$ in place of $1/(2\beta)-1/4$. Put $m(R)=\E N_{-R}$. For $h>0$, Tonelli's theorem gives
\[
 h\int_{\R} e^{-hR}m(R)\,\dd R=\E\sum_j e^{h l_j}
    =\frac{h^{-3/2}}{2\sqrt\pi}+\frac1{2\beta}-\frac14+O(h^{3/2})
\]
as $h\downarrow0$, by Gorin and Zhang \cite[Theorem~5.1, (5.1)]{GZ}, with $\mathbf k=2$. Indeed each point contributes $h\int_{-l_j}^\infty e^{-hR}\,\dd R=e^{hl_j}$. As they observe, the expansion also follows from the Brownian excursion formula of Gorin and Shkolnikov \cite[(2.9) and (2.10)]{GS}. The same constant, with an $o(1)$ remainder, occurs in Gaudreau Lamarre \cite[(1.6), (1.7) and Theorem~3.1]{GL}. Take $r=1$, the Dirichlet condition $w=\infty$, hence $r_0=0$, and $t=2h$ there.

Choose $h_0>0$ small enough that $\E\sum_j e^{h_0 l_j}<\infty$. On $R<0$ we have $m(R)\le e^{h_0R}\E\sum_j e^{h_0 l_j}$, so for $0<h<h_0/2$ this part of the integral contributes $O(h)$. On $R>0$ the leading term in \eqref{expectation} gives $h^{-3/2}/(2\sqrt\pi)$ by the gamma integral. Since $m(R)-2R^{3/2}/(3\pi)$ is bounded there and tends to $c_\beta$, the change of variable $v=hR$ and dominated convergence identify $c_\beta=1/(2\beta)-1/4$.
\end{proof}

This proves the predictions of Gorin and Zhang \cite[(1.3) and (1.4)]{GZ} for the mean and variance of the number of points above $-R$ at a fixed time in the Airy$_\beta$ line ensemble. We used \eqref{ordinaryasym} to prove that the difference between the mean and its leading term has a limit. The expansion of the expected trace then gives its value. See \cite[Remark~5.5]{GZ}.

\section{The probability attached to the label we remove}\label{uniform}

\subsection{Before and after the observation}

At the edge we remove a variable from the family of Theorem~\ref{main}. In the bulk we remove a variable first from the family for $P$ and then from the family for $H$. For each of these three operations let $W$ denote the Bernoulli parameter of the chosen variable. Let $G_0,G_1$ be the generating functions of the count before and after the deletion. Thus the respective pairs are
\[
        (Q_{-R},F_{-R}/\rho(-R)),\qquad (P,H),\qquad (H,J).
\]
In each case \eqref{transformair} or Theorem~\ref{twodel} gives
\begin{equation}\label{chosen}
   \E\frac1{1+(z-1)W}=\frac{G_1(z)}{G_0(z)}\qquad(z\in\C\setminus(-\infty,0]).
\end{equation}

\begin{proposition}\label{quotient}
For each of the three choices, uniformly on $K$ with $\eta$ as in \eqref{rate},
\begin{equation}\label{trans}
   \frac{G_1(e^u)}{G_0(e^u)}=\frac{u}{e^u-1}+O_{\beta,K,\eta}(X^{-\eta}).
\end{equation}
The value of the quotient on the right at zero is one. Furthermore
\[
 \frac{\rho(-R)}{\sqrt R/\pi}=1+O_{\beta,\eta}(R^{-\eta}),\qquad
 \frac{r(x)}{\lambda}=1+O_{\beta,\eta}(x^{-\eta}),
\]
with $\eta$ as in \eqref{rate} for $K=\{0\}$ in the respective equations.
\end{proposition}

For even positive integers $\beta$ the first oscillatory term in the expansion of the edge density given by Desrosiers and Forrester \cite[Corollary~9 and Proposition~15]{DF} has order $R^{-3/\beta}$ relative to $\sqrt R/\pi$. For $\beta=2$ compare the derivative estimate of Bothner, Its and Prokhorov \cite[Theorem~1.3 and Corollary~4.8, display following (4.6)]{BIP} for fixed $0<z<1$ at the edge. In their notation $t=-R$, $\gamma=1-z$ and $v=-\log z$. For all $\beta>0$ the convergence $r(x)\to\lambda$ follows already from Qu and Valkó \cite[Theorem~4]{QV}. Assiotis \cite[Theorem~1.1, (1)]{Ass} gives the leading term of the truncated pair correlation. With his normalization of intensity one, $\mathfrak h_\beta(x/(2\pi))=r(x)/\lambda-1$.

\proofof{Proposition~\ref{quotient}}
Write $Z=e^u-1$ and evaluate $U$ at $\phi=A(t)$. At the Airy crossing $y_\theta(t,0)=1/\sqrt R$ so that $\sqrt R\,h_\theta=Z F_{-R}$ by Lemma~\ref{airangular} and \eqref{der}. For the sine process \eqref{pde} gives $P_x=f_x=f_\theta$ at $\theta=0$. Differentiating this equality in $x$, and \eqref{pde} in $\theta$ before putting $\theta=0$, we obtain $P_{xx}=f_{x\theta}=f_{\theta\theta}$ there, since $a(0)=a'(0)=0$. Hence by \eqref{translation}, \eqref{firstpalm} and \eqref{spacings},
\[
 \frac{F_{-R}}{(\sqrt R/\pi)Q_{-R}}=\frac{\pi D U}{ZU},\qquad
 \frac HP=\frac{DU}{\lambda ZU},\qquad
 \frac{rJ}{\lambda P}=\frac{D^2U}{\lambda^2 Z^2U}.
\]

By Theorem~\ref{strip} the three right-hand sides are $u/Z,u/Z,(u/Z)^2$ respectively up to errors $O_{\beta,K,\eta}(X^{-\eta})$ away from zero. The estimate holds also near zero. Indeed before division the numerators vanish there to order at least one, one and two respectively, by the identities on the left. Apply Cauchy's formula on a small circle retaining the strict inequality in \eqref{rate}. Evaluating at zero gives the two intensity estimates. Dividing by the intensities and, in the third case, also by $H/P$ proves \eqref{trans}, since $u/Z$ has no zeros in the strip.
\end{proof}

We can already read off how much the count changes on average when we observe a point. In a neighbourhood of zero
\[
   \log\frac{G_1(e^u)}{G_0(e^u)}
        =-\frac u2-\frac{u^2}{24}+O(u^4)+O_{\beta,\eta}(X^{-\eta}).
\]
Thus at each of the three deletions the mean decreases by $1/2$ and the variance by $1/12$, up to errors $O_{\beta,\eta}(X^{-\eta})$, by Cauchy's formula.

\subsection{The density of an eigenvalue and that of a spacing} \label{densityratios}

Let us compare the probability of finding exactly $n$ points above $-R$ with the density at $-R$ of the $(n+1)$st largest point. In the bulk we compare $\Prob(M_x=n)$ for the ordinary process with $g_n(x)$, the density at $x$ of the $(n+1)$st point on the right under the reduced Palm law at zero.

For the ordinary count write $G(z)=Q_{-R}(z)$ or $P(x,z)$ and use the corresponding $\mu,V,C_\beta$ of Theorem~\ref{strip}. Thus
\[
\begin{array}{c|ccc}
 & X & \mu & V\\ \hline
 \AiB & R & 2R^{3/2}/(3\pi) & 3\log R/(2\beta\pi^2)\\
 \SinB & x & x/(2\pi) & 2\log x/(\beta\pi^2).
\end{array}
\]
Put
\[
 L(u)=\int_0^1\frac{\dd v}{1+(e^u-1)v}=\frac{u}{e^u-1}
       \quad (|\Im u|<\pi),\qquad L(0)=1.
\]

\begin{corollary}\label{localdensity}
Fix $\beta>0$ and a compact set $K\subset\R$. As $X\to\infty$, uniformly for integers $n\ge0$ such that $a=(n-\mu)/V\in K$, we have
\begin{equation}\label{localcount}
 [z^n]G(z)=\frac{e^{-Va^2/2}}{\sqrt{2\pi V}}
       \left(C_\beta(a)+O_{\beta,K}(V^{-1})\right).
\end{equation}
For the Airy process, with $\lambda_R=\sqrt R/\pi$, and for the sine process, with $\lambda=1/(2\pi)$, respectively,
\begin{align}
 \frac{f_{n+1}(-R)}{\lambda_R\Prob(N_{-R}=n)}
     &=L(a)+O_{\beta,K}(V^{-1}),\label{localairy}\\
 \frac{g_n(x)}{\lambda\Prob(M_x=n)}
     &=L(a)^2+O_{\beta,K}(V^{-1}).\label{localsine}
\end{align}
\end{corollary}

Let $M$ denote the ordinary count. By \eqref{ordinaryasym} and Cauchy's formula, $\E M=\mu+O_\beta(1)$ and $\Var M=V+O_\beta(1)$. Consequently, for $a\in K$,
\[
              \frac{n-\E M}{\Var M}=a+O_{\beta,K}(V^{-1}).
\]
Since $L$ has bounded derivative on compact real intervals, we can use this argument of $L$ in \eqref{localairy} and \eqref{localsine} with the same order of error. By Proposition~\ref{quotient} we may also replace $\lambda_R$ by $\rho(-R)$ in \eqref{localairy}, since $R^{-\eta}=o(V^{-1})$ for each $\eta>0$.

For $n-\mu=o(V)$ we have $C_\beta(a)\to C_\beta(0)=1$ and
\[
 \frac{(n-\E M)^2}{2\Var M}-\frac{Va^2}2
          =O_\beta(|a|+a^2+V^{-1})=o(1).
\]
Thus in this range \eqref{localcount} gives the Gaussian equivalent in Forrester's Conjecture~6 \cite[(2.28) to (2.30)]{For14}, both in the bulk and at the soft edge.

Forrester and Lebowitz \cite[pp.~7 and 8]{FL} proved a local central limit theorem for the ordinary bulk count when $\beta=4$ and for sums of two consecutive counting probabilities when $\beta=1$. For $\beta=2$ they obtained the corresponding result for both densities \cite[Theorem~1, (3.2), (3.3) and the discussion following (3.3)]{FL}. They take the intensity in the bulk to be one.

On the scale $n-\mu=O(\sqrt V)$ both ratios in \eqref{localairy} and \eqref{localsine} tend to one. To see the effect of prescribing a point, take for instance $n=\lfloor\mu+V\log 2\rfloor$. The two limits are now $\log 2$ and $(\log 2)^2$. In \eqref{localcount} it is important to use the actual value of $n$ in $a$, since rounding can change the leading term by a factor of order one.

We choose the radius of the circle of integration as in the proof of Theorem~3.4 in our work with Féray and Méliot \cite{FMN} on precise deviations. In that theorem the reference law is itself a lattice law. In \eqref{ordinaryasym} the exponential factor is Gaussian and the estimate stops short of $|\Im u|=\pi$. We shall use the location of the zeros to deal with the rest of the circle.

\proofof{Corollary~\ref{localdensity}}
Write $u=a+it$. In the integral
\[
 [z^n]G(z)=\frac1{2\pi}\int_{-\pi}^{\pi}e^{-n(a+it)}G(e^{a+it})\,\dd t,
\]
the exponent in \eqref{ordinaryasym} after multiplication by $e^{-nu}$ is
\[
  (\mu-n)(a+it)+\tfrac12 V(a+it)^2
                  =-\tfrac12 V(a^2+t^2).
\]
This explains the choice of $a$. The same circle will do for the two densities.

Take $B_0=G$ in each case and put
\[
 B_1(z)=F_{-R}(z)/\lambda_R \quad\text{at the edge},\qquad
 B_2(z)=r(x)J(x,z)/\lambda \quad\text{in the bulk}.
\]
Thus $[z^n]B_1=f_{n+1}(-R)/\lambda_R$ and $[z^n]B_2=g_n(x)/\lambda$. For $d=0,1$ at the edge and $d=0,2$ in the bulk, Theorem~\ref{strip} and Proposition~\ref{quotient} give
\begin{equation}\label{innerarc}
 e^{-n u} B_d(e^u)=e^{-V(a^2+t^2)/2}
       \big(D_d(u)+O_{\beta,K}(X^{-\eta})\big),\qquad
 D_d(u)=C_\beta(u)L(u)^d ,
\end{equation}
for $u=a+it$, $a\in K$, $|t|\le\pi/2$, with some $\eta>0$. Indeed we use $F_{-R}/(\rho(-R)Q_{-R})$ once at the edge and both $H/P$ and $J/H$ in the bulk, together with the estimates for $\rho(-R)/\lambda_R$ and $r(x)/\lambda$ in Proposition~\ref{quotient}.

In our joint work with Chhaibi, Méliot and Najnudel \cite[after (11.33)]{CMNN} we mentioned the difficulty of estimating the characteristic function of the tilted count over a whole period for general $\beta$. Here the location of the zeros allows us to bound the modulus on the remaining half of the circle. Each $B_d$ is a positive constant times a product of Bernoulli generating functions by Theorems~\ref{main}, \ref{palm} and~\ref{twodel}. For $0\le p\le1$,
\[
 |1-p+p e^{a+it}|^2=(1-p+p e^a)^2-4p(1-p)e^a\sin^2(t/2).
\]
Consequently the modulus of the product is nonincreasing in $|t|$ for $|t|\le\pi$, first for every finite product and then in the limit. On $\pi/2\le |t|\le\pi$ it suffices to apply \eqref{innerarc} at $t=\pi/2$. This gives a bound $O_{\beta,K}(e^{-Va^2/2-\pi^2 V/8})$ for the integrand in Cauchy's formula.

On the other half of the circle we use
\[
 \frac{D_d(a+it)+D_d(a-it)}2
       =D_d(a)-\frac{t^2}{2}D_d''(a)+O_{\beta,K}(t^4)
\]
by holomorphy on a neighbourhood of $K+\ii[-\pi/2,\pi/2]$. Integrating \eqref{innerarc} against $\dd t/(2\pi)$ gives
\begin{equation}\label{localcorrection}
 \sqrt{2\pi V}\, e^{Va^2/2}[z^n]B_d(z)
       =D_d(a)-\frac{D_d''(a)}{2V}+O_{\beta,K}(V^{-2}).
\end{equation}
Indeed the second and fourth moments of the centred Gaussian of variance $1/V$ are $1/V$ and $3/V^2$. The tails beyond $\pi/2$ contribute exponentially little in $V$, and $X^{-\eta}=o(V^{-2})$ since $V$ is a constant multiple of $\log X$. As $C_\beta(0)=1$ and $C_\beta$ is real and never vanishes on the real axis, it is bounded away from zero on $K$. Dividing \eqref{localcorrection} by the formula for $d=0$ gives \eqref{localairy} and \eqref{localsine}.
\end{proof}

The order of the error in \eqref{localsine} can already be seen at $x=2\pi n$. Then $a=0$. Since $\E M_x=x/(2\pi)$, differentiating the normalized generating function in \eqref{ordinaryasym} at zero gives $C_\beta'(0)=0$ by Cauchy's formula. Now $L(u)^2=1-u+5u^2/12+O(u^3)$, so that \eqref{localcorrection} gives
\[
 \frac{g_n(2\pi n)}{\lambda\Prob(M_{2\pi n}=n)}
        =1-\frac{5}{12V}+O_\beta(V^{-2}),\qquad
 V=\frac{2\log(2\pi n)}{\beta\pi^2}.
\]

Thus for large $n$ the ratio is less than one at $x=2\pi n$. Let us now keep the level or the length fixed and vary the rank. Write $\mathcal R_1(n)$ and $\mathcal R_2(n)$ for the left sides of \eqref{localairy} and \eqref{localsine} respectively, with $\rho(-R)$ in place of $\lambda_R$ at the edge. For $R>0$ this change multiplies the first ratio by $\lambda_R/\rho(-R)$, a positive factor independent of $n$. Both ratios are strictly decreasing in $n\ge0$, at every fixed level in the first case and every fixed length $x>0$ in the second.

Indeed, let $q_n$ be the probability of $n$ successes before a deletion and $b_n$ the same probability when we omit a given Bernoulli variable of parameter $p$. With $b_{-1}=0$ we have
\[
 q_n=(1-p)b_n+pb_{n-1},\qquad
 \frac{b_n}{q_n}=\frac1{1-p+p\,b_{n-1}/b_n}.
\]
It thus suffices for a single deletion to show that $b_{n-1}/b_n$ increases strictly with $n$. Take first a finite product $B$ of the remaining factors. By \hypertarget{rollecoeff}{Rolle's theorem} $T=B^{(n-1)}$ has only negative zeros for $1\le n<\deg B$. Hence $(\log T)''(0)\le0$, or
\[
 \big([z^{n-1}]B\big)\big([z^{n+1}]B\big)\le\frac n{n+1}\big([z^n]B\big)^2.
\]
Passing to the limit gives $b_{n-1}b_{n+1}\le n b_n^2/(n+1)$. All the $b_n$ are positive since infinitely many parameters remain, each in $(0,1)$, with finite sum. The factor $n/(n+1)$ thus gives the strict inequality $b_{n-1}/b_n<b_n/b_{n+1}$, also true for $n=0$. Hence $b_n/q_n$ decreases strictly. We can average over the omitted variable since the weights in Theorems~\ref{palm} and~\ref{twodel} do not depend on $n$. This gives the assertion at the edge. In the bulk we multiply the two successive ratios of probabilities, first for $H$ relative to $P$ and then for $J$ relative to $H$, and multiply by $r(x)/\lambda$.

To see where each ratio falls below one we need the first correction near the mean. Put $m=\E M$ for the ordinary count and $h=L^d$, $d=1,2$. Fix $A>0$. Uniformly for $|n-m|\le A$ we have $a=O_{\beta,A}(V^{-1})$. Dividing \eqref{localcorrection} by its counterpart for $d=0$ and using Proposition~\ref{quotient}, we obtain
\[
\begin{aligned}
 \mathcal R_d(n)
 &=h(a)-\frac{h''(a)+2h'(a)C_\beta'(a)/C_\beta(a)}{2V}
       +O_{\beta,A}(V^{-2})\\
 &=1+\frac{h'(0)(n-\mu-C_\beta'(0))-h''(0)/2}{V}
       +O_{\beta,A}(V^{-2})\\
 &=1-\frac{d}{2V}\left(n-m+\frac{3d-1}{12}\right)+O_{\beta,A}(V^{-2}).
\end{aligned}
\]
Indeed $m=\mu+C_\beta'(0)+O_\beta(X^{-\eta})$ for some $\eta>0$ by \eqref{ordinaryasym}. Since $L(u)=1-u/2+u^2/12+O(u^3)$, we have $h'(0)=-d/2$ and $h''(0)=d(3d-1)/12$.

Take $A=2$. For large $X$ each ratio is greater than one at $\lfloor m\rfloor-1$ and less than one at $\lceil m\rceil$. The main term is affine in $n$, so that the estimate with error $O_\beta(V^{-2})$ still holds if we interpolate linearly between consecutive integers in this range. Each interpolated ratio thus takes the value one exactly once, at
\[
 m-\frac16+O_\beta(V^{-1})\quad\text{at the edge},\qquad
 m-\frac5{12}+O_\beta(V^{-1})\quad\text{in the bulk}.
\]
Here the rank is $n+1$.

We can see both constants in the same interval. By \eqref{trans} and the Bernoulli products of Theorem~\ref{twodel}, the proof of \eqref{localcorrection} applies to $H$ and $J$ with $d=1$ and $2$ respectively. Let us compare the probability of finding exactly $k$ points in $(0,x)$ under each of these two laws with the ordinary probability. For a suitable choice of $x$ the terms of order $1/V$ in the two ratios will be opposite. Writing $m=k+t$ with $0<t<1$, we are led to solve
\[
 \frac12\left(t-\frac16\right)=\frac5{12}-t,
\]
whence $t=1/3$. Thus for $x=2\pi(k+1/3)$ we obtain
\[
 \frac{\Prob^{!0}(M_x=k)}{\Prob(M_x=k)}
 =1+\frac1{12V}+O_\beta(V^{-2}),\qquad
 \frac{\Prob^{!0,x}(M_x=k)}{\Prob(M_x=k)}
 =1-\frac1{12V}+O_\beta(V^{-2}).
\]
For large $k$, prescribing the left endpoint increases the probability of finding exactly $k$ points in the interval, whereas prescribing both endpoints decreases it.

\subsection{An arc of a circle}\label{arcs}

For the two uniform laws in the bulk we need \eqref{trans} only for real $u$ close to zero. Using mixed moments of characteristic polynomials on the circle, we shall see how each prescribed endpoint contributes a factor $u/(e^u-1)$ to the asymptotic formula for the generating function of the count. We obtain the same order of approximation to the uniform law as soon as the expected numbers of points on the arc and on its complement both tend to infinity. In particular the angle subtended by the arc may tend to zero.

We shall use our joint work with Chhaibi, Méliot and Najnudel \cite{CMNN} to prove \eqref{arcestimate} and to identify $C_\beta(u)$ in Theorem~\ref{strip} for $\SinB$ and real $u$. The exact deletion rules on the circle and the proofs of Theorems~\ref{main} to~\ref{joint}, Theorem~\ref{edge} and Corollary~\ref{localdensity} do not require these moment estimates.

Take $N\ge2$ points of the circular $\beta$ ensemble and multiply the angles by $N$. Put $x=N\theta$, $0<\theta<2\pi$, so that the intensity is $\lambda=1/(2\pi)$. Write $P_N,H_N,J_N$ for the three generating functions in $(0,x)$ when we prescribe respectively no point, the point $0$, and the two points $0,x$, always removing the prescribed points. Write $r_N$ for the intensity at $x$ after prescribing and removing $0$. Put
\[
                       X=N|1-e^{\ii\theta}|.
\]
Thus $X\to\infty$ means that the arc and its complement both tend to infinity in units of mean spacing.

\begin{corollary}\label{arclaw}
For every $\beta>0$ the interlacing, strict motion and two deletion rules of Theorem~\ref{twodel} hold for $P_N,H_N,J_N$ with lists of sizes $N,N-1,N-2$ respectively, with $r_N$ in place of $r$ and the inequalities restricted to the indices present. For either deletion the chosen parameter $W$ satisfies
\[
                      \Delta(W)\asymp_\beta1/\log X\qquad(X\to\infty).
\]
The conclusion of Theorem~\ref{joint} holds with the finite lists and $X$ in place of $x$ in the error term.
\end{corollary}

For $\beta=4$, Kargin \cite[Theorem~1.8, p.~8 and Section~5.1]{Karg} expressed $P_N$ in terms of the eigenvalues of the restricted kernel and gave numerical evidence that they lie in $[0,1]$. We shall factor $P_N$ directly.

\proofof{the finite deletion rules in Corollary~\ref{arclaw}}
For an angle $\varphi\in(0,2\pi)$ put $u=\cot(\varphi/2)$ and $s=\cot(\theta/2)$. We count the $u>s$. Since
\[
 |e^{\ii\varphi}-e^{\ii\psi}|=\frac{2|u-v|}{\sqrt{1+u^2}\sqrt{1+v^2}},
 \qquad v=\cot(\psi/2),\qquad |\dd\varphi|=\frac{2|\dd u|}{1+u^2},
\]
the weight for $n$ points with additional factors $|1-e^{\ii\varphi}|^A|e^{\ii\theta}-e^{\ii\varphi}|^B$ at each point, $A>-1$ and $B\ge0$, becomes, up to a constant,
\[
               |u-s|^B (1+u^2)^{-1-(\beta(n-1)+A+B)/2}.
\]
Indeed $|1-e^{\ii\varphi}|=2/\sqrt{1+u^2}$. The integrand in the moment condition of Proposition~\ref{finitezeros} is of order $|u|^{-2-A}$ at infinity. Thus Proposition~\ref{finitezeros} gives simplicity and strict motion for all these powers, since $s$ has negative derivative in $x$. For $B=0$ this is the circular Jacobi ensemble of Bourgade, Nikeghbali and Rouault \cite[Theorem~3.3]{BNR} with real parameter $A/2$.

For $P_N,H_N,J_N$ we take $(n,A,B)$ equal to $(N,0,0)$, $(N-1,\beta,0)$ and $(N-2,\beta,\beta)$ respectively, with $J_2=1$. In the ordinary ensemble reflection about the midpoint of the arc interchanges its two endpoints and preserves the law. Thus, as in \eqref{firstpalm}, and then by differentiating with the left endpoint fixed at a particle, we have
\[
       \partial_x P_N=\lambda(z-1)H_N,\qquad
       \partial_x H_N=r_N(x)(z-1)J_N .
\]
Indeed each of the $N-1$ remaining coordinates reaching $x$ contributes a factor $z-1$ times the generating function of the other points conditional on this coordinate being $x$. Their marginal densities sum to $r_N(x)>0$ by the explicit density. Differentiating the finite products gives the deletion rules and strict interlacing by Lemma~\ref{removal}.
\end{proof}

To identify the contribution of each endpoint we first consider a moment at a single point. Let $\varphi_1,\ldots,\varphi_n$ be the angles of an ordinary circular $\beta$ ensemble of size $n$, taken in $(0,2\pi)$. For $q\in\{0,\beta\}$ and $s\in\R$ put
\[
 M_n(q,s)=\E\prod_{j=1}^n \left(|1-e^{-\ii\varphi_j}|^q
                  \exp\{s\arg(1-e^{-\ii\varphi_j})\}\right),
\]
where we take the principal argument in each factor. In the notation of \cite[(11.1)]{CMNN},
\[
 C_\beta^{\rm rj}(0,s)=\lim_{n\to\infty} n^{-s^2/(2\beta)}M_n(0,s).
\]
When neither point is prescribed, the two endpoints give the square of this constant since $M_n(0,s)=M_n(0,-s)$ by reflection.

Let $T_{m,N}$ denote in turn $P_N,H_N,J_N$ for $m=0,1,2$. There are $n=N-m$ free particles. Put $s=u/\pi$. For every $0<c<\min(2/\beta,1/2)$ we have, uniformly for $u$ in compact real intervals as $X\to\infty$,
\begin{equation}\label{arcestimate}
 T_{m,N}(e^u)=e^{Nu\theta/(2\pi)}X^{s^2/\beta}
 C_\beta^{\rm rj}(0,s)^2
 \left(\frac{u}{e^u-1}\right)^m(1+O(X^{-c})).
\end{equation}
Indeed, for $0<\varphi<2\pi$ with $\varphi\ne\theta$, the principal arguments satisfy
\[
 \arg(1-e^{-\ii\varphi})-\arg(1-e^{\ii(\theta-\varphi)})
       =\pi\one_{\{0<\varphi<\theta\}}-\theta/2 .
\]
Thus we use argument weights $(s,-s)$ at $0,\theta$ as in \cite[(11.21)]{CMNN} and divide the mixed moment by its value at $s=0$. All root powers are nonnegative, so that $\varepsilon_K=1$ in \cite[Theorem~11.11]{CMNN}, and $n\min(1,|1-e^{\ii\theta}|)\ge X/4$ for $N\ge4$. Hence the error in that theorem is $O(X^{-c})$ even when the endpoints approach one another. The two argument powers and their interaction give $(n|1-e^{\ii\theta}|)^{s^2/\beta}$ by \cite[(11.2)]{CMNN}. Replacing $n$ here by $N$ costs a relative $O(1/N)$.

Let us check the sign of the remaining exponential. Write $q_1,q_2$ for the root powers, so $q_1+q_2=m\beta$, and $s_1=s$, $s_2=-s$. In the two powers of $1-e^{-\ii\theta}$ and $1-e^{\ii\theta}$ in \cite[(11.2)]{CMNN} the arguments are $(\pi-\theta)/2$ and its opposite. Substituting $(q_j\mp\ii s_j)/2$ for the two parameters there gives the factor
\[
 \exp\left\{\frac{q_1s_2-q_2s_1}{2\beta}(\pi-\theta)\right\}
                 =e^{-mu(\pi-\theta)/(2\pi)}.
\]
We obtain the same sign from \cite[(11.3)]{CMNN} since the representative of $0-\theta$ in $(0,2\pi)$ is $u_{12}=2\pi-\theta$. Multiplying by $e^{nu\theta/(2\pi)}$ from the count gives $e^{Nu\theta/(2\pi)-mu/2}$. The root interaction cancels after division. It remains to see how prescribing a point changes the constant at that endpoint. Telescoping the gamma factors in \cite[(11.1)]{CMNN} gives
\[
 \frac{M_n(\beta,s)}{M_n(\beta,0)M_n(0,s)}
 =\frac{|\Gamma(1+\ii s/2)|^2\Gamma(1+n\beta/2)^2}
        {|\Gamma(1+n\beta/2+\ii s/2)|^2}
 \longrightarrow\frac{u/2}{\sinh(u/2)} .
\]

Indeed increasing the root power from zero to $\beta$ shifts the denominator indices by one. By Stirling's formula the quotient of the factors with arguments involving $n$ is $1+O(1/n)$ uniformly for $s$ in a compact real interval. The reflection formula gives the displayed limit, which is the same at $-s$. Each such factor combined with $e^{-u/2}$ gives $u/(e^u-1)$, proving \eqref{arcestimate}. Taking successive quotients gives \eqref{trans} for real $u$ with error $O(X^{-c})$ in both cases.

To pass to the sine process, hold $x$ fixed and large and let $N$ tend to infinity with $\theta=x/N$, so that $X\to x$. The circular limit and the Bernoulli bound
\[
 P_N(x,e^{2|u|})\le\exp\{\lambda x(e^{2|u|}-1)\}
\]
give convergence of the exponential moments. For $m=0$ the error in \eqref{arcestimate} is uniform in this range. Letting $x$ tend to infinity and comparing with \eqref{ordinaryasym} gives $C_\beta(u)=C_\beta^{\rm rj}(0,u/\pi)^2$ for real $u$.

With both endpoints prescribed, let us integrate the product $r_N J_N$ against a smooth function of the length with compact support in $(0,\infty)$. Write $M_{N,x}$ for the ordinary count on the circle. For fixed $z>0$, $z\ne1$, the differentiation formulas in the proof of Corollary~\ref{arclaw} give
\[
  \partial_x P_N=\lambda(z-1)H_N,\quad
  \partial_x^2P_N=\lambda(z-1)^2r_NJ_N,\quad
  \partial_x^2\E[M_{N,x}(M_{N,x}-1)]=2\lambda r_N .
\]
For the last equality differentiate twice in $z$ at one. By the same exponential moment bound, $P_N$ and the second factorial moment converge in $L^1$ on compact length intervals. Taking derivatives in the sense of distributions gives the convergence of $H_N,r_NJ_N,r_N$ to $H,rJ,r$ respectively on $(0,\infty)$, by \eqref{firstpalm} and \eqref{spacings}.

Let us deduce that $J_N(x,z)\to J(x,z)$ for every $x>0$. By Corollary~\ref{arclaw} the Bernoulli parameters of $J_N$ increase with the length. Hence for $z>1$ the function $J_N(\cdot,z)$ is nondecreasing. It follows that $J_N(x,z)$ lies between any two averages of $J_N(\cdot,z)$ taken just to the left and to the right of $x$. Take for each average the measure $r_N(y)\psi(y)\,\dd y$ divided by its mass, where $\psi$ is a nonnegative smooth function of integral one supported in $(x-\epsilon,x)$ or $(x,x+\epsilon)$, with $0<\epsilon<x$. For fixed $\psi$ the averages converge to the corresponding averages of $J$ with $r$ in place of $r_N$, since $r>0$. Now let $\epsilon$ tend to zero and use the continuity of $J$. For $0<z<1$ the inequalities are reversed. The same argument with $\dd y$ in place of $r_N(y)\,\dd y$ gives convergence of $H_N$, and at $z=1$ all the generating functions equal one.

We can therefore let $N$ tend to infinity in the two successive quotients in \eqref{arcestimate}. Since the error bound there is uniform for $u$ in a compact real interval, we recover \eqref{trans} in the bulk for real $u$ with error $O(x^{-c})$, $0<c<\min(2/\beta,1/2)$.

\subsection{The error in the uniform approximation}\label{accuracy}

The integral of $1/(1+(z-1)p)$ over $0\le p\le1$ is $\log z/(z-1)$. We have one deletion at the Airy edge, two in the sine process and two on the circle. In each case every subsequential weak limit of the law of $W$ has this transform for real $z$ near one. Indeed we use \eqref{chosen} and \eqref{trans} for the limiting processes and take successive quotients in \eqref{arcestimate} on the circle. Expanding about one gives the moments of the uniform distribution, which determine it on $[0,1]$. To estimate the error in the distribution function it suffices to estimate the error in this transform uniformly for real $z$ in a neighbourhood of one.

\begin{lemma}\label{inversion}
Let $\nu$ be a probability measure on $[0,1]$, depending on $X$, and $m$ uniform measure on $[0,1]$. Suppose that for some $c>0$,
\[
 \int\frac{\dd(\nu-m)(p)}{1+(z-1)p}=O(X^{-c})
\]
uniformly on a fixed real neighbourhood of one. Then the Kolmogorov distance from $\nu$ to $m$ is $O(1/\log X)$.
\end{lemma}

\proofof{Lemma~\ref{inversion}}
Let us put $2p-1=\cos\theta$. To use the Poisson kernel we would like $1+(z-1)p$ to be proportional to $1-2t\cos\theta+t^2$. Both expressions are affine in $p$. Comparing their values at $p=1$ and $p=0$ gives $z=((1-t)/(1+t))^2$. The Poisson formula now gives, for $|t|<1$,
\[
 \frac{1-t}{1+t}\int\frac{\dd(\nu-m)(p)}{1+(z-1)p}
 =2\sum_{k\ge1}d_k t^k,\qquad
 d_k=\int T_k(2p-1)\,\dd(\nu-m)(p).
\]
Here $T_k(\cos\theta)=\cos(k\theta)$. Choose $0<r_0\le1/16$ so that real $|t|\le r_0$ gives $z$ in the neighbourhood of the hypothesis. Truncate at $n=\lfloor c\log X/\log(1/r_0)\rfloor$. The supremum of the truncated sum on $[-r_0,r_0]$ is $O(r_0^n)$, since $X^{-c}\le r_0^n$ and the discarded tail is at most $4r_0^{n+1}/(1-r_0)$. Expand the polynomial at $t=r_0 y$ in $T_j(y)$. Each coefficient is $O(r_0^n)$ by cosine orthogonality. Also $\sup_{|y|\le1}|T_j(y)|\le(1+\sqrt2)^j$ by recurrence on the complex disc. Summing the resulting geometric progression and using Cauchy's estimate on $|y|=1$ gives
\[
  2r_0^k|d_k|\le C r_0^n(1+\sqrt2)^n,\qquad
  |d_k|\le C\big((1+\sqrt2)\sqrt{r_0}\big)^n\quad(1\le k\le n/2).
\]

Lift $p$ with equal probabilities to $\pm\arccos(2p-1)$ on the circle. The lift of $m$ has density $|\sin\theta|/4$. The Fourier coefficients of the difference of the two measures are $d_{|k|}$ for $k\ne0$, and zero for $k=0$. Write $\Delta$ for the supremum of the absolute discrepancies over arcs, allowing either endpoint convention. By complements take an arc with positive discrepancy at least $\Delta-\epsilon$. Enlarge it by $B/n$ at either end, taking the full circle if necessary. Every translate of the enlarged arc by at most $B/n$ contains the original arc and has discrepancy at least $\Delta-\epsilon-O(B/n)$ since the reference density is bounded. All others have discrepancy at least $-\Delta$.

Average these discrepancies against the Fejér kernel of degree $\lfloor n/2\rfloor$, normalized to have integral one. Its mass outside $[-B/n,B/n]$ is at most $1/4$ for a sufficiently large fixed $B$, by its bound $C/(n\theta^2)$ for $0<|\theta|\le\pi$. The average is therefore at least $\Delta/2-\epsilon-O(B/n)$. Expanding the Fejér kernel, we find that the absolute value of this average is at most $2\sum_{1\le k\le n/2}|d_k|$, which is exponentially small in $n$. Letting $\epsilon\downarrow0$ gives $\Delta=O(1/n)$. Each interval $[0,y]$ lifts to an arc.
\end{proof}

\proofof{Theorem~\ref{uniflabel}, \eqref{bulkuniform} and the two marginal bounds in Corollary~\ref{arclaw}}
For the upper bounds apply Lemma~\ref{inversion} to \eqref{chosen}, using Proposition~\ref{quotient} for the limiting processes and \eqref{arcestimate} on the circle. For the lower bounds we use the fact that the chosen parameter has a discrete distribution.

Let $\nu$ be any probability law supported on the list of parameters before deletion and $\epsilon$ its Kolmogorov distance from the uniform distribution. Write $p_i$ for the parameters before deletion and $V_0=\sum_i p_i(1-p_i)$ for the variance of the corresponding count. Each atom of $\nu$ has mass at most $2\epsilon$. Since $p(1-p)$ has variation $1/2$, integration by parts gives
\begin{equation}\label{atomlower}
  \tfrac16-\tfrac12\epsilon\le \int p(1-p)\,\dd\nu(p)\le2\epsilon V_0,
       \qquad \epsilon\ge\frac1{12V_0+3}.
\end{equation}

Indeed the contribution of the label $i$ to the integral is at most $2\epsilon p_i(1-p_i)$. For the ordinary counts, \eqref{ordinaryasym} and \eqref{arcestimate} with $m=0$ give
\[
 \log\E e^M+\log\E e^{-M}
   =\sum_i\log\{1+2(\cosh 1-1)p_i(1-p_i)\}=O_\beta(\log X),
\]
where $M$ denotes the corresponding count. Since $\log(1+u)\ge u/(1+u)$ for $u\ge0$ and $p_i(1-p_i)\le1/4$, we obtain $V_0=O_\beta(\log X)$. Interlacing changes the variance by at most the total variation of $p(1-p)$, by summing the differences on disjoint intervals and appending a zero if necessary. This gives the required lower bound in every case.
\end{proof}

\section{Two deletions from the original family}\label{last}

In \eqref{firstdel} we removed a label $I$ from the list $(\rho_i)$. In \eqref{seconddel} the label $K$ belongs to the list $(\sigma_k)$. We shall use $K$ to choose a second label $L$ in the original list. The same proof will give Theorem~\ref{joint} and its finite analogue for the arc of Corollary~\ref{arclaw}, with $X$ in place of $x$ in the error term.

\subsection{The joint law of the two labels}

\proofof{Theorem~\ref{joint} and the last assertion of Corollary~\ref{arclaw}}
Fix the length, suppress $x$ and, on the circle, the subscript $N$. Put $D_p(q)=1+(q-1)p$. By \eqref{firstdel} and \eqref{seconddel}, or their finite analogues,
\[
   \frac HP=\sum_i\frac{a_i}{D_{\rho_i}},\qquad
   \frac JH=\sum_k\frac{b_k}{D_{\sigma_k}},\qquad
   \rho_k>\sigma_k>\rho_{k+1}.
\]
Both indices run over the positive integers in the sine case. On the circle $1\le i\le N$ and $1\le k<N$. All our choices are independent of the Bernoulli trials.

Let us start with the second label. Choose $K$ with law $(b_k)$ and fix $K=k$. Write
\[
                 u=\rho_k,\qquad t=\sigma_k,\qquad \ell=\rho_{k+1}.
\]
Given $K=k$, the generating function we need is $H/D_t$. We shall arrange to have this same generating function even when we are told the value $L=j$. If $c_i$ is the conditional probability of $I=i$ given $K=k,L=j$, we want $c_j=0$ and
\[
             \sum_{i\ne j}c_i\frac{P}{D_{\rho_i}D_{\rho_j}}=\frac H{D_t}.
\]
Take $i\ne j$ and put $q=1-1/\rho_i$. Only one term survives on the left. On the right use the first deletion formula for $H$. We find
\[
           c_i=a_i\frac{\rho_i-\rho_j}{\rho_i-t}
              =a_i\left(1+\frac{t-\rho_j}{\rho_i-t}\right).
\]
These evaluations cause no difficulty even for the infinite list. Each product with factors omitted is bounded by $\exp(|q-1|\sum_i\rho_i)$, locally bounded in $q$.

If $j<k$, take $i=k$. If $j>k+1$, take $i=k+1$. In either case we obtain a negative probability. For $j=k$ or $k+1$ all the weights are nonnegative, and the formula gives zero at $i=j$. They sum to one since at $q=1-1/t$ we have $H/P=0$, whence
\[
                       \sum_i\frac{a_i}{\rho_i-t}=0.
\]
For this fixed $k$ the absolute denominators are at least $\min(u-t,t-\ell)>0$.

Let us use the zero $q=1-1/\rho_i$ once more. The affine function $c_iD_t-a_iD_{\rho_j}$ vanishes there and takes the value $c_i-a_i$ at one. Thus
\[
        c_iD_t-a_iD_{\rho_j}=(c_i-a_i)D_{\rho_i}.
\]
This holds also for $i=j$. For $0<q<1$ divide by $D_{\rho_i}\ge q$ and sum over $i$. Since both sets of weights sum to one we obtain
\[
          D_t\sum_i\frac{c_i}{D_{\rho_i}}=D_{\rho_j}\frac HP .
\]
Multiplying by $P/(D_tD_{\rho_j})$ gives the required generating function.

We must still recover the law $(a_i)$ of the first label. In the second expression for $c_i$ we see that the correction disappears on averaging over $L$ precisely when $\E(\rho_L\mid K=k)=t$. Thus we take $\Prob(L=k\mid K=k)=(t-\ell)/(u-\ell)$, putting the remaining mass on $k+1$. We then have $\Prob(I=i\mid K=k)=a_i$ for every $i$. Hence $I$ and $K$ are independent. We can just as well start by choosing them. By Bayes' formula, given $I=i,K=k$ and writing $p=\rho_i$, we take
\begin{equation}\label{pairlaw}
 \begin{aligned}
 \Prob(L=k\mid I=i,K=k)&=\frac{t-\ell}{u-\ell}\frac{p-u}{p-t},\\
 \Prob(L=k+1\mid I=i,K=k)&=\frac{u-t}{u-\ell}\frac{p-\ell}{p-t}.
 \end{aligned}
\end{equation}
Removing $I$ gives $H$. Removing both labels gives $H/D_t$ conditionally on $K=k,L=j$, hence $J$ on averaging. For the last averaging take $0<q<1$, where all the conditional generating functions are bounded by one. On the circle with $N=2$ the two labels exhaust the list, so the sum is zero and its generating function is one.

Put $\epsilon_1=\Delta(\rho_I)$ and $\epsilon_2=\Delta(\sigma_K)$. To estimate the error in replacing $\sigma_K$ by $\rho_L$, observe that for $0\le y\le1$ the indicators of $\rho_L\le y$ and $\sigma_K\le y$ can differ only if
\[
                        \rho_{K+1}\le y<\rho_K .
\]
There is at most one such $K$. Its probability is at most $2\epsilon_2$, by the size of the jump of the distribution function of $\sigma_K$. This remains true given any $I=i$. Consequently
\[
 \begin{aligned}
 \sup_{i,\,0\le y\le1}|\Prob(\rho_L\le y\mid I=i)-y|&\le3\epsilon_2,\\
 \sup_{0\le s,y\le1}|\Prob(\rho_I\le s,\rho_L\le y)-sy|&\le\epsilon_1+3\epsilon_2 .
 \end{aligned}
\]
Use \eqref{bulkuniform} or the marginal bounds of Corollary~\ref{arclaw}. Taking $y=1$ gives the lower bound $\epsilon_1$ for the second supremum. For every admissible $i$ the distance conditional on $I=i$ is at least $1/(12V_0+3)$ by \eqref{atomlower} in Section~\ref{accuracy}, with $V_0$ the variance of the ordinary count.
\end{proof}

\subsection{The law of the parameters given the remaining count}

Let us return to the choice of a label at $-R$. Suppose we are also told that exactly $n$ of the remaining variables exceed $-R$. Should we still expect $p_{I_R}(-R)$ to be asymptotically uniform?

Write $M$ for the ordinary Bernoulli sum. At the edge choose $I_R$ independently of the $X_j$ with $\Prob(I_R=i)=d_i(-R)/\rho(-R)$ as in Theorem~\ref{uniflabel} and put
\[
 W=(p_{I_R}(-R)),\qquad d=1,\qquad S=\sum_{j\ne I_R}\one_{\{X_j>-R\}} .
\]
In the bulk let $B_j$ be the independent Bernoulli variables of parameters $\rho_j$. Choose $I,K$ as in Theorem~\ref{joint}, using Corollary~\ref{arclaw} on the circle. Given $I,K$, choose $L$ according to \eqref{pairlaw}, independently of the trials, and put
\[
 W=(\rho_I,\rho_L),\qquad d=2,\qquad S=\sum_{j\notin\{I,L\}} B_j .
\]
We use $X,\mu,V$ of Corollary~\ref{localdensity} for the limiting processes. On the circle we take
\[
    X=2N\sin(\theta/2),\qquad \mu=N\theta/(2\pi),\qquad
    V=2\log X/(\beta\pi^2).
\]

Put $a=(n-\mu)/V$. When we omit a trial of parameter $p$ we divide the generating function by $1+(z-1)p$. In the proof of Corollary~\ref{localdensity} we used the circle of radius $e^a$ to find the coefficient of $z^n$. At $z=e^a$ the omission of the trial thus multiplies the integrand by $h_a(p)=1/(1-p+pe^a)$. We shall see that to a first approximation we need only give the uniform law on $[0,1]$ this weight. After normalization we obtain the distribution function
\[
 \mathcal F_a(y)=\frac{\int_0^y h_a(p)\,\dd p}{\int_0^1 h_a(p)\,\dd p}
          =\frac{\log(1+(e^a-1)y)}a
 \quad(0\le y\le1,\ a\ne0),\qquad \mathcal F_0(y)=y .
\]

The normalizing integral is the factor $L(a)$ in \eqref{localairy}.

\begin{corollary}\label{givenrank}
Fix $\beta>0$ and a compact set $\mathcal K\subset\R$. As $X\to\infty$, uniformly for integers $n\ge0$ with $a=(n-\mu)/V\in\mathcal K$,
\[
 \sup_{y\in[0,1]^d}
 \left|\Prob(W\le y\mid S=n)-\prod_{j=1}^d \mathcal F_a(y_j)\right|
                       \asymp_{\beta,\mathcal K} V^{-1},
\]
where the inequalities are coordinatewise. For $d=2$ we also have, uniformly in the first label $i$ ($1\le i\le N$ on the circle and $i\ge1$ for $\SinB$),
\[
 \sup_{0\le y\le1}\left|\Prob(\rho_L\le y\mid I=i,S=n)-\mathcal F_a(y)\right|
                       \asymp_{\beta,\mathcal K} V^{-1}.
\]
\end{corollary}

At the edge $\Prob(S=n)=f_{n+1}(-R)/\rho(-R)$. By independence, the joint density at $s$ of the $(n+1)$st largest of the independent variables and its label $i$ is
\[
                d_i(s)\Prob\left(\sum_{j\ne i}\one_{\{X_j>s\}}=n\right).
\]
At $s=-R$ divide by $f_{n+1}(-R)$. By \eqref{deletion} the resulting probability is exactly $\Prob(I_R=i\mid S=n)$. For $\SinB$ we have $\Prob(S=n)=g_n(x)/r(x)$. The two labels belong to our representation of this count. In all three cases $n\to\infty$ uniformly in the stated range. On the circle $\min(\mu,N-\mu)\ge X/(2\pi)$, so that $N-n\to\infty$ as well.
The distances in Corollary~\ref{givenrank} concern distribution functions. In total variation the distance to the continuous law is one.

\proofof{Corollary~\ref{givenrank}}
Fix the labels to be removed and write $w=(w_1,\ldots,w_d)$ for their parameters. We put the trials back one at a time. Just before restoring the trial of parameter $w_j$, let $T$ denote the sum and put $q_k=\Prob(T=k)$. For large $X$ both $q_{n-1}$ and $q_n$ are positive. Restoring this trial multiplies $q_n$ by
\[
                 1-w_j+w_j\,\frac{q_{n-1}}{q_n}.
\]
We shall show that $\log(q_{n-1}/q_n)=a+O_{\beta,\mathcal K}(V^{-1})$ at each step.

Put $t=\log(q_{n-1}/q_n)$. If we give $T$ weight proportional to $e^{tT}$, the values $n-1$ and $n$ have the same probability. We claim that its new mean lies between $n-1$ and $n$. This is a case of Darroch's rule \cite{Darroch}. See also Pitman \cite[(20) and (21)]{Pitman} and, for summable parameters, Gnedin \cite[Section~6.2, between (22) and (23)]{Gnedin}. Here we can see it directly.

For each trial $B_i$ in $T$, of parameter $p_i$, put $c_i(k)=\Prob(B_i=1\mid T=k)$ under the original law, for $q_k>0$. As in the \hyperlink{rollecoeff}{argument with Rolle's theorem} in Section~\ref{densityratios} following \eqref{localcorrection}, the probabilities of $T-B_i$ are log concave. Thus
\[
  1-c_i(k)=(1-p_i)\frac{\Prob(T-B_i=k)}{q_k}
\]
decreases with $k$, by the same ratio calculation.

The change of measure has no effect once we know the sum. Write $\pi_i=p_i e^t/(1-p_i+p_i e^t)$ for the new probability of success. Whether we have $n$ successes including $i$, or $n-1$ successes with a failure at $i$, we need $n-1$ successes among the other trials. Since the two totals now have the same probability,
\[
 (1-\pi_i)c_i(n)=\pi_i(1-c_i(n-1)),\qquad
 \pi_i=(1-\pi_i)c_i(n)+\pi_i c_i(n-1).
\]
Thus $c_i(n-1)\le\pi_i\le c_i(n)$. Summing over the trials in $T$ proves the claim, since $\sum_i c_i(k)=k$ by Tonelli's theorem. Also $\pi_i\le\max(1,e^t)p_i$.

Write $\psi(u)=\log\E e^{uM}$. Let us now give $M$ weight proportional to $e^{tM}$. By independence this gives the same change of law for the trials in $T$. The other trials, at most $d$ in number, each contribute at most one to the mean $\psi'(t)$. Hence
\[
                     n-1\le\psi'(t)\le n+d.
\]
By \eqref{ordinaryasym} and, on the circle, \eqref{arcestimate} with $m=0$, we have on compact real intervals, for some $c>0$,
\[
        \psi(u)=\mu u+Vu^2/2+\log C_\beta(u)+O(X^{-c}).
\]
On the circle $C_\beta$ is the sine constant identified in Section~\ref{arcs}. By convexity the slopes of the two secants from $u$ to $u\pm1/V$ bound $\psi'(u)$. The quadratic polynomial gives $\mu+Vu\pm1/2$, the slopes of $\log C_\beta$ are bounded and the error contributes $O(VX^{-c})$. Thus $|\psi'(u)-\mu-Vu|\le C$ on a fixed neighbourhood of $\mathcal K$. Take $B>C+2$. At $a-B/V$ the derivative is less than $n-1$ and at $a+B/V$ it exceeds $n+d$. Since $\psi'$ is increasing, $|t-a|\le B/V$.

Each factor is therefore $1-w_j+w_j e^a+O_{\beta,\mathcal K}(V^{-1})$ and is bounded away from zero uniformly in $w_j$. Since the choice of labels is independent of the trials, multiplying and taking reciprocals gives
\begin{equation}\label{omitted}
 \frac{\Prob(S=n\mid W=w)}{\Prob(M=n)}
   =H_w(a)+O_{\beta,\mathcal K}(V^{-1}),\qquad
 H_w(u)=\prod_{j=1}^d\frac1{1-w_j+w_j e^u},
\end{equation}
uniformly over the possible choices of labels. For a finite family with $n=\E M$ and $\Var M\to\infty$, Boistard, Lopuhaä and Ruiz-Gazen \cite[(2.5) and Lemma~1]{BLR} also give $1+O(1/\Var M)$ for this ratio. Prescribe successes in the complementary trials at the labels we remove.

The last assertion of Theorem~\ref{joint} allows us to average over one label at a time. Take for $Y$ the parameter $p_{I_R}(-R)$ at the edge, or $\rho_I$ in the bulk. In the bulk we can also take $\rho_L$ under the conditional law given $I=i$. In all three cases
\[
              \Prob(Y\le y)=y+O_\beta(V^{-1})\qquad(0\le y\le1)
\]
by Theorems~\ref{uniflabel} and~\ref{joint} and Corollary~\ref{arclaw}, uniformly in $i$ in the last case. Integrating by parts gives
\[
 \begin{aligned}
 \E\big[h_a(Y)\one_{\{Y\le y\}}\big]
   &=h_a(y)\Prob(Y\le y)-\int_0^y h_a'(v)\Prob(Y\le v)\,\dd v\\
   &=\int_0^y h_a(v)\,\dd v+O_{\beta,\mathcal K}(V^{-1})
     =L(a)\mathcal F_a(y)+O_{\beta,\mathcal K}(V^{-1}),
 \end{aligned}
\]
since $h_a$ and its derivative are bounded uniformly for $a\in\mathcal K$.

In the bulk apply this formula first to $\rho_L$ given $I$, then to $\rho_I$. Thus in both cases, by \eqref{omitted},
\[
 \frac{\Prob(W\le y,S=n)}{\Prob(M=n)}
  =\E\big[H_W(a)\one_{\{W\le y\}}\big]+O_{\beta,\mathcal K}(V^{-1})
  =L(a)^d\prod_{j=1}^d\mathcal F_a(y_j)+O_{\beta,\mathcal K}(V^{-1}).
\]
Taking every $y_j=1$ gives $\Prob(S=n)/\Prob(M=n)$. At the edge this is the ratio in \eqref{localairy} multiplied by $\lambda_R/\rho(-R)$, and for $\SinB$ it is the ratio in \eqref{localsine} multiplied by $\lambda/r(x)$. Dividing by the expression with all $y_j=1$ gives the first upper bound since $L$ is bounded away from zero on $\mathcal K$.

Given $I=i$, we average only over $\rho_L$. By \eqref{omitted} we obtain
\[
 \frac{\Prob(\rho_L\le y,S=n\mid I=i)}{\Prob(M=n)}
   =h_a(\rho_i)L(a)\mathcal F_a(y)+O_{\beta,\mathcal K}(V^{-1})
\]
uniformly in $i$. Since we conditioned on $I=i$ before making the estimate, we can divide by the expression at $y=1$ however small $\Prob(I=i)$ may be. Indeed its main term $h_a(\rho_i)L(a)$ is bounded away from zero uniformly in $i$ and $a\in\mathcal K$.

For the lower bounds, every marginal is supported on the original parameters. At most $16\Var M/3$ of them lie in $[1/4,3/4]$, since each contributes at least $3/16$ to the variance. As $\Var M=O_\beta(V)$ by Section~\ref{accuracy}, there is an interval of length at least $c_\beta/V$ there containing no parameter. The distribution function is constant on this interval whereas $\mathcal F_a'$ is bounded below by a positive constant uniformly for $a\in\mathcal K$. This gives both lower bounds, taking a marginal in the first assertion.
\end{proof}

Let us return to $n=\lfloor\mu+V\log 2\rfloor$ in the example following Corollary~\ref{localdensity}. We found the factors $\log 2$ and $(\log 2)^2$ in the two densities. The conditional distribution function of each parameter now tends to $\log(1+y)/\log 2$. Its limiting median is $\sqrt2-1$. In the bulk the conditional probability that both parameters are at most $\sqrt2-1$ tends to $1/4$.

\section*{Use of AI tools}
\begingroup\small

A question I have often asked in my work on random matrices is whether a given statistic has the same law as a sum or a product of independent random variables. With \href{https://arxiv.org/pdf/0706.0333#page=5}{Paul Bourgade, Chris Hughes and Marc Yor} I obtained such a product for the characteristic polynomial of a Haar distributed unitary matrix at a fixed point of the unit circle. It was only later that we became aware of the work of \href{https://arxiv.org/pdf/math/0410034#page=11}{Killip and Nenciu}, which had a great influence on me. With \href{https://arxiv.org/pdf/0804.4512#page=21}{Paul Bourgade and Alain Rouault} I used their approach to extend the product formula at $1$ to the circular Jacobi ensembles.

My interest in couplings owes much to the work of \href{https://arxiv.org/pdf/math/0312270#page=9}{Kerov, Olshanski and Vershik}, of \href{https://arxiv.org/pdf/math-ph/0010014#page=6}{Neretin}, and of \href{https://arxiv.org/pdf/math-ph/0010015#page=22}{Borodin and Olshanski}. With \href{https://arxiv.org/pdf/1102.2633#page=12}{Paul Bourgade and Joseph Najnudel} I used virtual isometries to couple Haar distributed unitary matrices of different sizes.

For $\beta=2$ the \href{https://arxiv.org/pdf/math/0503110#page=5}{determinantal formula} tells us that the number of eigenvalues above a fixed level has the law of a sum of independent Bernoulli variables. The $k$th largest eigenvalue exceeds this level precisely when at least $k$ eigenvalues do. I wanted to know whether, for every $\beta>0$, one could find a single family of independent random variables whose $k$th largest has the law of the $k$th largest eigenvalue for every $k$.

I chose which questions to pursue and how to organize the paper. I used Codex (OpenAI) to develop and check proofs, to trace results back to their original sources and to draft and revise the manuscript.

In Proposition~\ref{finitezeros} we prove that the zeros of the generating polynomial of the count are simple and move strictly to the left as the level increases. Codex helped me show that a multiple zero would lead to a multiple zero in degree one.

In Theorem~\ref{joint} we remove two trials from the Bernoulli sum for the $\SinB$ count in an interval of length $x$. Codex helped me check both the choice of the second label from two neighbouring indices and the following estimate. Given the first label, the success probability of the second trial is asymptotically uniform on $[0,1]$. The Kolmogorov distance to the uniform law is of order $1/\log x$, uniformly in the first label.

What becomes of the law of the deleted parameters if we are told the remaining count? Codex suggested the answer given in Corollary~\ref{givenrank} and helped me find a short proof of the ratio estimate~\eqref{omitted}. We fix the deleted labels and put the trials back one at a time. If the given count is $n$, just before restoring each trial we tilt the law of the sum then present so that $n-1$ and $n$ are equally likely.

Towards the end of this work I asked Claude (Anthropic) to review the manuscript. It suggested extending the finite part of Theorem~\ref{main} to all continuous positive weights for which the ensemble is defined and supplied a proof. One idea was to assign complex weights to three consecutive intervals in cyclic order and follow the argument of an auxiliary sum as a point moves between two neighbouring sites. I shortened the proof and obtained the explicit lower bound~\eqref{sector} for the modulus of the partition function.

I take full responsibility for the paper, including the proofs and the references.\par
\endgroup

\end{document}